\documentclass{amsart}

\usepackage[cmtip,arrow]{xy}
\usepackage{pb-diagram,pb-xy}

\usepackage{pgf}
\usepackage{tikz}
\usetikzlibrary{cd,arrows.meta,positioning,calc,decorations.markings} 

\usepackage{graphicx} 
\usepackage{placeins}

\usepackage[hidelinks]{hyperref}
\newcommand{\doi}[1]{\href{https://doi.org/#1}{\nolinkurl{doi:#1}}}
\newcommand{\doienc}[2]{\href{https://doi.org/#1}{\nolinkurl{doi:#2}}}

\newtheorem{thm}{Theorem}[section]
\newtheorem{prop}[thm]{Proposition}
\newtheorem{lem}[thm]{Lemma}
\newtheorem{cor}[thm]{Corollary}
\theoremstyle{remark}
\newtheorem{rem}[thm]{Remark}

\theoremstyle{definition}
\newtheorem{defn}[thm]{Definition}

\DeclareMathOperator{\inter}{int}
\DeclareMathOperator{\clos}{cl}
\DeclareMathOperator{\ind}{ind}

\DeclareMathOperator{\Lef}{Lef}

\usepackage{ifthen}
\usepackage{xcolor}
\newboolean{showNotes}

\setboolean{showNotes}{true}

\newcommand{\noteM}[1]{\ifthenelse{\boolean{showNotes}}{\textbf{\textcolor{red}{M: #1}}}{}}
\newcommand{\noteR}[1]{\ifthenelse{\boolean{showNotes}}{\textbf{\textcolor{green}{R: #1}}}{}}
\newcommand{\noteT}[1]{\ifthenelse{\boolean{showNotes}}{\textbf{\textcolor{blue}{T: #1}}}{}}

\author{Marian Mrozek}
\address{Division of Computational Mathematics, Faculty of Mathematics and Computer Science,
Jagiellonian University, ul.~St.~{\L}ojasiewicza~6, 30-348 Krak\'ow, Poland}
\email{marian.mrozek@uj.edu.pl}

\author{Roman Srzednicki}
\address{Institute of Mathematics, Faculty of Mathematics and Computer Science,
Jagiellonian University, {\L}ojasiewicza~6, 30-348 Krak\'ow, Poland}
\email{roman.srzednicki@uj.edu.pl}

\author{Thomas Wanner}
\address{Department of Mathematical Sciences, George Mason University,
Fairfax, VA 22030, USA}
\email{twanner@gmu.edu}

\title{On detecting periodic orbits and Lorenz-like chaotic dynamics}

\begin{document}

\begin{abstract}
We present a method for detecting periodic orbits and chaotic dynamics in flows that does not require rigorous
integration of trajectories. An isolating block is decomposed into smaller blocks, called segments, such that
consecutive segments are contiguous, i.e., their union is again a block. The intersections of contiguous segments play
the role of sections, and the translation maps between them induce transfer maps in homology. We prove that a
nonzero Lefschetz number of the composition of the transfers along a loop of segments implies the existence of a
periodic orbit that follows the loop, and we derive from it symbolic dynamics in blocks of Lorenz type. As an
application, we construct an explicit Lorenz block for the Lorenz system with $\sigma=10$, $b=8/3$, $r=18$, consisting of
about $150{,}000$ tetrahedra and ruled prisms, give a computer-assisted proof that the first return map to a
section of its invariant set is semiconjugate to the full shift on two symbols, and that every periodic symbol
sequence is realized by a periodic orbit. The verification only involves sign conditions of the vector field on the
faces, edges and vertices of the block and combinatorial verifications, all carried out in exact rational arithmetic.
To our knowledge, this is the first computer-assisted proof of symbolic dynamics for $\sigma=10$, $b=8/3$ in the
regime $13.926<r<24.06$ of transient chaos, and the first computer-assisted proof of symbolic dynamics for the
Lorenz system that requires no integration of the vector field.


\end{abstract}

\maketitle

\tableofcontents

\section{Introduction}
The Lorenz system~\cite{lorenz}
\begin{equation} \label{eq:lor}
\dot x=\sigma y-\sigma x,\quad \dot y=-xz+rx-y,\quad \dot z= xy-bz
\end{equation}
is the classical example of a low-dimensional flow with complicated dynamics. Its geometric
models~\cite{gw} describe the dynamics near the classical parameter values by a one-dimensional return map with two
expanding branches. See also~\cite{ghys} for a survey of the Lorenz attractor and its role in the theory of dynamical
systems. For the equations themselves, the proofs of chaotic dynamics at explicit parameter values are
computer assisted. Hassard, Hastings, Troy and Zhang~\cite{hhtz} verified with interval arithmetic the hypotheses of a
shooting theorem of Hastings and Troy~\cite{ht92,ht96} for $\sigma=10$, $b=9$, $r=76$. This gives a one-to-one
correspondence between a set of solutions and all sequences of oscillation patterns (doubly infinite ones 
in~\cite{ht96}), but no periodic orbits. Mischaikow and Mrozek proved, using
the Conley index and rigorous enclosures of a Poincar\'e map, that for $(\sigma,b,r)$ near $(45,10,54)$ an iterate of
the Poincar\'e map is semiconjugate to the full shift on two symbols~\cite{mm,mm2}. With Szymczak, they extended the
method to the classical values $\sigma=10$, $b=8/3$, $r=28$ and to $r=60$, with semiconjugacies onto subshifts of finite
type whose periodic sequences are realized by periodic orbits~\cite{mms}. Galias and Zgliczy\'nski proved for the
classical values, by a topological horseshoe for the second iterate of a Poincar\'e map, that there are infinitely many
periodic orbits~\cite{gz}, and Tucker proved that for these parameter values the Lorenz system has a strange
attractor~\cite{tucker,tucker2}.

The homoclinic
orbit of the origin, at which the chaotic set is born, was found by Hastings and Troy for $(\sigma,b)$ near $(10,1)$ and
some $r\in(1,1000)$~\cite{ht94,ht92}, and with computer assistance by Hassard and Zhang for $\sigma=10$, $b=8/3$
and some $r\in(13.9265,13.927)$~\cite{hz}. All these computer-assisted proofs
are based on validated integration of the equations, i.e., on rigorous
enclosures of a return map, or of the solutions through a segment of initial conditions.

Here we propose a different approach to such results. Rather than enclosing solutions of the system, it focuses on
the existence of a suitable isolating block~\cite{ce,wy,easton}, called a \emph{Lorenz block}, whose shape is sketched
in Figure~\ref{fig:lor}. No estimates on solutions are needed. The properties of a block are expressed by the
direction of the vector field on its boundary, and they can be verified rigorously by a computer, as shown for
isolating blocks of flows and their Conley indices in~\cite{sw}, and for blocks found by sum-of-squares
optimization with the help of Wa\.zewski's property in~\cite{fgmmp}. To obtain information on the dynamics inside the block, we decompose
it into smaller blocks, called \emph{segments}. The intersection of two contiguous segments plays the role of a
section, and the translation map between the intersections in a contiguous triple of segments corresponds to the
translation map between sections along the solutions. Theorem~\ref{thm:B} on the existence of periodic solutions refers
to homology properties of the composition of translation maps in a loop of segments. It can be regarded as the
autonomous counterpart (and, in fact, a generalization) of the main result of~\cite{s}, in which non-autonomous
time-periodic equations were considered. We apply Theorem~\ref{thm:B} in the proof of Theorem~\ref{thm:lor}, which asserts
the existence of periodic solutions and symbolic dynamics inside a Lorenz block. The latter theorem was already
alluded to, without proof, in~\cite{mstw}.

The main application is a computer-assisted proof that the Lorenz system with the parameters
$\sigma=10$, $b=8/3$, $r=18$ has a Lorenz block (Theorem~\ref{thm:chaos18}). At these
parameter values the equilibria~$Q_\pm$ other than the origin are stable, and the
chaotic invariant set is not an attractor, but a saddle. This in turn is responsible
for long chaotic transients, also referred to as ``preturbulence''~\cite{ky}. The chaotic invariant saddle
appears at $r\approx13.926$ in a homoclinic explosion and becomes attracting at
$r\approx24.06$~\cite{sparrow}. Theorem~\ref{thm:chaos18}
shows that the first return map to a section of the invariant part of the block is semiconjugate to the full shift on
two symbols, and that every periodic sequence of symbols is realized by a periodic orbit. To our knowledge, this is the
first computer-assisted proof of symbolic dynamics for $\sigma=10$, $b=8/3$ in the regime $13.926<r<24.06$ of transient
chaos, and the first computer-assisted proof of symbolic dynamics for the Lorenz system, at any parameter values,
that requires no integration of the vector field. Chaotic dynamics with stable
equilibria~$Q_\pm$ was also obtained in~\cite{mm,mm2} for $(\sigma,b,r)=(45,10,54)$, where~$r$ lies below the Hopf value
$r_H\approx76.8$, and in~\cite{hhtz} for $(\sigma,b,r)=(10,9,76)$. The latter proof does not give periodic orbits or a
semiconjugacy to a shift. For $b=8/3$ and~$r$ just above the homoclinic value, Hastings and Troy
find strong numerical indication, but no proof, that their shooting theorem applies~\cite{ht96}.

The block is constructed with the help of numerically computed trajectories, but its verification does not use them.
The block is a union of about $150{,}000$ explicit tetrahedra and ruled prisms. Its properties reduce, by four
lemmas (Section~\ref{ssec:lemmas}), to sign conditions on polynomials, namely the flux of the vector field through the
faces of the block and some auxiliary quantities on edges and vertices, and to combinatorial conditions. These are
checked in exact rational arithmetic with Bernstein bounds. In particular, the proof requires neither rigorous
integration nor interval arithmetic, and the transfer maps through the junction of the block are obtained from the
combinatorics of its exit set alone.

The paper is organized as follows. Section~\ref{sec:basic} introduces blocks, segments, contiguous pairs and triples,
the transfer maps, and tools for computing them. Section~\ref{sec:loops} proves Theorem~\ref{thm:B} on periodic orbits
in loops of segments. Section~\ref{sec:lorenz} introduces Lorenz blocks by explicit hypotheses, constructs cyclic covers of a neighborhood of such a block,
and proves Theorem~\ref{thm:lor} on their symbolic dynamics. Section~\ref{sec:r18}
contains the construction of the Lorenz block for $r=18$, the lemmas that reduce its verification to finite
computations, these computations, and the computer-assisted proof. The data and the Julia programs that perform the
verification and produce all figures accompany the paper, and they are available at
\url{https://github.com/almost6heads/lorenz-transient-chaos}. Section~\ref{sec:final} discusses how the method may be
extended beyond the Lorenz system with the help of combinatorial multivector fields. An appendix collects notions from
topology.

\section{Basic notions in dynamics}
\label{sec:basic}
\subsection{Flows, trajectories, invariant parts}

In this paper we deal with solutions of autonomous ordinary differential equations. Their behavior and properties
are reflected in an abstract way by the notion of a \emph{local flow}, 
defined as a map $\phi\colon \mathcal D\to X$,
where $X$ is a metrizable space (called the \emph{phase space}), 
$\mathcal D$ is open in $X\times \mathbb R$, for each $x\in X$ the
set $I_x:=\{t\colon (x,t)\in \mathcal D\}$ is an open interval containing $0$, if $s\in I_x$ and $t\in I_{\phi(x,s)}$
then $s+t\in I_x$, and
\[
\phi(x,0)=x,\quad \phi(x,s+t)=\phi(\phi(x,s),t).
\] 
If $\mathcal D=X\times \mathbb R$, $\phi$ is called a \emph{flow}.
The \emph{positive} (resp. \emph{negative}) \emph{semi-trajectory}  of $x$ is the set $\{\phi(x, t)\colon t\geq 0\}$
(resp. $\{\phi(x,t)\colon t\leq 0\}$).
A \emph{trajectory} of $x$ is the union of the positive and negative semi-trajectories
of $x$. A point $x$ is \emph{stationary} if
its trajectory is equal to the one-point set $\{x\}$. A 
point $x$ is \emph{periodic} if it is non-stationary and there exists a $T>0$ 
such that $\phi(x,T)=x$. In this case the trajectory of $x$ is called a \emph{periodic trajectory}
or a \emph{periodic orbit}.
The minimal $T$ is called the \emph{basic period} of the trajectory.
For $A\subset X$,
the \emph{invariant part} of $A$ is equal to the set of $x\in A$ such that
the whole trajectory of $x$ is contained in $A$. If the invariant part of $A$ is equal
to $A$, then the set $A$ is called \emph{invariant}.
If an invariant set $S$ is compact, then necessarily $I_x=\mathbb R$ for each $x\in S$.
Moreover, if $S$ is
maximal invariant 
in some neighborhood $U$ of $S$, it is called \emph{isolated invariant}. Such a $U$ is called
an \emph{isolating neighborhood}.

\subsection{Blocks and segments}
For $A\subset X$, 
\begin{align*}
&A^-:=\{x\in A\colon \exists \epsilon>0\colon \phi(x,(0,\epsilon])\cap \clos{A}=\emptyset\},
\\
&A^+:=\{x\in A\colon \exists \epsilon>0\colon \phi(x,[-\epsilon,0))\cap \clos{A}=\emptyset\}
\end{align*}
are, respectively, the \emph{exit} and \emph{entrance} sets of $A$. (Here $\epsilon$ is taken so small that
$[-\epsilon,\epsilon]\subset I_x$, which is possible since $I_x$ is open.) The map
\[
 \tau_A\colon A\ni x\to \sup\{t\geq 0\colon \phi(x,[0,t])\subset A\}\in [0,\infty]
\]
is the \emph{exit-time function} of $A$.
\par
$B\subset X$ is called a
\emph{block} (or an \emph{isolating block}) if $B$ and $B^\pm$ are compact, and 
$\partial B=B^+\cup B^-$. It follows that the invariant part of $B$ is
an isolated invariant set and  
$B$ is its isolating neighborhood. 
In consequence, each periodic orbit contained in $B$ is actually contained in 
the interior of $B$. 
A block is called a \emph{segment} if its
invariant part is empty.
If the considered local flow is generated by an autonomous equation, the exit
set (the entrance set) of the block usually consists of points in which the vector
field is directed outward from (resp. inward to) the block. Our main interest is
in 3-dimensional systems and we use the following convention on coloring boundaries
of blocks in the corresponding drawings: The exit (entrance) sets of a block are
marked in shades of magenta (respectively, green), see Figure~\ref{fig:lor}.

\begin{prop}[Wa\.zewski theorem]
\label{prop:block}
Let $B$ be a block. Then the following hold:
\begin{itemize}
\item[(a)]
$\tau_B$ is continuous.
\item[(b)]
$B$ is a segment if and only if $\tau_B$ is bounded.
\end{itemize}
\end{prop}

\begin{proof}
Part~(a) is the classical Wa\.zewski property of isolating blocks,
see~\cite{conley,ce}. As for~(b), if $\tau_B$ is bounded, then every
point leaves~$B$ in forward time, and therefore the invariant part is empty.
Conversely, if~$\tau_B$ is unbounded, then, by~(a) and
the compactness of~$B$, $\tau_B(x)=\infty$ for some $x\in B$. The positive
semi-trajectory of~$x$ lies in the compact set~$B$, and its $\omega$-limit
set is a nonempty compact invariant subset of~$B$.
\end{proof}

We also use repeatedly that the notions above are \emph{local}. Whether a
point $x\in A$ belongs to~$A^-$ or~$A^+$, and whether it lies in $\partial A$,
depends only on $A\cap N$ for an arbitrarily small neighborhood~$N$ of~$x$,
since the definitions only involve the trajectory of~$x$ for times close to~$0$.

\subsection{Contiguous pairs of segments}

A pair $(C,D)$ of segments is called \emph{proper} if $C\neq D$ and
\[
C\cap D=C^-\cap D^+\neq \emptyset.
\] 
If, moreover, $C\cup D$ is a block, the proper pair
$(C,D)$ is called \emph{contiguous}.  

\begin{prop}
\label{prop:contig}
Let $(C,D)$ be a proper pair of segments.
The pair $(C,D)$ is contiguous if and only if
\begin{align}
\label{eq:c-d}
& \clos(C^-\setminus D)\cap D\subset D^-,
\\
\label{eq:d-c}
&\clos(D^+\setminus C)\cap C\subset C^+.
\end{align}
\end{prop}

\begin{proof}
Set $B:=C\cup D$.
Assume $B$ is a block and $x\in \clos(C^-\setminus D)\cap D$. 
Since $C^-\setminus D\subset B^-$ and $B^-$ is closed, $x\in B^-\cap D$,
which implies
$x\in D^-$. Thus \eqref{eq:c-d} is proved. The inclusion
\eqref{eq:d-c} follows by 
an analogous argument. On the other hand, assume \eqref{eq:c-d} and \eqref{eq:d-c}.
At first we show that $B^\pm$ are closed.
Notice that
\begin{align}
\label{eq:bc}
& B^-=(C^-\setminus D)\cup (D^-\setminus C)\cup (C^-\cap D^-),
\\
\label{eq:bd}
& B^+=(C^+\setminus D)\cup (D^+\setminus C)\cup (C^+\cap D^+).
\end{align}
Since $C$ and $D$ are blocks, $C^-$ and $D^-$ are closed, and since the pair is proper,
$C\cap D^-\subset C^-$. Hence, by \eqref{eq:c-d} and \eqref{eq:bc},
\begin{align*}
&\clos(C^-\setminus D)\setminus (C^-\setminus D)=
\clos (C^-\setminus D)\cap D\subset C^-\cap D^-\subset B^-,
\\
&\clos(D^-\setminus C)\setminus (D^-\setminus C)=
\clos(D^-\setminus C)\cap C
\subset D^-\cap C=D^-\cap C^-\subset B^-,
\end{align*}
hence $\clos{B^-}\subset B^-$, which proves that $B^-$ is closed. In an analogous
way, using \eqref{eq:d-c} and \eqref{eq:bd}, one proves that $B^+$ is also closed.
\par
It remains to prove that the boundary of $B$ is equal to the union of $B^-$ and $B^+$. Since
$\partial B\setminus C=\partial D\setminus C$ and $\partial B\setminus D=\partial C\setminus D$,
it suffices to prove that $\partial B\cap C\cap D\subset B^-\cup B^+$. Since the pair is proper, the
latter inclusion is further reduced to
\begin{equation}
\label{eq:to_prove}
\partial B\cap C^-\cap D^+\subset (C^-\cap D^-)\cup (C^+\cap D^+).
\end{equation}
Suppose otherwise, hence
\[
x\in(\partial B\cap C^-\cap D^+)\setminus (C^+\cup D^-),
\]
i.e., $x\in \partial B\cap C\cap D$ and
there exist a $t>0$ and a sequence
$0<\epsilon_n\to 0$ such that $\phi(x,[-t,0))\cap D=\emptyset$ (since $x\in D^+$) and
$\phi(x,-\epsilon_n)\in C$ (since $x\notin C^+$).
We claim that, after decreasing $t$ if necessary,
\begin{equation}
\label{eq:toc}
\phi(x,[-t,0))\subset C.
\end{equation}
Indeed, suppose that
there is a sequence 
$0<\epsilon'_n\to 0$ such that $\phi(x,-\epsilon'_n)\notin C$. For every $k$ with $\epsilon_k<t$ choose $n$ with
$\epsilon'_n<\epsilon_k$. Since $\phi(x,-\epsilon_k)\in C$ and $\phi(x,-\epsilon'_n)\notin C$, the trajectory
leaves $C$ at a point $\phi(x,t_k)\in C^-$ with $t_k\in[-\epsilon_k,-\epsilon'_n)$, and $\phi(x,t_k)\notin D$ since
$\phi(x,[-t,0))\cap D=\emptyset$. As $t_k\to0$ for $k\to\infty$,
in each neighborhood of $x$ there is a point in $C^-\setminus D$, i.e., $x\in \clos(C^-\setminus D)$,
thus $x\in D^-$ by \eqref{eq:c-d} contrary to the choice of $x$.
Hence $\phi(x,-s)\in C$ for all sufficiently small $s>0$, which shows \eqref{eq:toc} for a smaller $t$.
\par
Since $x\notin C^+\cup D^-$
and both $C^+$ and $D^-$ are closed, there is a neighborhood
$N$ of $x$ with $N\cap(C^+\cup D^-)=\emptyset$. In particular (since $\partial C=C^+\cup C^-$),
\begin{equation}
\label{eq:uu}
N\cap \partial C\subset C^-.
\end{equation}
By decreasing $t$ if necessary we can assume $\phi(x,[-t,0])\subset N$.
It follows that
\begin{equation}
\label{eq:pint}
\phi(x,[-t,0))\subset \inter C,
\end{equation}
since if \eqref{eq:pint} does not hold then
$\phi(x,s)\in \partial C$ for some $s\in [-t,0)$, hence $\phi(x,s)\in C^-$
by \eqref{eq:uu}, which contradicts \eqref{eq:toc}.
Choose
a neighborhood
$U$ of $x$ such that
\begin{equation}
\label{eq:vtt}
\phi(U,[-t,0])\subset N
\end{equation}
and, moreover, $\phi(U,-t)\subset \inter C$ (by \eqref{eq:pint}).
Since $x\in\partial B$, there is a nonempty set $Z\subset U\setminus B$
such that $x\in \clos{Z}$. In particular, $\phi(z,-t)\in \inter C$ for every $z\in Z$,
hence for each $z\in Z$ the time $t_z:=\sup\{s\in[-t,0]\colon\phi(z,[-t,s])\subset C\}$
satisfies $t_z\in(-t,0)$ (because $z\notin C$) and $\phi(z,t_z)\in \partial C$.
It follows by \eqref{eq:uu} and \eqref{eq:vtt} that $\phi(z,t_z)$ is an element of 
either $C^-\cap D$ or $C^-\setminus D$. We rule out the first case. If $\phi(z,t_z)\in D$, 
then, since $z\notin D$ and $D$ is closed, $s_z:=\max\{s\in[t_z,0]\colon \phi(z,s)\in D\}<0$ 
exists, and $\phi(z,(s_z,0])\cap D=\emptyset$. Thus $\phi(z,s_z)\in D^-\cap N$, which is
impossible since $N\cap D^-=\emptyset$. It follows by \eqref{eq:pint} that
for every $\epsilon\in (-t,0)$, if $z$ is sufficiently close to~$x$ then 
$\phi(z,[-t,\epsilon])\subset \inter C$, hence $t_z\to 0$  as $z\to x$. 
Therefore~$x$ is an element of~$\clos(C^-\setminus D)$, which implies
$x\in D^-$ by \eqref{eq:c-d}, a contradiction again. This proves 
\eqref{eq:to_prove} and finishes the proof of the result.
\end{proof}

\subsection{Contiguous triples of segments}
\label{ssec:triples}
Let $C$, $D$, and $E$ be segments. The triple $(C,D,E)$ is called  \emph{contiguous}
if both pairs $(C,D)$ and $(D,E)$ are contiguous and $C\cap D\cap E=\emptyset$. The last condition implies
$C\cap D^-\subset D^-\setminus E\subset\clos(D^-\setminus E)$, so that the map~$i_D$ below is well-defined.
Recall that for a pair~$(X,A)$ of compact sets, $X/A$ denotes the quotient space obtained from~$X$ by
collapsing~$A$ to a single point. This point is denoted by~$\ast$ and serves as the base point of~$X/A$. If
$A=\emptyset$, then~$\ast$ is an added isolated point, see the appendix. We use the same symbol~$\ast$ for the base
point of every quotient space. All maps between the quotient spaces below are pointed, i.e., they map~$\ast$ to~$\ast$.
We associate to the triple~$(C,D,E)$ the continuous maps
\begin{align*}
&i_D\colon C\cap  D/C\cap D^-
\to D/\clos(D^-\setminus E),
\\
&r_D\colon 
D/\clos(D^-\setminus E)\to D^-/\clos(D^-\setminus E),
\\
&j_D\colon 
D\cap E/\clos(D^-\setminus E)\cap E\to D\cap E/D\cap E^-,
\end{align*}
where the first one is induced by
the inclusion $C\cap D\to D$, the second one is induced by the strong deformation retraction 
$\phi(\cdot,\tau_D(\cdot))\colon D\to D^-$, and the third one by the inclusion
$\clos(D^-\setminus E)\cap E\to E^-$ given 
by \eqref{eq:c-d} in Proposition~\ref{prop:contig}, applied to the pair $(D,E)$. Since $D\cap E=D^-\cap E$, 
and, by an excision in the sense of the appendix (the two quotient spaces coincide as topological spaces),
\[
D^-/\clos(D^-\setminus E)=
D\cap E/\clos(D^-\setminus E)\cap E,
\]
we are able to 
define $m_D$, the \emph{translation map of $D$ along the trajectories}, as the composition
\[
m_D:=j_D\circ   r_D\circ i_D\colon C\cap  D/C\cap D^-\to 
D\cap E/D\cap E^-,
\]
and the \emph{transfer of $D$} as
\[
h_D:=\widetilde{H}(m_D)\colon \widetilde{H}(C\cap D/C\cap D^-)\to
\widetilde{H}(D\cap E/D\cap E^-).
\]

Intuitively, $C\cap D$ is the face through which trajectories pass from~$C$
into~$D$, and~$C\cap D^-$ is the part of it from which they leave~$D$ at once.
The translation map carries every point of~$C\cap D$ along its trajectory to
the face~$D\cap E$ through which it passes into~$E$, and it collapses to~$\ast$
all points that leave~$D$ elsewhere. In the typical situation of Section~\ref{sec:r18},
$C\cap D$ is a disk and~$C\cap D^-$ consists of two disjoint arcs on its boundary, the
two ends of the disk in the expanding direction of the flow. Then $C\cap D/C\cap D^-$
is homotopy equivalent to a circle, its reduced homology is generated in degree~$1$ 
by the class of an arc joining the two ends, and~$h_D$ records how this arc, i.e.,
the expanding direction together with its orientation, is carried across~$D$. A
nonzero Lefschetz number of the composition of the transfers along a closed loop
of segments is the homological counterpart of a hyperbolic fixed point of a return
map. Theorem~\ref{thm:B} below turns it into a periodic orbit.

\subsection{On determining transfer maps}
\label{ssec:det}
Since, in practice, there is no analytic formula for the flow~$\phi$ (say, as a function of the generating
vector-field), the direct determination of $h_D$ is usually impossible.
Below we indicate how to get it indirectly. 
Let $(P,P_0)\subset (C\cap D,C\cap D^-)$ be a pair of compact sets, let
$\iota\colon P/P_0\to C\cap D/C\cap D^-$ be the pointed map induced by the inclusion, and let
\[
F\colon (P,P_0)\times [0,1]\to (D,\clos(D^-\setminus E))
\]
be a homotopy. Set $F_t:=F(\cdot,t)$, and assume further
that $F_0(x)=x$ for each $x\in P$ and
$F_1(P)\subset D^-$. Let
\[
f_t\colon P/P_0\to D/\clos(D^-\setminus E)
\]
denote the pointed map induced by $F_t$.
Define $g\colon P/P_0\to D\cap E/D\cap E^-$ as the composition
\[
\begin{tikzcd}
P/P_0 \ar[r,"f_1"] 
&
D^-/\clos(D^-\setminus E)
=
D\cap E/\clos(D^-\setminus E)\cap E
\ar[r,"j_D"]
&
D\cap E/D\cap E^-.
\end{tikzcd}
\] 
\begin{prop}
\label{prop:howto}
In the above setting, the following hold.
\begin{itemize}
\item[(a)] 
If $(P,P_0)=(C\cap D,C\cap D^-)$ then $g\simeq m_D$, hence $h_D=\widetilde{H}(g)$.
\item[(b)]
If $P_0=P\cap C\cap D^-$ (so that~$\iota$ is an embedding and $P/P_0$ can be regarded as a subspace
of $C\cap D/C\cap D^-$) and
$r\colon C\cap D/C\cap D^-\to P/P_0$ is a pointed strong deformation
retraction,
then we have $m_D\simeq g\circ r$,
hence
\[
h_D=\widetilde{H}(g)\widetilde{H}(r).
\]
\item[(c)]
If one has $z\in Z(C\cap D,C\cap D^-)$ and if~$\overline{z}$ denotes the
corresponding cycle in $Z(C\cap D/C\cap D^-,\ast)$, if~$P$ contains the
support of~$z$, and if~$P_0$ contains the support of~$\partial z$, then
we have
\[
h_D[\overline{z}]=\widetilde{H}(g)[\overline{z}],
\]
where, on the right-hand side, $\overline{z}$ is regarded as a cycle in~$Z(P/P_0,\ast)$.
\end{itemize}
\end{prop}

\begin{proof}
Define the homotopy $\Phi\colon (P,P_0)\times [0,1]\to (D^-,\clos(D^-\setminus E))$ by the formula
\[
\Phi(x,t):=
\phi(F(x,t),\tau_D(F(x,t))).
\]
It is well defined, since~$\tau_D$ vanishes on $\clos(D^-\setminus E)\subset D^-$, and
$\Phi(\cdot,0)=r_D\circ i_D$ on~$P$, $\Phi(\cdot,1)=F_1$, since $F_1(P)\subset D^-$. Hence the composition of the
map $P/P_0\times [0,1]\to D^-/\clos(D^-\setminus E)$ induced by $\Phi$
with $j_D$
provides a homotopy $m_D\circ\iota\simeq g$. In~(a), $\iota$ is the identity. In~(b),
$\iota\circ r\simeq\mathrm{id}$, and therefore $m_D\simeq m_D\circ\iota\circ r\simeq g\circ r$. In~(c), the
class $[\overline z]$ in $\widetilde H(C\cap D/C\cap D^-)$ is the image under~$\widetilde H(\iota)$ of the class
of~$\overline z$ in $\widetilde H(P/P_0)$, and therefore
$h_D[\overline z]=\widetilde H(m_D\circ\iota)[\overline z]=\widetilde H(g)[\overline z]$.
\end{proof}

As a direct consequence of Proposition~\ref{prop:howto}(a), we get the following
result on determining the map~$h_D$ for segments that have a product structure. We use it for the
tube segments in Section~\ref{sec:r18}.

\begin{cor}
\label{cor:homeo}
If $(C\cap D,C\cap D^-)$ is a pair of ANRs, if the map
\[
F\colon (C\cap D, C\cap D^-)\times [0,1]\to (D,\clos(D^-\setminus E))
\] 
is a homeomorphism (i.e., $F$ is a homeomorphism onto~$D$ which maps
the product space~$(C\cap D^-)\times[0,1]$ onto~$\clos(D^-\setminus E)$)
such that $F_0(x)=x$ for each $x$ and 
\[
F_1(C\cap D)=D\cap E,\quad F_1(C\cap D^-)=D\cap E^-,
\] 
then both $H(F_1)$ and $h_D$ are isomorphisms, and
the diagram 
\[
\begin{tikzcd}
H(C\cap D,C\cap D^-) \ar[r,"H(F_1)","\cong"']  
\ar[d,"\cong"] & H(D\cap E,D\cap E^-) \ar[d,"\cong"]
\\
\widetilde H(C\cap D/C\cap D^-) \ar[r,"h_D","\cong"'] & \widetilde H(D\cap E/D\cap E^-)
\end{tikzcd}
\]
commutes,
where the vertical isomorphisms are generated by the quotient maps.\hfill\qed
\end{cor}

\subsection{Chains and loops}
\label{ssec:chains}
A finite set~$\mathcal C$ of segments is called a \emph{chain} if no point lies in
three elements of~$\mathcal C$, and if any two different elements of~$\mathcal C$
that intersect form a contiguous pair in one of the two orders. The following gluing
principle, which we use both for loops in Section~\ref{sec:loops} and for the Lorenz
blocks of Section~\ref{sec:lorenz}, shows that the union of a chain is a block.

\begin{prop}
\label{prop:glue}
Let~$\mathcal C$ be a chain. Then $B:=\bigcup\mathcal C$ is a block, and
\[
B^\pm=\{x\in B\colon x\in Z^\pm\text{ for every } Z\in\mathcal C \text{ with } x\in Z\}.
\]
\end{prop}

\begin{proof}
Let $x\in B$. The elements of~$\mathcal C$ not containing~$x$ are compact, and therefore~$x$ has a
neighborhood~$N_x$ that meets only the elements of~$\mathcal C$ containing~$x$. Hence 
$B\cap N_x=B'\cap N_x$, where~$B'$ is either a single segment~$Z\in\mathcal C$ or 
the union $Z\cup Z'$ of a contiguous pair $(Z,Z')$ of elements of~$\mathcal C$. In both cases~$B'$ is a block. 
By locality, $x\in B^\pm$ if and only if $x\in B'^\pm$, and $x\in\partial B$
if and only if $x\in\partial B'$. Since $\partial B'=B'^+\cup B'^-$, we obtain
$\partial B=B^+\cup B^-$. If $x_n\in B^-$ and $x_n\to x$, then $x\in B$, and for
large~$n$ the points~$x_n$ lie in~$N_x$, hence in the closed set~$B'^-$. This
yields $x\in B'^-$, i.e., one has $x\in B^-$. Thus~$B^-$, and similarly~$B^+$, 
is closed, hence compact, and~$B$ is a block. The formula for~$B^\pm$
follows from~\eqref{eq:bc}, \eqref{eq:bd} for~$B'$, which hold for any two compact sets.
\end{proof}

Next, we consider chains whose elements are arranged in a sequence. Let~$\mathcal C$ be
a chain whose elements are indexed as $C_0,\ldots,C_k$, where $k\geq 2$, in such a
way that the pairs $(C_i,C_{i+1})$ are contiguous for $i=0,\ldots,k-1$, and that
$C_i\cap C_j=\emptyset$ for all $i,j$ with $|i-j|\geq 2$. Then the sequence
$(C_0,\ldots,C_k)$ is called an \emph{acyclic chain}. Similarly, let $p\geq 3$, and
let~$\mathcal C$ be a chain whose elements are indexed as~$C_i$, where we treat the
indices as the elements of~$\mathbb Z_p$ (hence $C_p=C_0$, etc.), in such a way that
the pairs $(C_i,C_{i+1})$ are contiguous for all $i\in\mathbb Z_p$, and that
$C_i\cap C_j=\emptyset$ unless $j-i\in\{-1,0,1\}$ in~$\mathbb Z_p$. Then the sequence
$(C_0,\ldots,C_{p-1})$ is called a \emph{loop}. In short, an acyclic chain is a chain
indexed by an ordered set, and a loop is a chain indexed by~$\mathbb Z_p$. In a loop
with $p\geq 4$, the subsequence $(C_i,\ldots,C_{i+p-2})$ is an acyclic chain for
each $i\in\mathbb Z_p$, while for $p=3$ the loop condition says that the three
pairs $(C_0,C_1)$, $(C_1,C_2)$, $(C_2,C_0)$ are contiguous and $C_0\cap C_1\cap C_2=\emptyset$.

For an acyclic chain $(C_0,\ldots,C_k)$ and $j=1,\ldots,k-1$, as well as for a loop
$(C_0,\ldots,C_{p-1})$ and $j\in\mathbb Z_p$, the triple $(C_{j-1},C_j,C_{j+1})$ is
contiguous, since no point lies in three elements of a chain. The translation map
of~$C_j$ and the transfer of~$C_j$ then refer to the corresponding notions for this triple.

\begin{rem}
\label{rem:selfint}
The definition of a chain excludes ``self-intersecting'' sequences of segments, which
pass through the same segment more than once. For instance, in the Lorenz block of
Section~\ref{sec:lorenz}, a periodic orbit that goes once around each of the two tubes
passes through the cyclic sequence $(C,L_1,\ldots,L_m,C,R_1,\ldots,R_m)$ of segments.
This sequence is not a loop, since~$C$ occurs twice in it, and $C$ intersects four other 
segments. Therefore, the results of Section~\ref{sec:loops} do not apply to it directly. 
In Section~\ref{ssec:covers} we circumvent this by unfolding the block in a cyclic cover, 
in which the two passages through~$C$ lie in different copies of~$C$.
\end{rem}

\section{Existence of periodic orbits}
\label{sec:loops}
\subsection{The translation map of a loop}
\label{ssec:loopmap}
Throughout this section, let $(C_0,\ldots,C_{p-1})$ be a loop, and set
\[
B:=\bigcup_{i\in\mathbb Z_p} C_i.
\]
Since the elements of a loop form a chain, $B$ is a block by Proposition~\ref{prop:glue}.
Moreover, the compact sets $C_{p-1}\cap C_0$ and $C_0\cap C_1$ are disjoint, since no point lies in three
elements of a chain. Hence there is a $t_0>0$ such that
\begin{equation}
\label{eq:t0}
\phi(x,[0,t_0])\cap C_1=\emptyset\quad\text{for each } x\in C_{p-1}\cap C_0.
\end{equation}

\begin{prop}
\label{prop:loop}
The exit and entrance sets of~$B$ are
\[
 B^-=\bigcup_i C_i^-\setminus C_{i+1}, \qquad
 B^+=\bigcup_i C_i^+\setminus C_{i-1}.
\]
\end{prop}

\begin{proof}
By Proposition~\ref{prop:glue}, $x\in B^-$ if and only if $x\in C_i^-$ for all $i$ with $x\in C_i$.
If~$x$ lies in a single segment~$C_i$, this means $x\in C_i^-\setminus C_{i+1}$. If $x\in C_i\cap C_{i+1}$, then $x\in
C_i^-$ automatically (the pair is proper), $x\notin C_{i+2}$, and the condition means $x\in C_{i+1}^-\setminus C_{i+2}$.
Conversely, a point of $C_i^-\setminus C_{i+1}$ either lies only in $C_i$ or
also in~$C_{i-1}$, and then in
$C_{i-1}\cap C_i\subset C_{i-1}^-$. The formula for~$B^+$ is analogous.
\end{proof}

After these preparations, we now define
\[
m_B:=m_{C_{p-1}}\circ \ldots \circ m_{C_0}\colon C_{p-1}\cap C_0/C_{p-1}\cap C_0^-\to C_{p-1}\cap C_0/C_{p-1}\cap C_0^-.
\]
Since all translation maps are pointed, this map has at least one fixed point, namely the base point $\ast$, i.e.,
the point to which $C_{p-1}\cap C_0^-$ is collapsed.

For $x\in C_{p-1} \cap C_0\setminus C_0^-$ we follow its trajectory through the
loop. Set $\xi_0(x):=x$ and, recursively,
\[
\xi_{i+1}(x):=\phi\bigl(\xi_i(x),\tau_{C_i}(\xi_i(x))\bigr)\in C_i^-
\]
for $i = 0,1,\ldots$, as long as $\xi_i(x)\in C_{i-1}\cap C_i\setminus C_i^-$ (here
one has $\tau_{C_i}(\xi_i(x))<\infty$, since~$C_i$ is a segment). Thus $\xi_{i+1}(x)$ is
the point at which the trajectory of~$x$ leaves~$C_i$. If we further have 
$\xi_i(x)\in C_{i-1}\cap C_i\setminus C_i^-$ for all $i=0,\ldots,p-1$, then the
trajectory of~$x$ passes through all segments of the loop. In fact, we have
$m_B(x)=\xi_p(x)$ if moreover $\xi_p(x)\in C_{p-1}\cap C_0\setminus C_0^-$. In all other
cases $m_B(x)=\ast$. (Indeed, the map~$m_{C_i}$ maps~$\xi_i(x)$ to~$\ast$ exactly if
$\xi_{i+1}(x)\notin C_i\cap C_{i+1}\setminus C_{i+1}^-$, since
$\clos(C_i^-\setminus C_{i+1})\cap C_{i+1}\subset C_{i+1}^-$ by~\eqref{eq:c-d}.)
If~$m_B(x)\neq\ast$, we call
\[
T(x):=\sum_{i=0}^{p-1}\tau_{C_i}(\xi_i(x))
\]
the \emph{loop time} of~$x$, and then one has $m_B(x)=\phi(x,T(x))$. Note that
the loop time is not the exit time~$\tau_B(x)$, which is infinite for points of
periodic orbits in~$B$.

\begin{prop}
\label{prop:mper}
Let $x\in C_{p-1}\cap C_0$. Then~$x$ belongs to a periodic orbit contained
in~$B$ if and only if $x\notin C_0^-$ and~$x$ is a periodic point of~$m_B$.
Moreover, if such an~$x$ is a fixed point of~$m_B$,
then $\xi_{i+1}(x)\in C_{i}\cap C_{i+1} \setminus C_{i+1}^-$ for
$i=0,\ldots,p-1$, $\xi_p(x)=x$, and the basic period of the orbit is the loop time
$T(x)=\sum_{i=0}^{p-1} \tau_{C_i}(\xi_i(x))$.
\end{prop}

\begin{proof}
By Proposition~\ref{prop:loop}, $C_{i-1}\cap C_i^-\subset C_i^-\setminus C_{i+1}\subset B^-$
for every~$i$. Let~$x$ lie on a periodic orbit 
$\Gamma\subset B$. Then~$\Gamma$ is contained in the invariant part of~$B$, which does 
not meet $\partial B=B^+\cup B^-$. Hence $x\notin C_0^-$, and inductively 
$\xi_{i+1}(x)\in C_i^-\cap\Gamma$ is not in $C_i^-\setminus C_{i+1}$, i.e., 
$\xi_{i+1}(x)\in C_i\cap C_{i+1}$, and not in~$C_{i+1}^-$. So all iterates of~$x$ 
under~$m_B$ differ from~$\ast$. During one passage through the loop
the trajectory of~$x$ meets $C_{p-1}\cap C_0$ only at its start and at its end, because this set is
disjoint from $C_1,\dots,C_{p-2}$, a trajectory reaching a point of~$C_{p-1}^-$
leaves~$C_{p-1}$ at once, and a point of~$C_0^+$ cannot be reached by a trajectory
that stays in~$C_0$ before. Every passage takes at least the time~$t_0$ of~\eqref{eq:t0}, since the
trajectory has to reach $C_0\cap C_1$. Hence the forward trajectory of~$x$ meets $C_{p-1}\cap C_0$
exactly at the points~$m_B^k(x)$, $k\ge0$, at times which tend to infinity. Since~$\Gamma$ is periodic,
the trajectory returns to~$x$ at some positive time, and therefore $m_B^k(x)=x$ for some $k\ge1$. Conversely, if $x\notin C_0^-$ and $m_B^k(x)=x$, 
then $\phi(x,T)=x$, where $T>0$ is the sum of the~$k$ loop times, and the trajectory 
of~$x$ stays in~$B$. The point~$x$ is not stationary, since $\tau_{C_0}(x)<\infty$. 
If $m_B(x)=x$, the trajectory of~$x$ first returns to $C_{p-1}\cap C_0$
at time~$T(x)$, by the above, and therefore the basic period is~$T(x)$.
\end{proof}

\begin{cor}
\label{cor:fps}
The possibly empty set
\[
K:=\{x\in C_{p-1}\cap C_0\setminus C_0^-\colon m_B(x)=x\}
\]
is an isolated set of fixed points of $m_B$ and $\ast\notin K$.
\end{cor}
\begin{proof}
It suffices to prove that~$\ast$ is not an accumulation point of~$K$. Suppose to
the contrary
that $z_n\in K$ and $z_n\to\ast$ in $C_{p-1}\cap C_0/C_{p-1}\cap C_0^-$. 
Passing to a subsequence, $z_n\to z$ in the compact set $C_{p-1}\cap C_0$, and
$z\in C_0^-$. By Proposition~\ref{prop:mper}, the whole trajectory of every~$z_n$ 
lies in~$B$. Since~$B$ is closed and~$\phi$ is continuous, the whole trajectory
of~$z$ lies in~$B$, and therefore~$z$ belongs to the invariant part of~$B$. But
$z\in C_0^-\cap C_{p-1}\subset C_0^-\setminus C_1\subset B^-$ (the loop condition
gives $C_{p-1}\cap C_0\cap C_1=\emptyset$), and points of~$B^-$ leave~$B$ immediately, 
a contradiction.
\end{proof}

\subsection{A theorem on the existence of periodic orbits}

We finally define
\[
h_B:=h_{C_{p-1}}\circ \ldots \circ h_{C_0}\colon 
\widetilde{H}(C_{p-1}\cap C_0/C_{p-1}\cap C_0^-)
\to  \widetilde{H}(C_{p-1}\cap C_0/C_{p-1}\cap C_0^-),
\]
which is the composition of the transfers along the
loop $(C_0,\ldots,C_{p-1})$.

\begin{thm}
\label{thm:B}
Assume both
$C_{p-1}\cap C_0$ and $C_{p-1}\cap C_0^-$ are ANRs. Then
\[
\ind(m_B,K)=\Lef(h_B).
\]
In particular, 
if $\Lef(h_B)\neq 0$,
then there is a periodic orbit inside $B$ and its basic period is given in Proposition~\ref{prop:mper}.
\end{thm}

\begin{proof} 
Let $t_0>0$ be as in~\eqref{eq:t0}, and let $\varrho\colon [0,\infty)\to [0,1]$ be a continuous function such that $\varrho(0)=1$
and $\varrho(t)=0$ if $t\geq t_0$. 
Below we treat $S^1$ as a pointed space with the base point $1$.
Set 
\[
Y:=(C_{p-1}\cap C_0/C_{p-1}\cap C_0^-)\vee S^1.
\] 
Define a map $\hat m\colon Y\to Y$ by the formula
\[
\hat m(y):=\begin{cases}
\phi(y,T(y)),&\text{if $y\in C_{p-1}\cap C_0\setminus C_0^-$, $T(y)$ is defined,}\\
 &\quad\text{and $\phi(y,T(y))\in C_{p-1}\cap C_0\setminus C_0^-$},
\\
-y ,&\text{if $y\in S^1$},
\\
\exp  \pi i\varrho(\tau_B(y))&\text{elsewhere}.
 \end{cases}
\]
We put $\tau_B(\ast):=0$, the value of~$\tau_B$ on the collapsed set $C_{p-1}\cap C_0^-$, 
and $\varrho(\infty):=0$. In fact $\tau_B(y)<\infty$ for every $y\neq\ast$ mapped by the
third formula, since the iteration $\xi_0(y),\xi_1(y),\ldots$ stops at a point of~$B^-$, 
by Proposition~\ref{prop:loop}.

The map~$\hat m$ is continuous. For this, write 
$Q:=C_{p-1}\cap C_0/C_{p-1}\cap C_0^-$. On the open set $m_B^{-1}(Q\setminus\{\ast\})$,
$\hat m=m_B$ is continuous. A point~$y$ of this set satisfies $\tau_B(y)>T(y)\ge t_0$, by the
choice of~$t_0$ (the trajectory needs a time $\ge t_0$ to reach $C_0\cap C_1$). The other
points of~$Q$ are mapped by the third formula, which is continuous because~$\tau_B$ is
(Proposition~\ref{prop:block}). It remains to consider a point $y\neq\ast$ with
$m_B(y)=\ast$ that is a limit of points~$y_n$ with $m_B(y_n)\neq\ast$. If the trajectory
of~$y$ completes the loop and $\xi_p(y)\in C_{p-1}\cap C_0^-\subset B^-$, then 
$\tau_B(y)=T(y)\ge t_0$ and $\hat m(y)=1=\hat m(\lim y_n)$ in $Y$, since
$\phi(y_n,T(y_n))\to \xi_p(y)$, which is collapsed to~$\ast=1$. Otherwise the iteration for~$y$
stops at a point $\xi_{i+1}(y)\notin C_i\cap C_{i+1}\setminus C_{i+1}^-$, $i\le p-1$, where 
either $\xi_{i+1}(y)\notin C_{i+1}$, or $i<p-1$, $\xi_{i+1}(y)\in C_{i+1}^-$, and then 
$\phi(\xi_{i+1}(y),\tau_{C_{i+1}}(\xi_{i+1}(y)))=\xi_{i+1}(y)\notin C_{i+2}$ (the loop condition). 
This case does not occur. The points~$y_n$ complete the loop, and therefore $\xi_k(y_n)\in C_{k-1}\cap C_k$ 
for all~$k$. Moreover, $\xi_k(y_n)\to\xi_k(y)$ for $k\le i+1$, and in the second case also
$\xi_{i+2}(y_n)\to\phi(\xi_{i+1}(y),\tau_{C_{i+1}}(\xi_{i+1}(y)))=\xi_{i+1}(y)$, since the 
maps $z\mapsto\phi(z,\tau_{C_k}(z))$ are continuous on~$C_k$ (Proposition~\ref{prop:block}). As~$C_{i+1}$ 
and~$C_{i+2}$ are closed, we get $\xi_{i+1}(y)\in C_{i+1}$, and in the second case also $\xi_{i+1}(y)\in C_{i+2}$, 
a contradiction. Finally, $\tau_B$ is continuous and vanishes on $C_{p-1}\cap C_0^-$, so that
$\tau_B<t_0$ in a neighborhood of~$\ast$. Since $\tau_B>t_0$ on $m_B^{-1}(Q\setminus\{\ast\})$, all points of this
neighborhood are mapped by the third formula, and $\tau_B\to0$ gives $\hat m\to-1=\hat m(\ast)$.
Let $\hat m_{(Y,S^1)}\colon (Y,S^1)\to (Y,S^1)$ and $\hat m_{S^1}\colon S^1\to S^1$ be
the maps induced by~$\hat m$ (hence~$\hat m_{S^1}$ is equal to~$-\operatorname{id}_{S^1}$).
By the excision,
\[
C_{p-1}\cap C_0/C_{p-1}\cap C_0^-= Y/S^1.
\]
Since all spaces under consideration are compact ANRs, $H(\hat m_{(Y,S^1)})$ is conjugated 
to~$\widetilde{H}(m_B)$. 
Moreover, $\hat m_{S^1}$ has no fixed points, hence by the Lefschetz fixed point theorem,
\[
\Lambda(\hat m)=\Lambda(\hat m_{(Y,S^1)})+\Lambda(\hat m_{S^1})=\widetilde{\Lambda}(m_B)=\Lef(h_B).
\]
(Here~$\Lambda$ and~$\widetilde\Lambda$ denote the Lefschetz numbers of maps
and~$\Lef$ that of a graded linear map, see the appendix.) 
Since~$y$ is a fixed point of~$\hat m$ if and only if 
$y\in C_{p-1}\cap C_0\setminus C_0^-$ and $m_B(y)=y$, the set~$K$ defined in 
Corollary~\ref{cor:fps} is equal to the set of all fixed points of~$\hat m$, hence 
the Lefschetz theorem implies
\[
\ind(\hat m,K)=\Lambda(\hat m).
\]  
Since~$\hat m$ and~$m_B$ coincide on the open set $m_B^{-1}(Q\setminus\{\ast\})$, 
which contains~$K$ and is open in~$Y$,
 \[
\ind(m_B,K)=\ind(\hat m,K)
\]
and the theorem is proved.
\end{proof}

\section{Symbolic dynamics in the Lorenz block}
\label{sec:lorenz}
\subsection{The Lorenz block}
\begin{figure}[tbp]
\begin{center}
\includegraphics{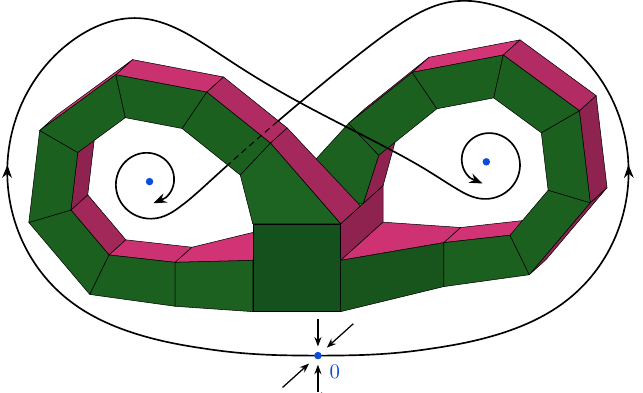}
\end{center}
\caption{A Lorenz block (purely schematic) with the origin~$0$ and its stable directions, the 
two equilibria encircled by the two tubes, and the two branches of the unstable manifold of 
the origin. Each branch winds once around the nearer equilibrium and then spirals into the 
other one. One of them passes in front of the junction, the other behind it, where it is 
dashed. Exit faces are shown in shades of magenta, entrance faces in shades of green.}\label{fig:lor}
\end{figure}
\begin{figure}[tbp]
\begin{center}
\includegraphics{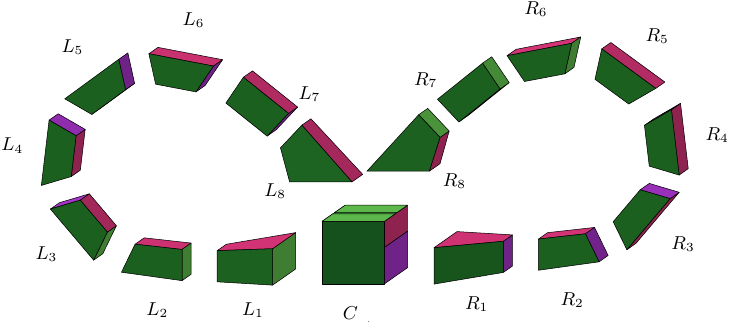}
\end{center}
\caption{Exploded view of the partition of the Lorenz block of Figure~\ref{fig:lor} into the 
central segment~$C$, the left-hand segments $L_1,\dots,L_8$ and the right-hand segments 
$R_1,\dots,R_8$, which are moved slightly apart (purely schematic). In the gaps, the faces 
along which consecutive segments are glued become visible. The out-slices (exit faces) in a 
violet shade of magenta and the in-slices (entrance faces) in light green. The bands on the top face of~$C$ 
are glued to $L_8$ and~$R_8$, and the lower parts of its left and right faces are glued 
to~$L_1$ and~$R_1$.}\label{fig:por}
\end{figure}

                  
Figure~\ref{fig:lor} depicts a block $\bf B$ for some flow $\phi$ in $\mathbb R^3$.
We call it a \emph{Lorenz block}, since         
we conjecture that, up to a homeomorphism, it is a block for the 
system \eqref{eq:lor} for $\sigma=10$, $b=8/3$, and (at least) some values
of~$r$ between $\approx13.926$ and $\approx24.74$. In this range the origin has
one unstable and two stable directions and the two symmetric stationary points
are stable. Both of these properties hold for all $1<r<r_H\approx24.74$, where~$r_H$ 
is the Hopf value at which the two stationary points lose their stability. In addition, 
a nontrivial chaotic invariant set exists, which is born in the homoclinic explosion
at $r\approx13.926$. It is a saddle for $r<24.06$ and becomes attracting at $r\approx24.06$, 
see the introduction. The three
stationary points, together with corresponding trajectories, are shown in
Figure~\ref{fig:lor}, 
compare~\cite{sparrow,strogatz}. For $r=18$ a block of this type is constructed
explicitly in Section~\ref{sec:r18}, and its properties are verified by a computer-assisted
proof, summarized in Theorem~\ref{thm:chaos18}. In the view of Figure~\ref{fig:lor}, the flow moves 
clockwise on the left-hand tube and counterclockwise on the right-hand one. 
We partition $\bf B$ into left-hand segments $L_1,\ldots,L_8$,
right-hand segments $R_1,\ldots,R_8$ and the central segment $C$, as shown in
Figure~\ref{fig:por}. We emphasize that Figures~\ref{fig:lor} and~\ref{fig:por} are purely
schematic. Like the system~\eqref{eq:lor}, the block shown there is symmetric under the 
rotation $(x,y,z)\mapsto(-x,-y,z)$ by the angle~$\pi$ about the $z$-axis, but the actual 
block constructed in Section~\ref{sec:r18} looks different. 
For example, its tubes arrive at the top of the junction and leave it at its bottom, 
see Figures~\ref{fig:schematic} through~\ref{fig:sections}.
All segments in the figure are \emph{curvilinear hexahedra}, i.e., they are homeomorphic to a cube, with six curved
faces, their exit and entrance sets consist of three faces each, and all
pairs of intersecting segments are contiguous. The number of segments in each of the two tubes is inessential. It was convenient to
draw eight. The following definition lists the properties of the figure that are used below.

\begin{defn}
\label{def:lorenz}
Let $\phi$ be a local flow on a metrizable space $X$, and let $m\ge2$. A compact set ${\bf B}\subset X$ together with a
decomposition
\[
{\bf B}=C\cup L\cup R,\qquad L:=L_1\cup\ldots\cup L_m,\quad R:=R_1\cup\ldots\cup R_m,
\]
into segments $C$, $L_k$, $R_k$ is called a \emph{Lorenz block} if the following hold.
\begin{itemize}
\item[(L1)] The pairs
\begin{gather*}
(C,L_1),\ (L_k,L_{k+1})\ (1\le k<m),\ (L_m,C),\\ (C,R_1),\ (R_k,R_{k+1})\ (1\le k<m),\ (R_m,C)
\end{gather*}
are contiguous, any two segments that do not form one of these pairs are disjoint, and no point of $\bf B$ lies in three
of the segments.
\item[(L2)] For each pair $(Z,Z')$ in (L1), the sets $\Pi:=Z\cap Z'$ and $\Pi\cap Z'^-$ are compact ANRs, and
    the relative homology $H(\Pi,\Pi\cap Z'^-)$ is one-dimensional and concentrated in degree~$1$.
\item[(L3)] The transfers of the triples
\begin{gather*}
(C,L_1,L_2),\ \ (L_{k-1},L_k,L_{k+1})\ (1<k<m),\ \ (L_{m-1},L_m,C),\\ (L_m,C,L_1),\ \ (L_m,C,R_1),
\end{gather*}
and of the triples obtained from them by exchanging $L$ and $R$, are isomorphisms.
\end{itemize}
\end{defn}

By (L1), the segments $C$, $L_1,\dots,L_m$, $R_1,\dots,R_m$ form a chain, hence $\bf B$ is a block by
Proposition~\ref{prop:glue}. Moreover, $(C,L_1,\dots,L_m)$ and $(C,R_1,\dots,R_m)$ are loops, the triples in (L3) are
contiguous, and $L\cap R=\emptyset$. We call~$L$ and~$R$ the left and the right \emph{tube} of~$\bf B$, respectively.
For the triples inside a loop, (L3) can often be verified with
Corollary~\ref{cor:homeo}. For the four junction triples $(L_m,C,L_1)$, $(L_m,C,R_1)$, $(R_m,C,L_1)$, $(R_m,C,R_1)$, a
homeomorphism as in Corollary~\ref{cor:homeo} need not be available, since $C$ is entered through both $L_m\cap C$ and
$R_m\cap C$. Here the transfer has to be determined differently, such as for
example from the combinatorics of the exit set of
$C$ as in Lemma~\ref{lem:chambertransfer} below.

\subsection{The return map and the itinerary}
\label{ssec:symb}
Let $\bf B$ be a Lorenz block, $S$ its invariant part, and define
\[
D_L:=C\cap L_1,\quad D_R:=C\cap R_1,\quad A_L:=L_m\cap C,\quad A_R:=R_m\cap C,
\]
and $A:=(A_L\cup A_R)\cap S$.
By (L1), the first four of these sets are pairwise disjoint. Let $\Sigma$ be the \emph{shift space} on two symbols $L$ and $R$, i.e.
\[
\Sigma:=\{L,R\}^\mathbb Z
\]
endowed with the Tychonoff product topology. Each element of $\Sigma$ is represented by a sequence
\[
(\ldots,s_{-2},s_{-1}.s_0,s_1,s_2,\dots),
\]
where $s_i$ is equal to $L$ or $R$, and the dot indicates the $0$-th place in the sequence. The
\emph{shift map} $\theta\colon \Sigma\to \Sigma$ is given by
\[
\theta(\ldots,s_{-1}.s_0,s_1,\ldots):=(\ldots,s_{-1},s_0.s_1,\ldots).
\]
In a segment list given as in~(L1), the \emph{successors} of~$L_k$ and~$R_k$ 
are~$L_{k+1}$ and~$R_{k+1}$, for all $k<m$, the successor of~$L_m$ and~$R_m$
is~$C$, and the two successors of~$C$ are~$L_1$ and~$R_1$. Then we have the 
following result.

\begin{prop}
\label{prop:return}
Let $\bf B$ be a Lorenz block. Then the following statements hold.
\begin{itemize}
\item[(a)] We have $S\cap\partial{\bf B}=\emptyset$. Every $x\in S$ lies in a 
    segment~$Z$ with $x\notin Z^-$, and then $\phi(x,\tau_Z(x))\in S$ lies in 
    a successor~$Z''$ of~$Z$, and not in~$Z''^-$.
\item[(b)] The forward and the backward trajectory of every $x\in S$ meet the
    set~$A$, and $S=\phi(A\times\mathbb R)$. The first return time 
    $t_A(x):=\min\{t>0\colon\phi(x,t)\in A\}$ is finite and continuous on~$A$, 
    and the first return map $\alpha(x):=\phi(x,t_A(x))$ is a homeomorphism of~$A$.
\item[(c)] The itinerary map $\pi\colon A\to\Sigma$ defined by setting $\pi(x)_n:=L$ if 
    $\alpha^n(x)\in A_L$ and $\pi(x)_n:=R$ if $\alpha^n(x)\in A_R$ for $n\in\mathbb Z$,
    is continuous, and $\pi\circ\alpha=\theta\circ\pi$, i.e., the diagram
\[
\begin{tikzcd}
A \ar[r,"\alpha"] \ar[d,"\pi"] & A \ar[d,"\pi"]
\\
\Sigma \ar[r,"\theta"] & \Sigma
\end{tikzcd}
\]
commutes.
\end{itemize}
\end{prop}

\begin{proof}
(a) Points of~${\bf B}^-$ (${\bf B}^+$) leave~$\bf B$ immediately in forward (backward) time,
and therefore $S\cap\partial{\bf B}=\emptyset$. By Proposition~\ref{prop:glue},
a point of~$\bf B$ lies in~${\bf B}^-$ if and only if it lies in~$Z^-$ for
every segment~$Z$ containing it. Let $x\in S$. If~$x$ lies in a single segment~$Z$, 
then $x\notin Z^-$. If~$x$ lies in two segments, they form a pair $(Z,Z')$ of~(L1), 
which implies $x\in Z\cap Z'\subset Z^-$, hence $x\notin Z'^-$. Now let $x\in Z\setminus Z^-$, 
and  $y:=\phi(x,\tau_Z(x))$. Then $y\in Z^-\cap S$, and $\tau_Z(x)<\infty$ since~$Z$ is a 
segment. Since $y\notin{\bf B}^-$, the point~$y$ lies in a second segment~$Z''$ with 
$y\notin Z''^-$. If~$Z''$ were a predecessor of~$Z$, i.e., $(Z'',Z)$ a pair of~(L1), 
then $y\in Z''\cap Z\subset Z''^-$, a contradiction. Hence~$Z''$ is a successor
of~$Z$.

(b) Let $x\in S$. Iterating~(a), the forward trajectory of~$x$ passes from segment to 
successor, and after at most~$m+1$ exit times it leaves~$L_m$ or~$R_m$ at a point of 
$(A_L\cup A_R)\cap S=A$. The same argument in backward time, with entrance sets, gives 
the backward statement, and $S=\phi(A\times\mathbb R)$ follows.

Let $x\in A$ be arbitrary, without loss of generality $x\in A_L$. Then $x\in L_m\cap C$,
and by~(a) one obtains $x\notin C^-$. Let $x_0:=x$, $Z_0:=C$, and
$x_{k+1}:=\phi(x_k,\tau_{Z_k}(x_k))$, as well as $Z_k:=L_k$ for $1\le k\le m$ 
if $x_1\in D_L$ and $Z_k:=R_k$ if $x_1\in D_R$.
By~(a), we have both the inclusion $x_{m+1}\in A$ and
\[
t_A(x)=\sum_{k=0}^m\tau_{Z_k}(x_k).
\]
Indeed, the trajectory does not meet~$A$ at an earlier positive time. The
intersection $A_L\cup A_R\subset C^+$ cannot be reached by a trajectory that stays 
in~$C$ before, and~$A$ is disjoint from $L_1,\dots,L_{m-1},R_1,\dots,R_{m-1}$, and 
reached in~$L_m$ (resp.\ $R_m$) only at the exit point. The exit-time functions are 
continuous in view of Proposition~\ref{prop:block}, and~$D_L$ and~$D_R$ are disjoint 
closed sets. Thus, the choice of $Z_1,\dots,Z_m$ is locally constant on~$A$.
Hence~$t_A$ and~$\alpha$ are continuous. The same argument in backward time shows 
that~$\alpha$ is invertible with a continuous inverse. Finally, $\alpha$ maps~$A$ 
onto~$A$ because the backward trajectories of points of~$S$ meet~$A$.

(c) The intersections $A\cap A_L$ and $A\cap A_R$ are disjoint closed subsets 
of~$A$ with union~$A$, and therefore every coordinate of~$\pi$ is locally constant
along the continuous maps~$\alpha^n$. Consequently, the map~$\pi$ is continuous for
the product topology. The relation $\pi\circ\alpha=\theta\circ\pi$ holds by definition.
\end{proof}

Thus $\pi(x)_0$ records whether $x$ arrives at $C$ from $L_m$ or from $R_m$, and $\pi(x)_1$ whether the trajectory of $x$
continues from $C$ into $L_1$ or into $R_1$. The surjectivity of $\pi$ stated in Theorem~\ref{thm:lor} is expressed as
``$\alpha$ is \emph{semiconjugate} to the full shift on two symbols''.

\subsection{Cyclic covers}
\label{ssec:covers}
A periodic orbit that follows, say, the left tube once and the right tube once passes through $C$ twice, so it does
not follow a loop of segments in the sense of Section~\ref{sec:loops}, see Remark~\ref{rem:selfint}. We therefore unfold $\bf B$ in a cyclic cover of a neighborhood.

\begin{lem}[Cyclic covers]
\label{lem:cover}
Let $\bf B$ be a Lorenz block and $p\ge1$. There are an open neighborhood~$U$
of~$\bf B$, a $p$-sheet covering $\varpi\colon\widetilde U\to U$, and a local
flow~$\widetilde\phi$ on~$\widetilde U$ with
$\varpi(\widetilde\phi(\tilde x,t))=\phi(\varpi(\tilde x),t)$, such that, for
every segment~$Z$ of~$\bf B$, $\varpi^{-1}(Z)$ is the disjoint union of~$p$
copies~$Z(n)$, $n\in\mathbb Z_p$, each of which is mapped homeomorphically
onto~$Z$ by~$\varpi$. In addition, the following hold.
\begin{itemize}
\item[(i)] $C(n)$ meets~$L_1(n')$, $R_1(n')$ if and only if $n'=n$, and~$L_m(n)$, $R_m(n)$
    meet~$C(n')$ if and only if $n'=n+1$. Moreover, $L_k(n)$ meets~$L_{k+1}(n')$, and~$R_k(n)$
    meets~$R_{k+1}(n')$, if and only if $n'=n$. Copies of disjoint segments are
    disjoint, and different copies of the same segment are disjoint.
\item[(ii)] Every copy is a segment for~$\widetilde\phi$. If two copies~$Z(n)$
    and~$Z'(n')$ intersect, then~$\varpi$ maps $Z(n)\cap Z'(n')$ onto $Z\cap Z'$, 
    and~$(Z(n),Z'(n'))$ is a contiguous pair whenever~$(Z,Z')$ is.
\item[(iii)] If $Z(n)$, $Z'(n')$, $Z''(n'')$ are copies such that 
    $Z(n)\cap Z'(n')\neq\emptyset\neq Z'(n')\cap Z''(n'')$
    and $(Z,Z',Z'')$ is a contiguous triple, then $(Z(n),Z'(n'),Z''(n''))$ is a 
    contiguous triple as well, and~$\varpi$ conjugates its translation map~$m_{Z'(n')}$
    to the translation map~$m_{Z'}$ of $(Z,Z',Z'')$. In particular, the transfers agree 
    under the isomorphisms induced by~$\varpi$.
\end{itemize}
\end{lem}

\begin{proof}
Since $L_1\cap L_m\cap C=\emptyset$ by (L1), the closed sets~$D_L$ and~$A_L$ are disjoint. 
By Urysohn's lemma there is a continuous function $t_L\colon L\to[0,1]$ with~$t_L=0$ 
on~$D_L$ and $t_L=1$ on~$A_L$. Define~$t_R$ analogously. Let
$f\colon{\bf B}\to S^1\subset\mathbb C$ be given by $f:=1$ on $C$, $f:=\exp(2\pi i\,t_L)$ 
on~$L$ and $f:=\exp(2\pi i\,t_R)$ on~$R$. This is well-defined and continuous,
since~$C$, $L$ and $R$ are closed, $L\cap R=\emptyset$, and $C\cap L=D_L\cup A_L$,
where $\exp(2\pi i\,t_L)=1$. Similarly for~$R$. Since~$S^1$ is an ANR, the map~$f$ 
extends to a continuous map $\hat f\colon U\to S^1$ on an open neighborhood~$U$ 
of~$\bf B$~\cite{borsuk}. Let
\[
\widetilde U:=\{(x,w)\in U\times S^1\colon w^p=\hat f(x)\},\qquad \varpi(x,w):=x.
\]
This is the pullback of the $p$-sheet covering $S^1\ni z\mapsto z^p\in S^1$
along~$\hat f$, hence a $p$-sheet covering~\cite[Ch.~2, Sec.~8]{spanier}. For $(x,w)\in\widetilde U$ and $t\in I_x$,
the existence interval of~$x$ from Section~\ref{sec:basic}, 
with $\phi(x,[0,t])\subset U$ (or $\phi(x,[t,0])\subset U$), let~$w(\cdot)$ be the
unique continuous path with $w(0)=w$ and $w(s)^p=\hat f(\phi(x,s))$, and set
$\widetilde\phi((x,w),t):=(\phi(x,t),w(t))$. By the uniqueness and the continuous 
dependence of lifts (homotopy lifting), $\widetilde\phi$ is a local flow on~$\widetilde U$,
and $\varpi\circ\widetilde\phi=\phi\circ\varpi$.

With $\zeta:=\exp(2\pi i/p)$ set
\[
C(n):=C\times\{\zeta^n\},\quad L_k(n):=\{(x,\zeta^n e^{2\pi i\,t_L(x)/p})\colon x\in L_k\},\]\[
R_k(n):=\{(x,\zeta^n e^{2\pi i\,t_R(x)/p})\colon x\in R_k\}.
\]
These sets lie in~$\widetilde U$, since $\hat f=f$ on~$\bf B$. For each segment~$Z$, 
$\varpi^{-1}(Z)$ is the disjoint union of the~$p$ copies~$Z(n)$, and~$\varpi|_{Z(n)}$ 
is a homeomorphism onto~$Z$, whose inverse is given by the formulas.
Statement~(i) follows from the formulas, together with the fact that the
sets~$D_L=C\cap L_1$, $A_L=L_m\cap C$, and~$L_k\cap L_{k+1}$ are nonempty, since
they are intersections of proper pairs. A point $x\in D_L$ has $t_L(x)=0$, and
therefore its lifts in~$C(n)$ and~$L_1(n')$ coincide if and only if $n'=n$. A point
$x\in A_L$ has $t_L(x)=1$, and therefore its lift in~$L_m(n)$ is $(x,\zeta^{n+1})\in
C(n+1)$. A point $x\in L_k\cap L_{k+1}$ has the same lift in~$L_k(n)$ and~$L_{k+1}(n)$,
and therefore its lifts in~$L_k(n)$ and~$L_{k+1}(n')$ coincide if and only if $n'=n$.
Finally, two different copies of the same segment have different second
coordinates over every point.

(ii) Let $\widetilde K\subset\widetilde U$ be compact and let~$\varpi$ be injective 
on~$\widetilde K$. Then~$\varpi$ is injective on a neighborhood of~$\widetilde
K$.
Otherwise there are $\tilde x_j\neq\tilde y_j$ with $\varpi(\tilde x_j)=\varpi(\tilde y_j)$ 
converging (after passing to subsequences) to points of~$\widetilde K$ with the same
image, hence to the same point, which contradicts the fact that~$\varpi$ is a local 
homeomorphism. Since~$\varpi$ is open, it maps a neighborhood~$\widetilde N$ of~$\widetilde K$ 
homeomorphically onto an open neighborhood~$N$ of $\varpi(\widetilde K)$, and it maps trajectory 
pieces of~$\widetilde\phi$ in~$\widetilde N$ onto trajectory pieces of~$\phi$
in~$N$. In view of~(i), $\varpi$ is injective on every copy and on the union of 
two intersecting copies, and it maps $Z(n)\cap Z'(n')$ onto $Z\cap Z'$. By locality, $Z(n)$
is a block, $\varpi(Z(n)^\pm)=Z^\pm$, and every full trajectory in~$Z(n)$ is mapped onto a 
full trajectory in~$Z$, and therefore the invariant part of~$Z(n)$ is empty. In the same
way $Z(n)\cup Z'(n')$ is a block, and the pair $(Z(n),Z'(n'))$ is proper if~$(Z,Z')$ is.

(iii) The triple intersection is empty, since it is mapped into $Z\cap Z'\cap Z''=\emptyset$. 
The translation map of~$Z'$ in $(Z,Z',Z'')$ is determined by~$\phi$ on a
neighborhood~$N$ of~$Z'$ and by the sets $Z\cap N$ and $Z''\cap N$. It is
built from~$Z'$, $Z'^-$, $\tau_{Z'}$, $Z\cap Z'$, $Z\cap Z'^-$, $Z'\cap Z''$, 
and~$Z'\cap Z''^-$, which are all local. By~(i), $Z'(n')$ meets only one copy
of~$Z$ and one copy of~$Z''$. Choose~$\widetilde N$ as in~(ii) for~$\widetilde
K:=Z'(n')$ and so small that it misses all copies disjoint from~$Z'(n')$. 
Then~$\varpi$ maps~$\widetilde N\cap Z(n)$ onto~$N\cap Z$ and $\widetilde N\cap Z''(n'')$
onto~$N\cap Z''$, and it conjugates~$\widetilde\phi$ to $\phi$~there. Hence it
conjugates~$m_{Z'(n')}$ to~$m_{Z'}$.
\end{proof}

\subsection{A theorem on symbolic dynamics}

After these preparations, we can finally present our main theoretical result
on the existence of chaos within a Lorenz block.

\begin{thm}[Chaos in the Lorenz block]
\label{thm:lor}
Let $\bf B$ be a Lorenz block, and let $A$, $\alpha$ and $\pi$ be as in
Proposition~\ref{prop:return}. Then the following hold.
\begin{itemize}
\item[(a)] For every periodic sequence $s\in\Sigma$ with basic period~$p$, 
    there is a periodic point $x_s\in A$ of~$\alpha$ with basic period~$p$ 
    and~$\pi(x_s)=s$, and this point lies on a periodic orbit of~$\phi$.
\item[(b)] The map~$\pi$ is surjective, and therefore the map~$\alpha$ is
    semiconjugate to the full shift on two symbols.
\end{itemize}
\end{thm}

\begin{proof}
(a) Assume that the sequence $s=(\ldots,s_{-1}.s_0,s_1,\ldots)$ has basic period~$p$. 
For a symbol $\varsigma\in\{L,R\}$ write~$\varsigma_k$ for~$L_k$
resp.\ $R_k$, and $A_\varsigma$ for~$A_L$ resp.\ $A_R$. Take the cover of
Lemma~\ref{lem:cover} for this~$p$, and consider the sequence of $p(m+1)\ge3$ 
copies
\begin{multline*}
\bigl(C(0),(s_0)_1(0),\ldots,(s_0)_m(0),\,C(1),(s_1)_1(1),\ldots,(s_1)_m(1),\\ 
C(2),\ldots,(s_{p-1})_1(p-1),\ldots,(s_{p-1})_m(p-1)\bigr).
\end{multline*}
In view of Lemma~\ref{lem:cover}(i),(ii), consecutive copies, including the last and the 
first one, form contiguous pairs. Two copies of the sequence that intersect project to 
intersecting segments, which form a pair of~(L1). By Lemma~\ref{lem:cover}(i), the two 
copies are then consecutive in the sequence. No point lies in three copies, since
its image would lie in three segments (different copies of the same segment are disjoint). 
Hence the sequence is a loop. Denote the union of its copies by~${\bf B}_s$. For example, 
for the sequence~$s$ of period~$2$ with $s_0=L$, $s_1=R$, and $m=4$, as in
Section~\ref{sec:r18}, the loop consists of the ten copies $C(0),L_1(0),\dots,L_4(0),C(1),R_1(1),
\dots,R_4(1)$ in the two-sheet cover. Thus the corresponding trajectory passes~$C$ twice,
but the two passages lie in different sheets.

In view of Lemma~\ref{lem:cover}(iii), the translation maps of the loop are conjugate to 
those of the triples $((s_{n-1})_m,C,(s_n)_1)$, $(C,(s_n)_1,(s_n)_2)$, \dots, 
$((s_n)_{m-1},(s_n)_m,C)$ of~$\bf B$, and thus due to~(L2) and~(L3) every
transfer of the loop is an isomorphism between one-dimensional spaces concentrated 
in degree~$1$. Hence~$h_{{\bf B}_s}$ is an isomorphism of a one-dimensional space
concentrated in degree~$1$, and
\[
\Lef(h_{{\bf B}_s})=-\operatorname{tr}h_{{\bf B}_s}\neq0.
\]
The intersection of the last and the first copy, and its intersection with the exit 
set of~$C(0)$, are mapped homeomorphically onto $(s_{p-1})_m\cap C$ and $(s_{p-1})_m\cap C^-$, 
which are compact ANRs by~(L2). In view of Theorem~\ref{thm:B} and Proposition~\ref{prop:mper}, 
there is a fixed point~$\tilde x$ of~$m_{{\bf B}_s}$ in $(s_{p-1})_m(p-1)\cap C(0)$, whose 
trajectory is periodic, lies in~${\bf B}_s$, and passes the loop once. Its image
under~$\varpi$ is a periodic orbit of~$\phi$ in~$\bf B$, hence in~$S$, through 
$x:=\varpi(\tilde x)\in A_{s_{p-1}}$, and therefore $x\in A$. This orbit passes~$C$, 
the tube~$s_0$, $C$, the tube~$s_1$, \dots, the tube~$s_{p-1}$, and then returns
to~$x$. According to Proposition~\ref{prop:return}, $\alpha^n(x)\in A_{s_{n-1}}$ for 
all~$n$, and thus $\alpha^p(x)=x$ and $\pi(x)_n=s_{n-1}$, i.e., $\pi(x)=\theta^{-1}(s)$. 
Now define $x_s:=\alpha(x)$. Then one has $\pi(x_s)=\theta(\pi(x))=s$, as well
as $\alpha^p(x_s)=x_s$. If 
$\alpha^q(x_s)=x_s$, then $\theta^q(s)=\pi(\alpha^q(x_s))=s$, and thus~$q$ is a multiple 
of~$p$. This implies that the basic period of~$x_s$ under~$\alpha$ is~$p$.

(b) The set~$A$ is compact and~$\pi$ is continuous due to
Proposition~\ref{prop:return}. This shows that the set~$\pi(A)$ is closed. In
view of~(a) it contains all periodic sequences, which are dense in~$\Sigma$. 
Hence $\pi(A)=\Sigma$.
\end{proof}

\section{A Lorenz block for \texorpdfstring{$r=18$}{r=18}}
\label{sec:r18}
In this section we construct an explicit Lorenz block for the system \eqref{eq:lor}
with
\[
\sigma=10,\qquad b=\tfrac83,\qquad r=18,
\]
and we verify by a computer-assisted proof that it is indeed a Lorenz block in the 
sense of Definition~\ref{def:lorenz}, and that Theorem~\ref{thm:lor} applies.
The result is Theorem~\ref{thm:chaos18} in Section~\ref{ssec:chaos18}, which
shows that the first return map to a section of the invariant part of the block 
is semiconjugate to the full shift on two symbols, and every periodic sequence of 
symbols is realized by a periodic orbit. Throughout this section,
\[
V(x,y,z):=\bigl(\sigma(y-x),\ x(r-z)-y,\ xy-bz\bigr)
\]
denotes the right-hand side of \eqref{eq:lor}, $\phi$ its flow, and
\[
M(x,y,z):=(-x,-y,z)
\]
the symmetry of \eqref{eq:lor}, i.e., we have $V\circ M=M\circ V$.

The constructed block is a union of about~$150{,}000$ explicit cells, namely tetrahedra and
ruled prisms, i.e., a \emph{cellular set} in the sense of Section~\ref{ssec:construction}. 
It consists of a junction segment~$C$ near the stable manifold of the origin and of 
two tubes, each of which follows one of the two symmetric periodic orbits~$\Gamma_\pm$ 
around one of the equilibria~$Q_\pm$. The left tube is cut into four segments~$L_1,\dots,L_4$,
and the right one into the segments $R_k=M(L_k)$. The construction described in Sections~\ref{ssec:dyn18} and~\ref{ssec:construction}
uses numerically computed trajectories, but the proof does not depend on how the
cells were found. The final block is \emph{defined} by the list of its vertices (exact
binary floating-point numbers, i.e., exact rationals) and cells, and all properties needed
for the proof are verified for this specific list in exact rational arithmetic, see
Section~\ref{ssec:computations}. The passage from these finite computations to the
hypotheses (L1)-(L3) of Definition~\ref{def:lorenz} is made by four lemmas,
which are the subject of Section~\ref{ssec:lemmas}. Finally, the data and the programs
are described in Section~\ref{ssec:code}.

\subsection{The dynamics at \texorpdfstring{$r=18$}{r=18} and the design of the block}
\label{ssec:dyn18}
\begin{figure}[tbp]
\begin{center}
\includegraphics[width=\textwidth]{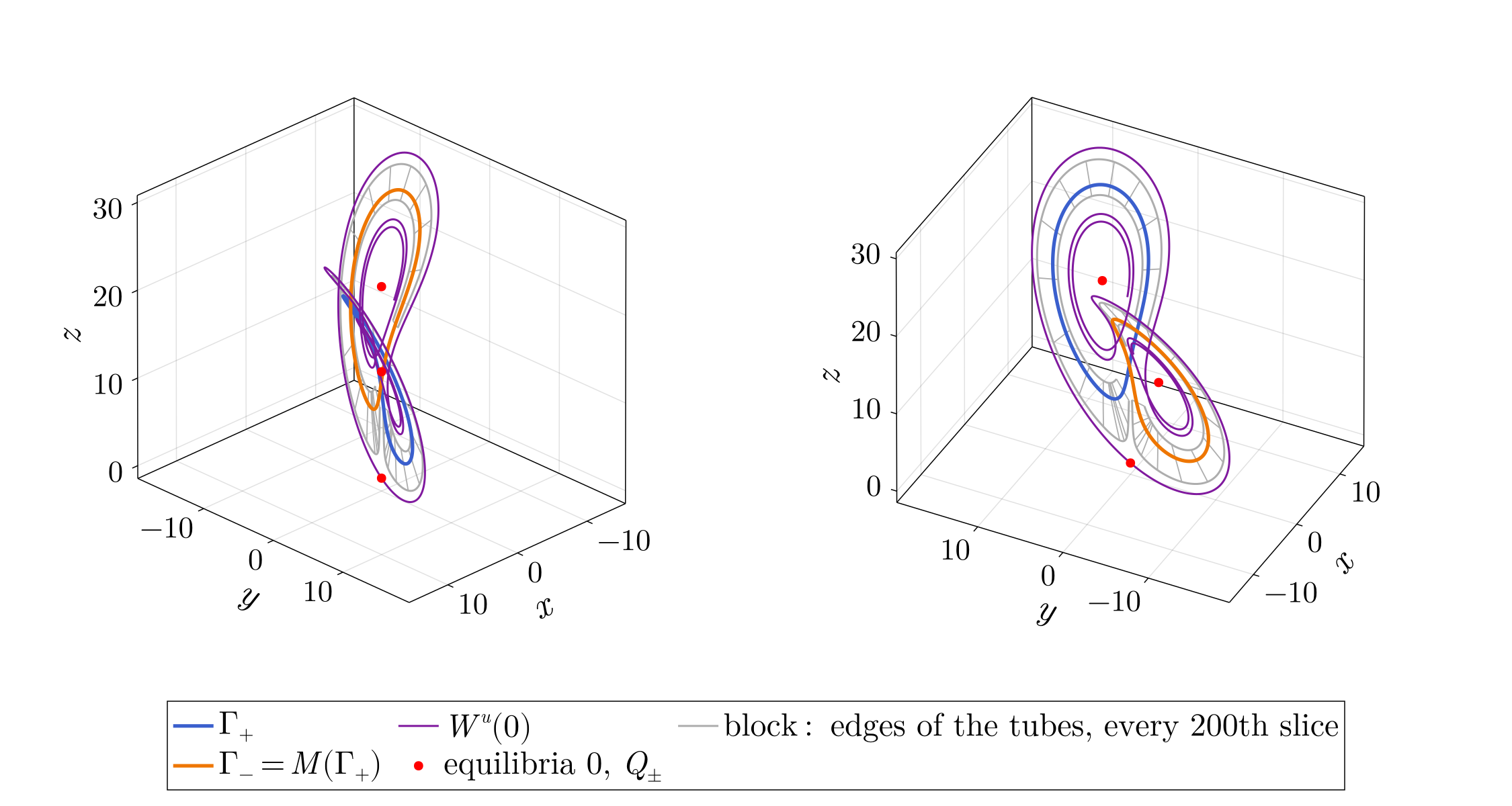}
\end{center}
\caption{The same objects, seen from two different directions: The periodic 
    orbits~$\Gamma_+$ (blue) and~$\Gamma_-=M(\Gamma_+)$ (orange), the two branches
    of the unstable manifold of the origin (purple, each branch makes one turn
    around the nearer equilibrium~$Q_\pm$ and then spirals into the opposite 
    one, $Q_\mp$, only the first turns are shown), the equilibria~$0$, $Q_\pm$ 
    (red), and the block (light gray, the two long edges of each tube and 
    every~200th slice). The parameter values are $\sigma=10$, $b=8/3$, $r=18$.}
\label{fig:dynorbits}
\end{figure}

At $r=18$ the origin is a saddle with eigenvalues $\lambda_u\approx 8.65$, $-b$, 
$\lambda_{ss}\approx-19.65$, i.e., it has a one-dimensional unstable
manifold~$W^u(0)$ and a two-dimensional stable manifold~$W^s(0)$, and the
equilibria $Q_\pm=(\pm\sqrt{b(r-1)},\pm\sqrt{b(r-1)},r-1)$ %
are stable foci. There is a pair of symmetric saddle-type periodic orbits~$\Gamma_+$ 
and~$\Gamma_-=M(\Gamma_+)$. The orbit~$\Gamma_+$ passes through
$(2.11799,\,0.02424,\,17)$, has period~$\approx1.03575$ and nontrivial Floquet
multipliers~$\approx1.942$ and~$\approx3.7\cdot10^{-7}$. Figure~\ref{fig:dynorbits} 
shows~$\Gamma_\pm$, the branches of~$W^u(0)$ (each of which, after one turn around
the nearer equilibrium, spirals into the opposite one, as is the case for
$13.926<r<24.06$~\cite{sparrow}), and the outline of the block.

\begin{figure}[tbp]
\begin{center}
\includegraphics[width=\textwidth]{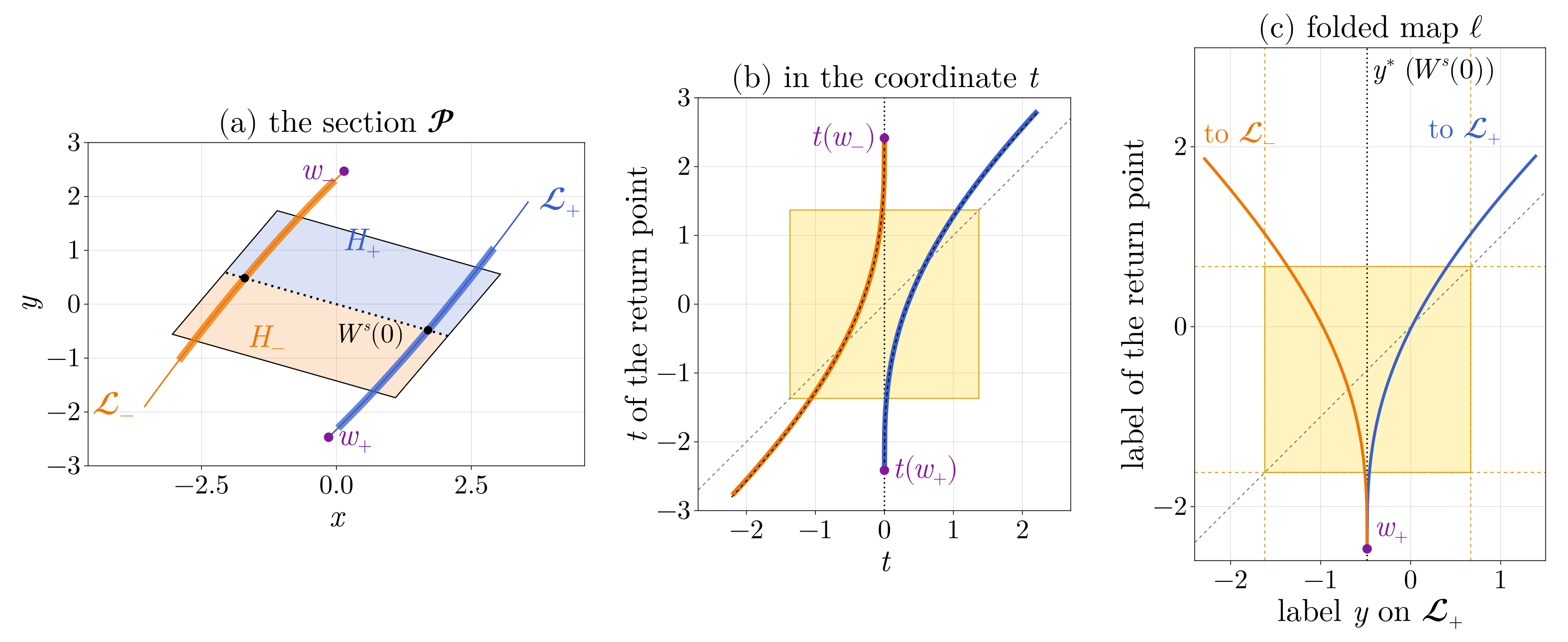}
\end{center}
\caption{The first return map to the section $\mathcal P=\{z=r-1,\ \dot z<0\}$ 
    at $r=18$ (numerical, not used in the proof), and its relation to the classical 
    picture~\cite[Fig.~3.2]{sparrow}. (a)~A parallelogram in~$\mathcal P$ (black outline) 
    containing pieces of the curves~$\mathcal L_+$ (blue) and $\mathcal L_-=M(\mathcal L_+)$ 
    (orange), onto which the return map contracts. The stable manifold~$W^s(0)$ (dotted) 
    cuts the parallelogram into the halves~$H_+$ and~$H_-$ and meets the curves at~$p^*$ 
    and~$M(p^*)$ (black). The return map takes~$H_+$ onto the thick blue strip along~$\mathcal L_+$
    and~$H_-$ onto the thick orange strip along~$\mathcal L_-$ (width exaggerated, the images lie
    within~$0.08$ of the curves). Each strip runs across the whole parallelogram and beyond, 
    starting at the first hit~$w_\pm$ of a branch of the unstable manifold~$W^u(0)$ (purple). 
    Hence the parallelogram is stretched across itself twice. (b)~The same in the
    coordinate~$t$, the signed distance from the line through~$p^*$
    and~$M(p^*)$. The return map on 
    $\mathcal L_+\cup\mathcal L_-$ is the classical Lorenz map~$f$ (colored: The graph computed
    from the points of~$\mathcal L_+$, black dashed: The graph computed from the points
    of~$\mathcal L_-$). The two graphs coincide up to plotting accuracy. The yellow
    square $[-1.369,1.369]^2$ corresponds to the window, i.e., to the $t$-range of the
    parallelogram in~(a), and each branch crosses it from bottom to top. The colors 
    indicate the curve on which points land, the jump at~$W^s(0)$ has the limits~$t(w_\pm)$, 
    and~$M$ acts as $t\mapsto-t$. (c)~The map~$\ell$ used in this paper, obtained from~(b) 
    by factoring out~$M$ and replacing the coordinate~$t$ by the label~$y$ 
    of~$\mathcal L_+$. Returns to~$\mathcal L_+$ 
    (blue, symbol~$L$) are recorded directly, and returns to~$\mathcal L_-$ (orange, 
    symbol~$R$) by the label of their mirror image under~$M$, which makes this branch
    decreasing. The dotted line is $y=y^*$, i.e., $W^s(0)$, where both branches tend to 
    the label of~$w_+$. The window $[y_-,y_+]=[-1.62,0.668]$ (yellow square, whose sides 
    are extended by the dashed lines) is crossed completely by both branches. In~(b) 
    and~(c), the dashed diagonal is the identity.}
\label{fig:lorenzmap}
\end{figure}

The design of the block is guided by the classical one-dimensional reduction.
More precisely, let $\mathcal P:=\{z=r-1,\ \dot z<0\}$. The first return map
to~$\mathcal P$ contracts very strongly (the stable multiplier of~$\Gamma_+$ 
is~$\approx3.7\cdot10^{-7}$) onto two curves~$\mathcal L_+\supset\Gamma_+\cap\mathcal P$ 
and $\mathcal L_-=M(\mathcal L_+)$, which we parametrize by the $y$-coordinate. We call the $y$-coordinate of a point
on~$\mathcal L_\pm$ its \emph{label}. The
curve~$\mathcal L_+$ meets~$W^s(0)$ at $y^*\approx-0.4834$. Points with $y>y^*$ return
to the curve~$\mathcal L_+$, while points with $y<y^*$ return to~$\mathcal L_-$. Recording
the label (i.e., the $y$-coordinate) of the return point (mirrored by~$M$ for returns to~$\mathcal L_-$) gives 
the one-dimensional map~$\ell$ shown in Figure~\ref{fig:lorenzmap}(c). More precisely,
for $y\neq y^*$ let~$p$ be the point of~$\mathcal L_+$ with label~$y$, and let~$q$ be its
image under the first return map. Then~$\ell(y)$ is the label of~$q$ if $q\in\mathcal L_+$,
and the label of $M(q)\in\mathcal L_+$ if $q\in\mathcal L_-$. Since~$M$ changes the sign
of the label, the left branch of~$\ell$ is decreasing. This flip is a matter of convenience:
Since the Lorenz equations are symmetric under~$M$, it suffices to follow the dynamics on
the single curve~$\mathcal L_+$, i.e., $\ell$ is the return map modulo~$M$. This matches
the construction of the block below, where only the tube~$L$ along~$\mathcal L_+$ is
designed, and the tube $R=M(L)$ is its mirror image. In particular, both branches
of~$\ell$ are compared with the same window on~$\mathcal L_+$, and their one-sided limits
at~$y^*$ coincide. For the
window $[y_-,y_+]=[-1.62,\,0.668]$ both branches of~$\ell$ cross the
window completely, i.e., we have
\[
\ell(y^*_+)<y_-,\quad \ell(y_+)>y_+,\quad \ell(y_-)>y_+,\quad \ell(y^*_-)<y_-,
\]
where $\ell(y^*_\pm):=\lim_{y\to y^*,\ \pm(y-y^*)>0}\ell(y)$ denote the one-sided
limits of~$\ell$ at its discontinuity~$y^*$. Numerically, these four inequalities hold
with the margins
\[
y_--\ell(y^*_+)\approx0.832,\enskip \ell(y_+)-y_+\approx0.363,\enskip
\ell(y_-)-y_+\approx0.363,\enskip y_--\ell(y^*_-)\approx0.832.
\]
For the first and the last margin, the one-sided limits were replaced by the values
of~$\ell$ at $y=y^*\pm10^{-7}$. Since the right branch of~$\ell$ is increasing and the
left one decreasing, the limits are even smaller than these values, so the true margins
are even larger. This is the one-dimensional picture of the
full shift on two symbols. We would like to emphasize that it is not used in the
proof. It only explains the choice of the window and of the arrival faces~$A_L$
and~$A_R$ of the junction below, and the signs of the transfers in
Lemma~\ref{lem:chambertransfer}.

Readers familiar with the classical picture~\cite[Fig.~3.2]{sparrow} may find the
following relation helpful, see Figure~\ref{fig:lorenzmap}(a),(b). The plane~$\mathcal P$ 
is the return plane used there. Let $p^*=(x^*,y^*,r-1)$ and~$M(p^*)$ be the points at
which~$\mathcal L_+$ and~$\mathcal L_-$ meet~$W^s(0)$. The line through them passes
through $(0,0,r-1)$, and we let~$t$ be the signed distance in~$\mathcal P$ from this line, i.e.,
\[
t(x,y,r-1):=\frac{x^*y-y^*x}{\sqrt{(x^*)^2+(y^*)^2}}.
\]
Since~$t$ is linear, one has $t\circ M=-t$. As 
in~\cite{sparrow}, consider a parallelogram in~$\mathcal P$ that contains the window on both 
curves. Ours is bounded by the lines $t=\pm1.369$ (the window has $t(y_-)\approx-1.369$ and
$t(y_+)\approx1.362$) and by two lines parallel to the window on~$\mathcal L_+$. The stable 
manifold~$W^s(0)$ cuts it into two halves~$H_\pm$. Numerically, the return map takes~$H_+$ to 
within~$0.08$ of~$\mathcal L_+$ and~$H_-$ to within~$0.08$ of~$\mathcal L_-$, in both cases onto 
a strip that runs across the whole parallelogram and beyond both of its ends. One end of each
strip is the first downward intersection $w_+\in\mathcal L_+$, resp.\ $w_-=M(w_+)\in\mathcal L_-$,
of a branch of~$W^u(0)$ with~$\mathcal P$, and the $t$-coordinates of the image of~$H_+$
range over $(t(w_+),1.80]$, where $t(w_+)\approx-2.414$. Thus the parallelogram is stretched across itself twice, which is 
the origin of the two symbols. In the coordinate~$t$, the return map restricted to 
$\mathcal L_+\cup\mathcal L_-$ is a single one-dimensional map. For $|t|\geq 0.05$, the graphs 
obtained from~$\mathcal L_+$ and from~$\mathcal L_-$ differ by less than~$0.02$. This is the 
one-dimensional Lorenz map~$f$ of~\cite{sparrow}. It is odd, it has two increasing branches and a 
discontinuity at $t=0$ with the one-sided limits~$t(w_\pm)$, and each branch crosses the 
square $[-1.369,1.369]^2$ from bottom to top. The map~$\ell$ is obtained from~$f$ in two steps. First, 
the symmetry~$M$ is factored out by following only the curve~$\mathcal L_+$, i.e., the point with 
coordinate~$t$ on~$\mathcal L_-$ is identified with its mirror image, the point with 
coordinate~$-t$ on~$\mathcal L_+$. Returns to~$\mathcal L_-$, which come from $t<0$, are 
thus recorded with the opposite sign, and since~$f$ is odd, this gives the map 
$t\mapsto f(|t|)$. Its left branch is decreasing, the two symmetric halves of the graph in 
Figure~\ref{fig:lorenzmap}(b) become one, and both of its one-sided limits at $t=0$ 
are~$t(w_+)$. Second, the coordinate~$t$ on~$\mathcal L_+$ is replaced by the label~$y$. Along 
the window, $t$ is an increasing but not affine function of~$y$, so this change of coordinate 
preserves the monotonicity of the branches, and it moves the discontinuity from $t=0$ 
to~$y^*$. In particular, both one-sided limits of~$\ell$ at~$y^*$ are the label of~$w_+$.

\subsection{Construction of the block}
\label{ssec:construction}

In this section, we describe in detail how the Lorenz block was constructed 
numerically. We address the cells, the tubes, and the junction separately.
In addition, we give a detailed description of the delicate bottom of
the junction. Finally, we explain the segmentation of the tubes.

\smallskip\noindent\textbf{Cells.} The block is the union of two kinds of
cells. A \emph{tetrahedron} is the convex hull of four affinely independent
points. A \emph{prism} with bottom triangle $(v_1,v_2,v_3)$ and top triangle
$(v'_1,v'_2,v'_3)$ is the image of
\[
\psi(\beta,w):=(1-w)\sum_{i=1}^3\beta_iv_i+w\sum_{i=1}^3\beta_iv'_i,\qquad \beta\in\Delta^2,\ w\in[0,1],
\]
where $\Delta^2$ is the standard 2-simplex. Its end faces are given by the
triangles~$(v_i)$ and~$(v'_i)$, and its lateral faces are the \emph{bilinear patches}
\[
    (1-w)\bigl((1-\mu)v_i+\mu v_j\bigr)+w\bigl((1-\mu)v'_i+\mu v'_j\bigr), 
    \quad \mu,w\in[0,1].
\]
In general, a bilinear patch with corners $a,b,c,d\in\mathbb R^3$ is the image of the unit
square under the map
$(\mu,w)\mapsto(1-\mu)(1-w)\,a+\mu(1-w)\,b+(1-\mu)w\,c+\mu w\,d$, which is affine
in each of the variables~$\mu$ and~$w$ separately. Its edges are the four straight 
segments $ab$, $cd$, $ac$, and~$bd$, and the patch contains the straight segments 
obtained by fixing~$\mu$ or~$w$. If the four corners lie in a plane, then so does the 
patch, otherwise it is a curved surface, namely a piece of a hyperbolic paraboloid. For 
the lateral face above, the corners are $v_i$, $v_j$, $v'_i$, and~$v'_j$.

A finite collection of such cells, given by the lists of their vertices, in 
which any two cells share nothing, a vertex, an edge or a face (as vertex lists,
i.e., combinatorially), defines an abstract cell complex~$\mathcal K$ and a map 
$\Psi\colon|\mathcal K|\to\mathbb R^3$ that is given on every cell by the cell map
(affine, respectively~$\psi$). We call $B:=\Psi(|\mathcal K|)$ a \emph{cellular set} 
if~$|\mathcal K|$ is a compact 3-manifold with boundary, every cell map has a
Jacobian determinant which does not vanish on the closed reference cell, and~$\Psi$ is
an embedding. A \emph{boundary face} is a face
contained in exactly one cell. Its \emph{outward normal}~$n$ is the cross product 
$x_\mu\times x_w$ of the partial derivatives of a parametrization~$x(\mu,w)$ of 
the face, oriented so that it points away from the cell. This is well-defined,
because the Jacobian does not vanish. A boundary face~$F$ is called an 
\emph{exit face} if $V\cdot n>0$ on all of~$F$, and an \emph{entrance face} 
if $V\cdot n<0$ on all of~$F$. Note that the edges and vertices of~$F$ are 
included in this definition.

\begin{figure}[tbp]
\begin{center}
\includegraphics[width=\textwidth]{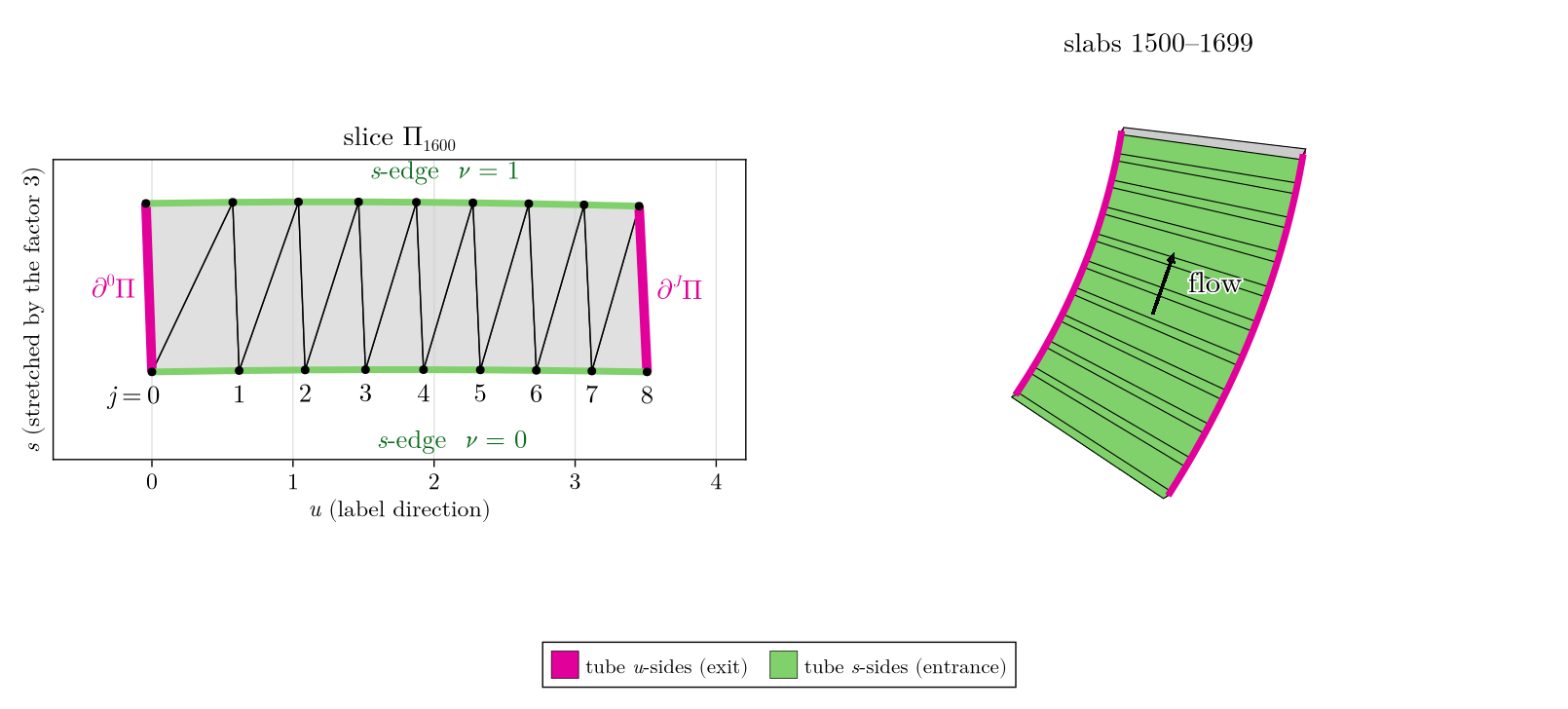}
\end{center}
\caption{The discretization of the tubes. Left: The slice~$\Pi_{1600}$ 
    of~$L$ in local coordinates, with~$u$ along the label direction and the stable 
    direction~$s$ stretched by the factor~$3$. (The true thickness of the slice 
    is about~$0.4$, and its width is about~$3.5$.) The slice is shown with its~$18$ vertices~$q_{a,j,\nu}$ 
    (dots, numbered by the label index~$j$), its~$16$ triangles, the two $u$-edges 
    $\partial^0\Pi$, $\partial^J\Pi$ (magenta), and the two $s$-edges $\nu=0,1$ 
    (green). Right: The slabs $1500$-$1699$ of~$L$ (every~20th slice outlined) 
    seen from the side $\nu=1$, with the direction of the flow, $u$-sides magenta,
    and $s$-sides green. The gray slice~$\Pi_{1700}$ only marks the end of the 
    displayed piece of the tube.}
\label{fig:tubedetail}
\end{figure}

\smallskip\noindent\textbf{The tubes.} The left tube~$L$, in the sense of Section~\ref{sec:lorenz}, follows~$\Gamma_+$ 
once around~$Q_+$, the equilibrium with $x>0$. (The names ``left'' and ``right'' refer to the schematic
Figures~\ref{fig:lor} and~\ref{fig:por}, not to the sign of~$x$.) It is a stack of $a_{\max}=3200$ slabs between consecutive
\emph{slices} $\Pi_0,\dots,\Pi_{a_{\max}}$. Each slice is a nearly planar strip
with the~$18$ vertices~$q_{a,j,\nu}$. Here~$a$ is the index of the slice, 
$j\in\{0,\dots,J\}$ is the \emph{label index}, where~$J=8$, and $\nu\in\{0,1\}$ 
is the \emph{layer}.
Each of the slices is triangulated by the~$16$ triangles $(q_{a,j,0},q_{a,j+1,0},q_{a,j+1,1})$ 
and $(q_{a,j,0},q_{a,j+1,1},q_{a,j,1})$. Each slab~$a$ consists of the~$16$ prisms 
over these triangles, with~$v_i$ on~$\Pi_a$ and~$v'_i$ the corresponding vertices 
of~$\Pi_{a+1}$, see also Figure~\ref{fig:tubedetail}. The slab therefore has
\begin{itemize}
\item two \emph{$u$-sides} (the lateral faces over the edges $j=0$ and $j=J$
    of the slices), transversal to the expanding direction of the flow, and
\item two \emph{$s$-sides} (over the edges $\nu=0$ and $\nu=1$), transversal 
    to the contracting direction.
\end{itemize}
The two short edges $\partial^0\Pi_a$ for $j=0$, and $\partial^J\Pi_a$ for
$j=J$ of a slice are its \emph{$u$-edges}, and we define
$\partial_u\Pi_a:=\partial^0\Pi_a\cup\partial^J\Pi_a$.
Moreover, the vertices are constructed as follows (the details are irrelevant
for the proof).
\begin{itemize}
\item The slice~$\Pi_a$ lies in the plane through a point of~$\Gamma_+$ 
    orthogonal to the vector field at that point.
\item The label direction~$j$ follows the invariant curve~$\mathcal L_+$.
    The vertices~$q_{a_{\max},j,\nu}$ of the last slice lie near~$\mathcal P$ 
    at the labels $\hat y_j=y_-+j(y_+-y_-)/J$ of the window. The
    vertices~$q_{0,j,\nu}$ of the first slice lie at labels slightly 
    wider than the preimages of the~$\hat y_j$ under the right (increasing) 
    branch of~$\ell$, near the stable manifold of the origin.
\item In between, $q_{a,j,\nu}$ is the point where the orbit of the point
    of~$\mathcal L_+$ with an interpolated label crosses the slice plane.
    The interpolation schedule is chosen from the computed flux through
    the $u$-sides, so that the window shrinks in label space along the tube.
    Since the label of a point is constant along its orbit, a trajectory
    whose label leaves the shrinking window has to cross a $u$-side, and it
    cannot return. This makes the $u$-sides exit faces.
\item The two layers are offset by~$\pm0.2$ in the numerically computed
    stable direction. The strong contraction makes the $s$-sides entrance faces.
\end{itemize}
The right tube is created via the inherent symmetry, i.e., we let
$R:=M(L)$, with vertices~$M(q_{a,j,\nu})$. 
Each tube consists of $51{,}200$ prisms.

\begin{figure}[tbp]
\begin{center}
\includegraphics[width=\textwidth]{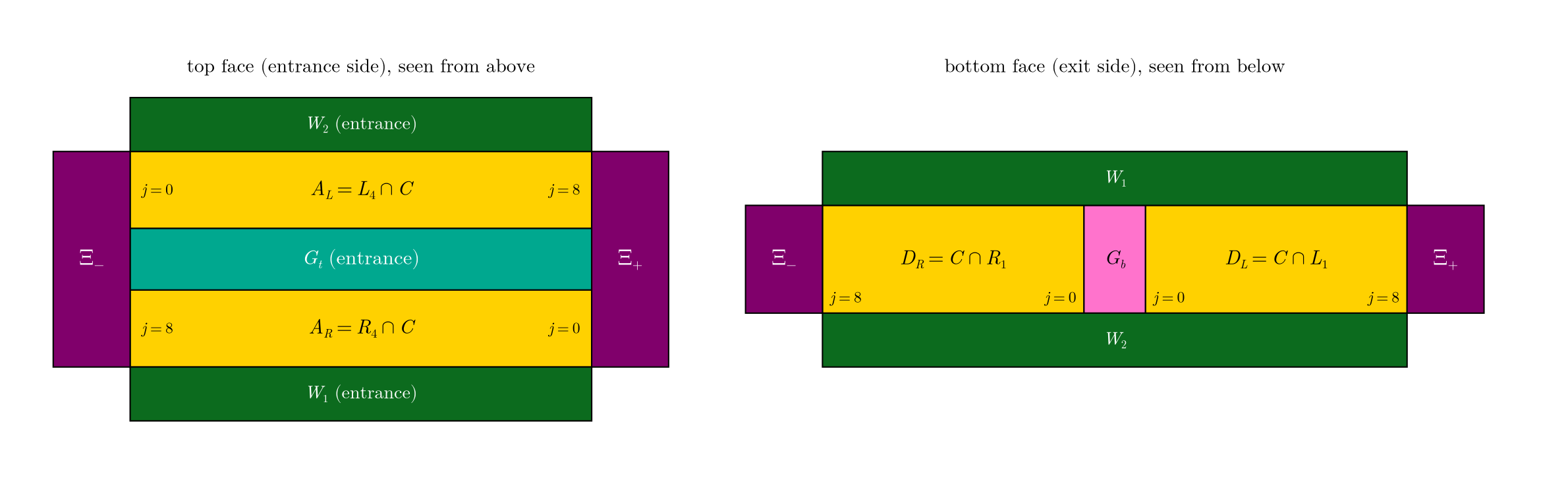}
\end{center}
\caption{Schematic of the junction~$C$ (a curvilinear hexahedron), unfolded like the net 
    of a box. Left: The top face $A_L\cup G_t\cup A_R$, seen from above, with 
    the four faces that meet it folded out around it (walls~$W_{1,2}$ at its 
    long edges, caps~$\Xi_\pm$ at its short edges). Right: The same for the 
    bottom face $D_R\cup G_b\cup D_L$, seen from below. Thus each wall and 
    each cap appears in both panels. Exit faces are magenta 
    (caps~$\Xi_\pm$, strip~$G_b$), entrance faces green (walls~$W_{1,2}$, 
    strip~$G_t$), and the bands glued to the tubes yellow. The label index~$j$ of the four bands is indicated at 
    their $u$-edges. The $u$-edge $j=0$ of~$A_L$ and the $u$-edge 
    $j=J$ of~$D_R$ lie in the closure of~$\Xi_-$. The $u$-edge 
    $j=J$ of~$A_L$ and the $u$-edge $j=J$ of~$D_L$ lie in the 
    closure of $\Xi_+$.}
\label{fig:schematic}
\end{figure}

\begin{figure}[tbp]
\begin{center}
\includegraphics[width=\textwidth]{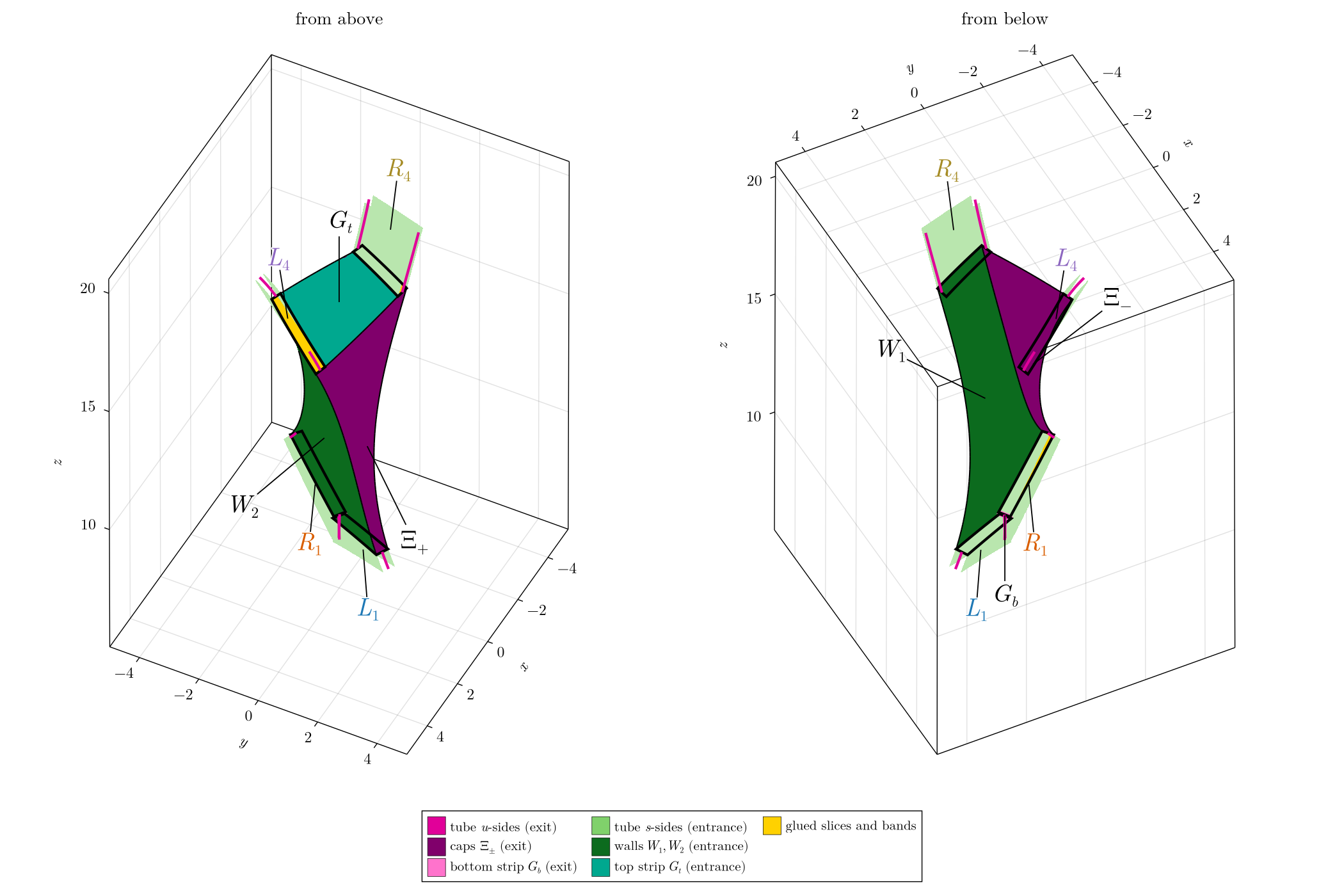}
\end{center}
\caption{The junction~$C$ with short pieces of the tubes. $L_4$ and~$R_4$ 
    arrive at~$A_L$ and~$A_R$ on top, while~$L_1$ and~$R_1$ leave from~$D_L$ 
    and~$D_R$ at the bottom. Left: From above. Right: From below. Exit faces 
    are in shades of magenta, entrance faces in shades of green. Only faces 
    on the visible side are labeled. Of the tube pieces only the $s$-sides 
    are drawn as faces. Their $u$-sides, which are thin strips of width~$0.4$ 
    seen almost edge-on, are shown as magenta lines. The bands~$A_L$, $A_R$,
    $D_L$, and~$D_R$ are covered by the tube pieces. See also
    Figures~\ref{fig:chamberexploded} and~\ref{fig:bottom}.}
\label{fig:chamberlabeled}
\end{figure}

\begin{figure}[tbp]
\begin{center}
\includegraphics[width=\textwidth]{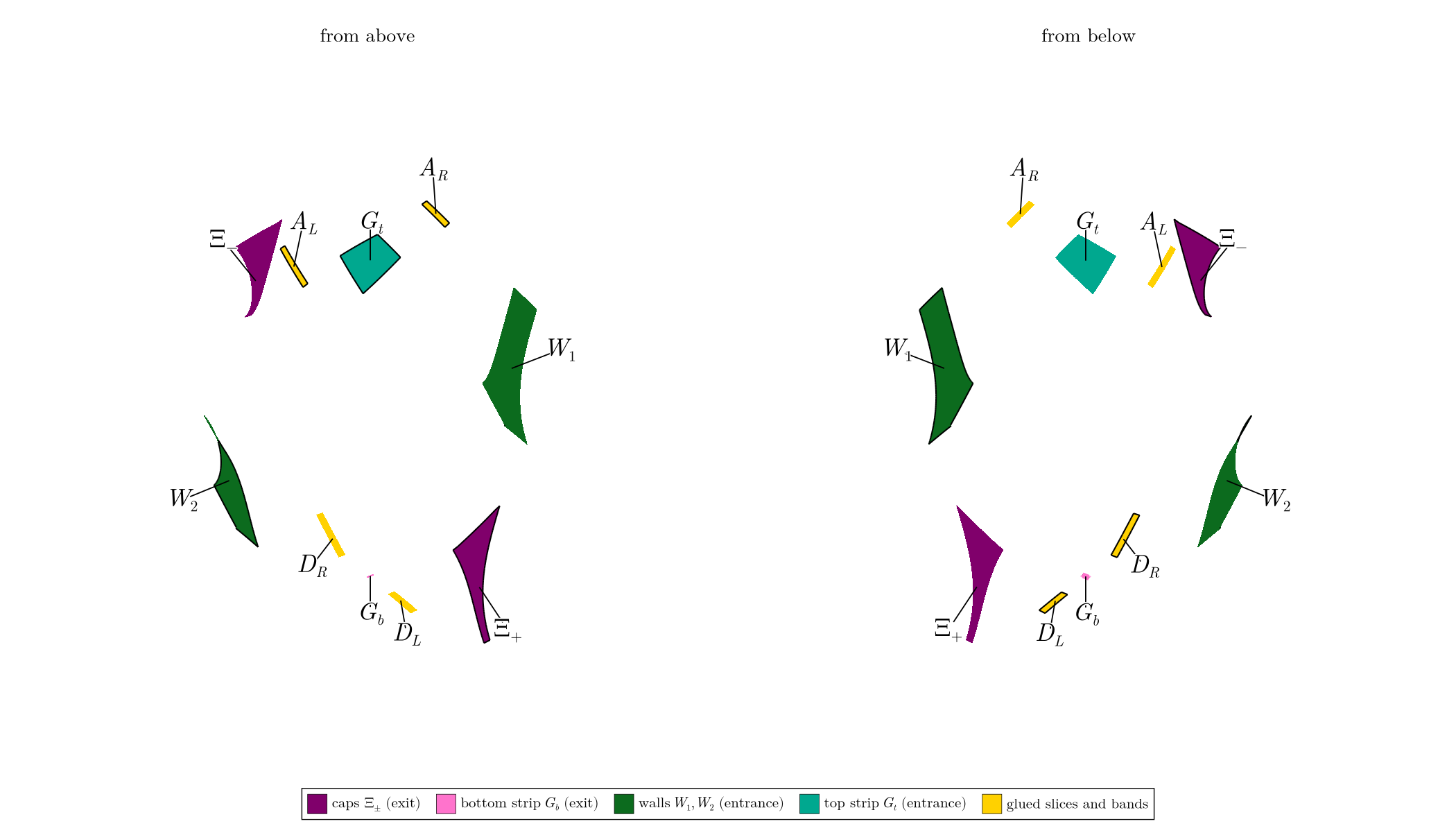}
\end{center}
\caption{The junction~$C$ exploded into its faces. Depicted are the top 
    face~$A_L\cup G_t\cup A_R$, the bottom face~$D_R\cup G_b\cup D_L$ (the 
    narrow light magenta strip~$G_b$ is shown in detail in Figure~\ref{fig:bottom}), 
    walls $W_1,W_2$ and caps~$\Xi_\pm$. Left: From above. Right: From below.}
\label{fig:chamberexploded}
\end{figure}

\begin{figure}[tbp]
\begin{center}
\includegraphics[width=\textwidth]{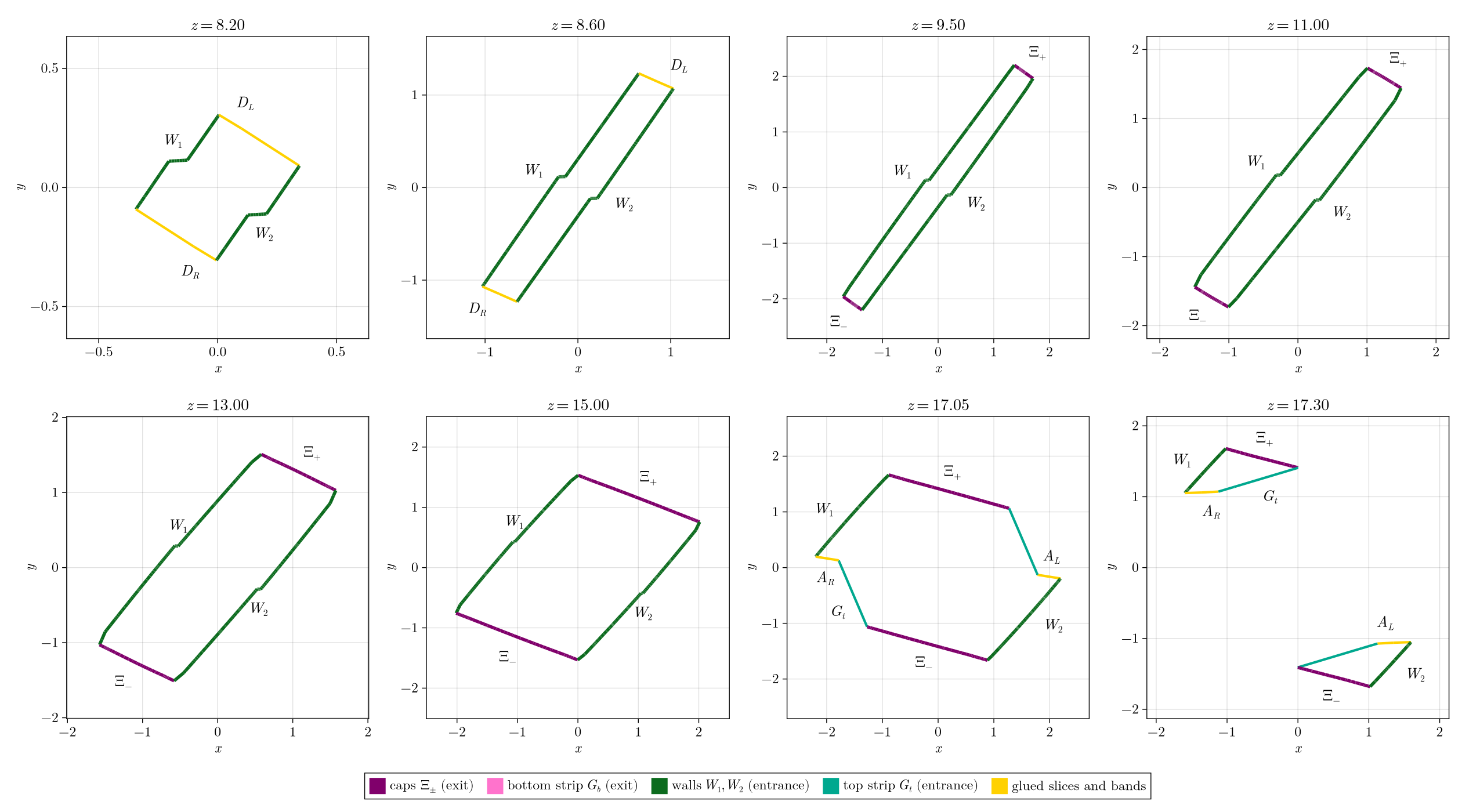}
\end{center}
\caption{Horizontal sections of the junction at increasing heights~$z$.
    Each boundary curve is colored by the face it cuts, each panel is 
    scaled to its section. Near the bottom ($z\le8.6$) the walls (green) 
    run along the long sides and the departure bands~$D_L$ and~$D_R$ 
    (yellow) cut the ends. Higher up, the caps~$\Xi_\pm$ (dark magenta) close 
    the ends, and the sections become wider. Near the top ($z\ge17.05$) 
    the arrival bands and the strip~$G_t$ appear. At the level $z=17.30$, above
    the lowest points of the top face, the section consists of two pieces. 
    The flow crosses every section downwards. In fact, we have $\dot z<-15$ in~$C$.}
\label{fig:sections}
\end{figure}

\smallskip\noindent\textbf{The junction.} The two tubes are joined by the
\emph{junction}~$C$, a solid that is a curvilinear hexahedron, as shown
in~Figures~\ref{fig:schematic}-\ref{fig:sections}. It lies above the origin,
around the stable manifold~$W^s(0)$, in the box $|x|\le2.746$, $|y|\le2.402$, 
$8.118\le z\le17.50$. Its six faces are as follows:
\begin{itemize}
\item The \emph{top face}, consisting of the last slices $A_L:=\Pi_{a_{\max}}$ 
    of~$L$ and $A_R:=M(\Pi_{a_{\max}})$ of~$R$, i.e.,
    the \emph{arrival bands}, and of a strip~$G_t$ between their inner long
    edges.
\item The \emph{bottom face}, consisting of the first slices $D_L:=\Pi_0$ 
    of~$L$ and $D_R:=M(\Pi_0)$, i.e., the \emph{departure bands},
    and of a strip~$G_b$ between their inner $u$-edges, which crosses~$W^s(0)$.
\item Two \emph{walls}~$W_1$ and~$W_2$, from the outer long edges of~$A_R$ 
    and~$A_L$ down to the long sides of the bottom row~$D_R\cup G_b\cup D_L$.
\item Two \emph{caps}~$\Xi_-$ and~$\Xi_+=M(\Xi_-)$, from the short sides of the 
    top face (a $u$-edge of~$A_L$, the end of~$G_t$, and a $u$-edge of~$A_R$) 
    down to the outer $u$-edges of~$D_R$ and~$D_L$, respectively.
\end{itemize}
Thus the $u$-sides of the arriving tubes (exit faces) continue into the caps
(exit faces), and the $s$-sides of the departing tubes (entrance faces) continue
into the walls (entrance faces). This is the arrangement required by
Proposition~\ref{prop:contig}, and it excludes boundary points of the
union at which a trajectory touches the boundary from inside
(internal tangencies).

The walls and caps are built as triangulated surfaces. Each is spanned by~$80$
rows of points on trajectories that start on the boundary of the top face and 
end on the bottom face. Each trajectory is corrected by a small displacement 
toward a prescribed point on the boundary of the bottom row. Outward for walls 
(making them entrance faces) and inward for caps (making them exit faces). The 
size of the displacement along the trajectory is adapted to the local expansion 
rate of the flow normal to the surface. The resulting closed surface (walls, 
caps, $G_t$, $G_b$ and the four bands) is filled with $48{,}641$ tetrahedra by 
TetGen~\cite{tetgen}. No interior vertices are added.
\begin{figure}[tbp]
\begin{center}
\includegraphics[width=\textwidth]{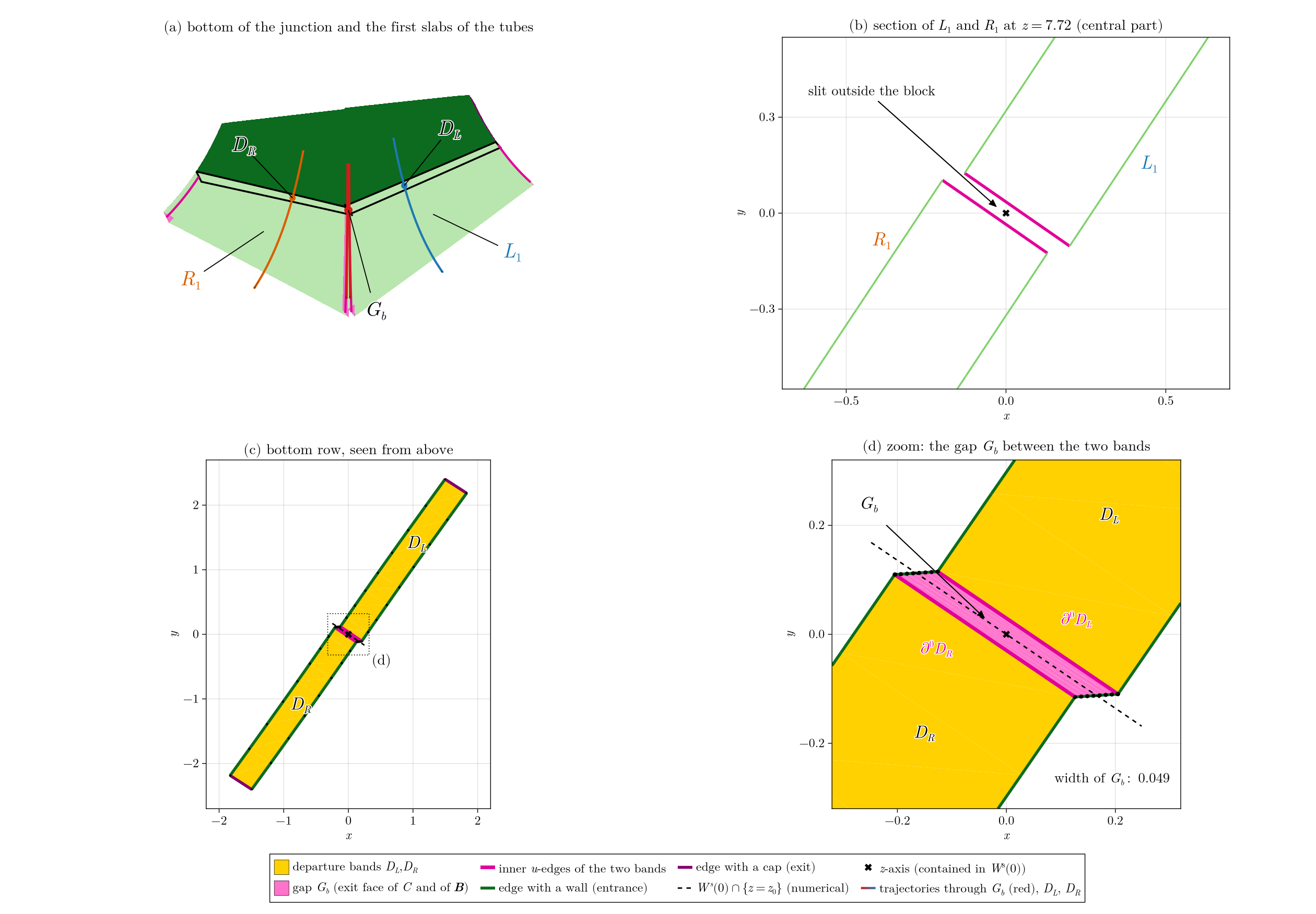}
\end{center}
\caption{The bottom of the junction. (a)~The lowest part of~$C$ (cut off 
    at $z=10$), seen along the $u$-edges of the bands and slightly from 
    below, with the first~$120$ slabs of~$L_1$ and~$R_1$ (light colors) 
    and numerically computed trajectories through the centers of~$D_L$ (blue), 
    $D_R$ (orange) and through two points of~$G_b$ on either side of~$W^s(0)$
    (red). The red trajectories leave the block. (b)~Horizontal section 
    of~$L_1$ and~$R_1$ at $z=z_0-0.4$ (central part). The inner $u$-sides 
    (magenta, exit) face each other across a slit outside the block that 
    contains the $z$-axis. (c)~The bottom row $D_R\cup G_b\cup D_L$ seen 
    from above (projection to the $(x,y)$-plane), with its vertices. The 
    boundary is colored by the adjacent face. Walls (green, entrance), 
    caps (dark magenta, exit), and the inner $u$-edges between the bands 
    and~$G_b$ (magenta). (d)~Zoom on~$G_b$ (light magenta), the gap between
    the two bands, with its~$18$ vertices. Dashed: $W^s(0)$ in the 
    plane $z=z_0$ (numerical).}
\label{fig:bottom}
\end{figure}

\smallskip\noindent\textbf{The bottom of the junction.} Figure~\ref{fig:bottom} 
shows how the two departure bands leave the junction. The bottom row~$D_R\cup G_b\cup D_L$ 
is not flat, but a valley. Its lowest part is the strip~$G_b$, which is
nearly horizontal (at height $z_0=8.1182$, the heights of its vertices differing
by less than~$4\cdot10^{-5}$) and symmetric with respect to~$M$. From the two long 
sides of~$G_b$, which are the inner $u$-edges~$\partial^0D_L$ and~$\partial^0D_R$, 
the bands~$D_L$ and~$D_R$ rise in opposite directions to $z\approx9.1$. Hence there
is a gap between the two bands, see panels~(c) and~(d), and this gap 
is the strip~$G_b$. It is a parallelogram of width~$0.049$ (the distance of the parallel 
segments~$\partial^0D_L$ and~$\partial^0D_R=M(\partial^0D_L)$) and length~$0.4$
(the length of the $u$-edges). For comparison, each band has length~$2.97$ in the 
label direction and width~$0.4$. The $z$-axis, which is contained in~$W^s(0)$, 
passes through the center of~$G_b$, and a numerical computation shows that 
$W^s(0)\cap\{z=z_0\}$ runs along the center line of~$G_b$, within~$10^{-5}$ 
of it (dashed). The strip~$G_b$ consists of exit faces of~$C$ and of~$\mathbf B$
(it is nearly horizontal, and $\dot z<-15$ in~$C$), not of entrance faces. This
is certified in~(P2). Trajectories through~$G_b$ leave the block downwards,
shown as red curves in panel~(a). They pass close to the origin and then follow 
one of the two branches of~$W^u(0)$. Trajectories through~$D_L$ and~$D_R$ continue 
in~$L_1$ and~$R_1$. Below the junction, the tubes~$L_1$ and~$R_1$ leave side by
side. Their inner $u$-sides, which start at~$\partial^0D_L$ and~$\partial^0D_R$, 
face each other across a narrow slit that contains the $z$-axis, see panel~(b). 
This slit lies outside~$\mathbf B$, and its boundary in~$\partial\mathbf B$ 
consists of exit faces only, namely~$G_b$ and the inner $u$-sides of the two 
tubes. In particular, no trajectory enters the block from the slit. The proof 
uses none of these numerical observations. It uses only the face types of~(P2) 
and the combinatorics of the exit set in~(P5).

The final block is then  defined as the union
\[
\mathbf B:=C\cup L\cup R,
\]
with~$130{,}440$ vertices and~$151{,}041$ cells, namely~$102{,}400$ prisms 
and~$48{,}641$ tetrahedra. Its~$145{,}684$ boundary faces are the $u$- and $s$-sides 
of the tubes and the walls, caps, $G_t$, and~$G_b$ of the junction.

\begin{figure}[tbp]
\begin{center}
\includegraphics[width=\textwidth]{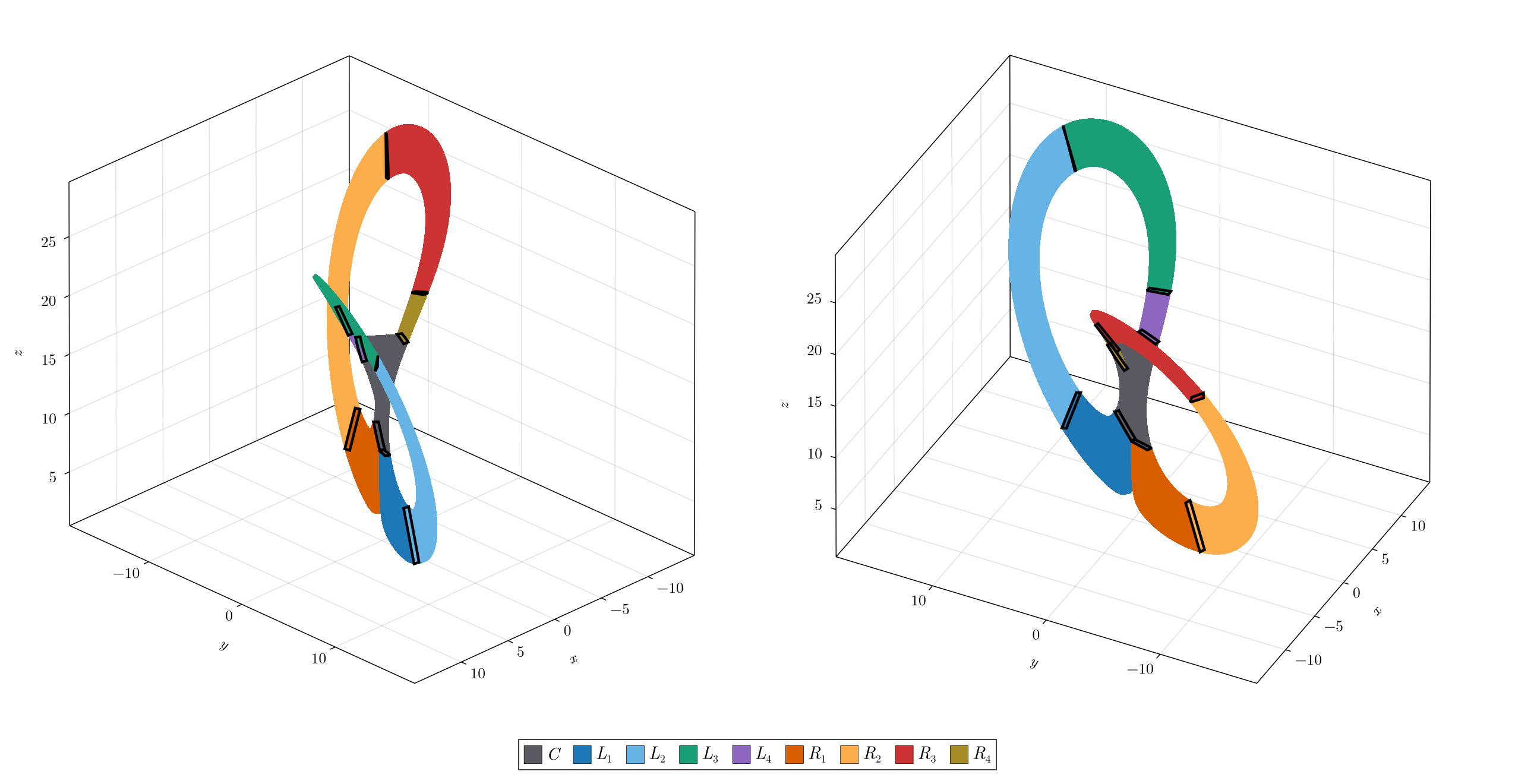}
\end{center}
\caption{The block~$\mathbf B$ and its nine segments~$C$, $L_1,\dots,L_4$, 
    and~$R_1,\dots,R_4$. The slices along which consecutive segments are 
    glued are outlined in black. The segments are identified by the colors
    of the legend.}
\label{fig:segments}
\end{figure}

\begin{figure}[tbp]
\begin{center}
\includegraphics[width=\textwidth]{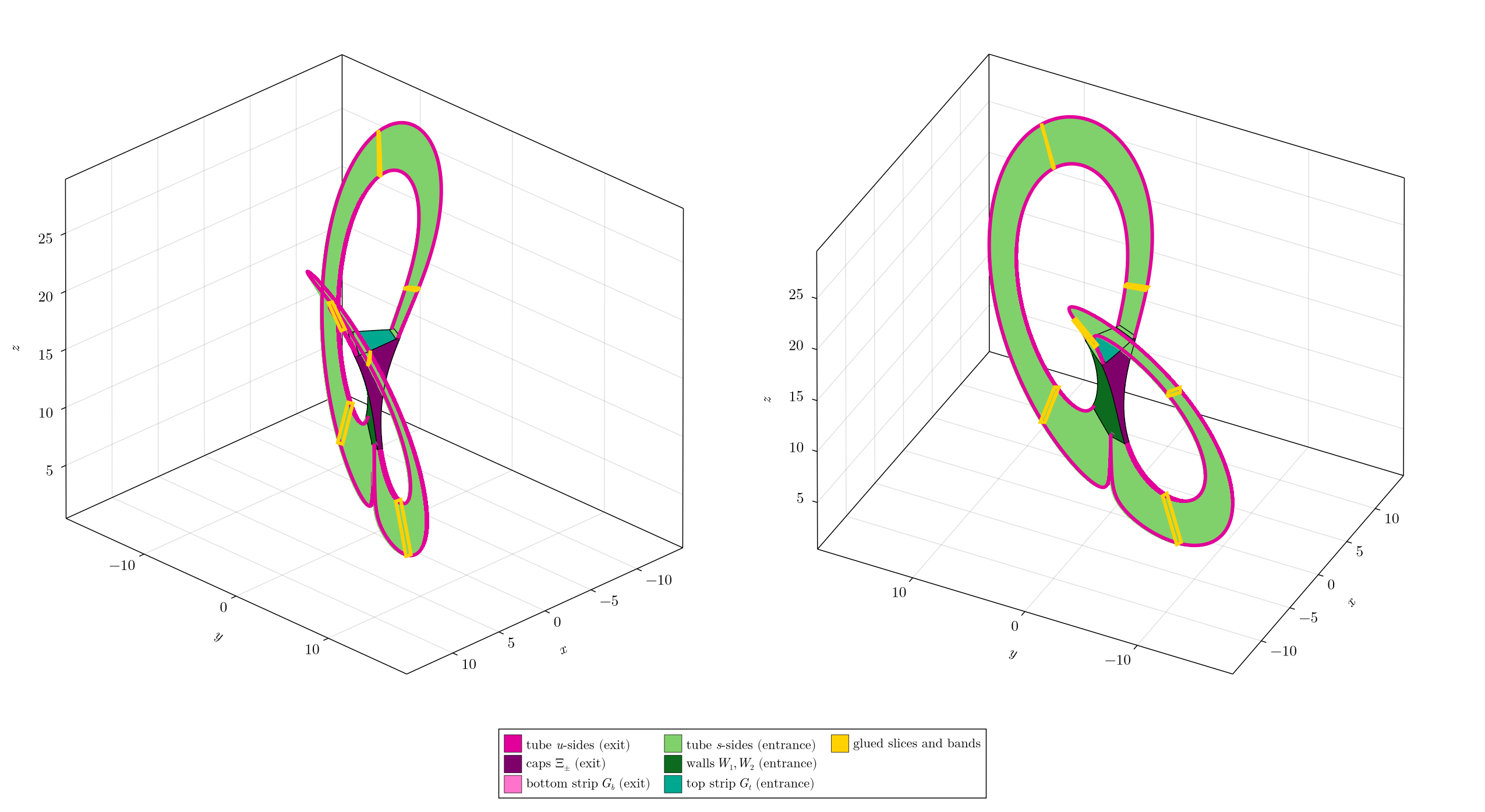}
\end{center}
\caption{Exit faces (shades of magenta) and entrance faces (shades of green) 
    of~$\mathbf B$. The glued slices are outlined in yellow. The tubes are thin 
    in the stable direction (thickness~$0.4$), so their $u$-sides are also drawn 
    as thick magenta lines. The strip~$G_b$ is too narrow to be visible at this 
    scale, see instead Figure~\ref{fig:bottom}.}
\label{fig:exitentry}
\end{figure}

\begin{figure}[tbp]
\begin{center}
\includegraphics[width=\textwidth]{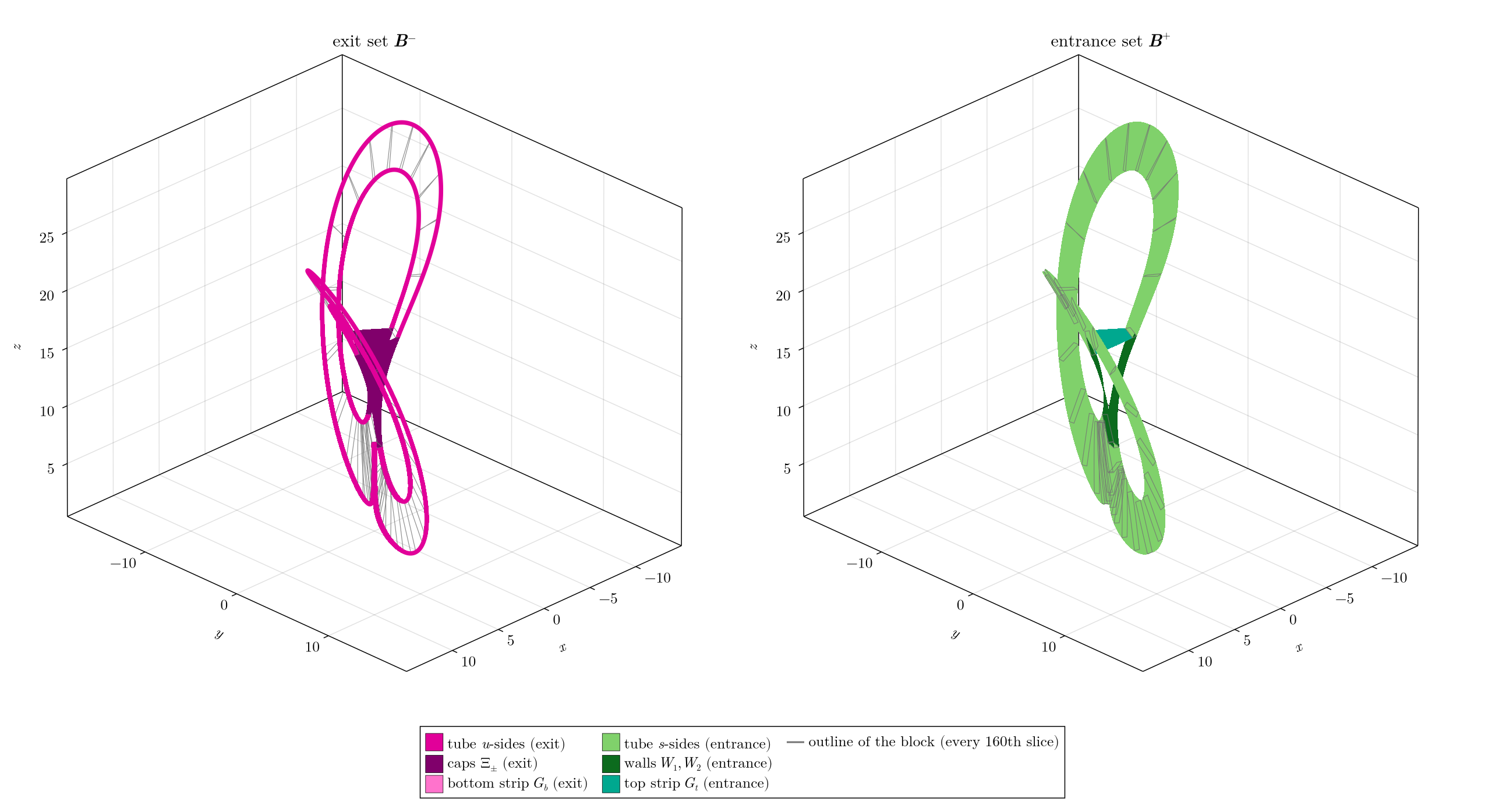}
\end{center}
\caption{Left: The exit set~$\mathbf B^-$ alone. It consists of the $u$-sides 
    of the tubes, the caps and~$G_b$, and it is connected. The outer $u$-side 
    of~$L$ forms an annulus with~$\Xi_+$, the outer $u$-side 
    of~$R$ one with~$\Xi_-$, and the inner $u$-sides of both 
    tubes are joined through~$G_b$ and the caps. Right: The entrance 
    set~$\mathbf B^+$ alone (the $s$-sides of the tubes, the walls, 
    and~$G_t$). The rest of the block is only outlined (gray, every~160th 
    slice).}
\label{fig:exitentrysets}
\end{figure}

\begin{figure}[tbp]
\begin{center}
\includegraphics[width=\textwidth]{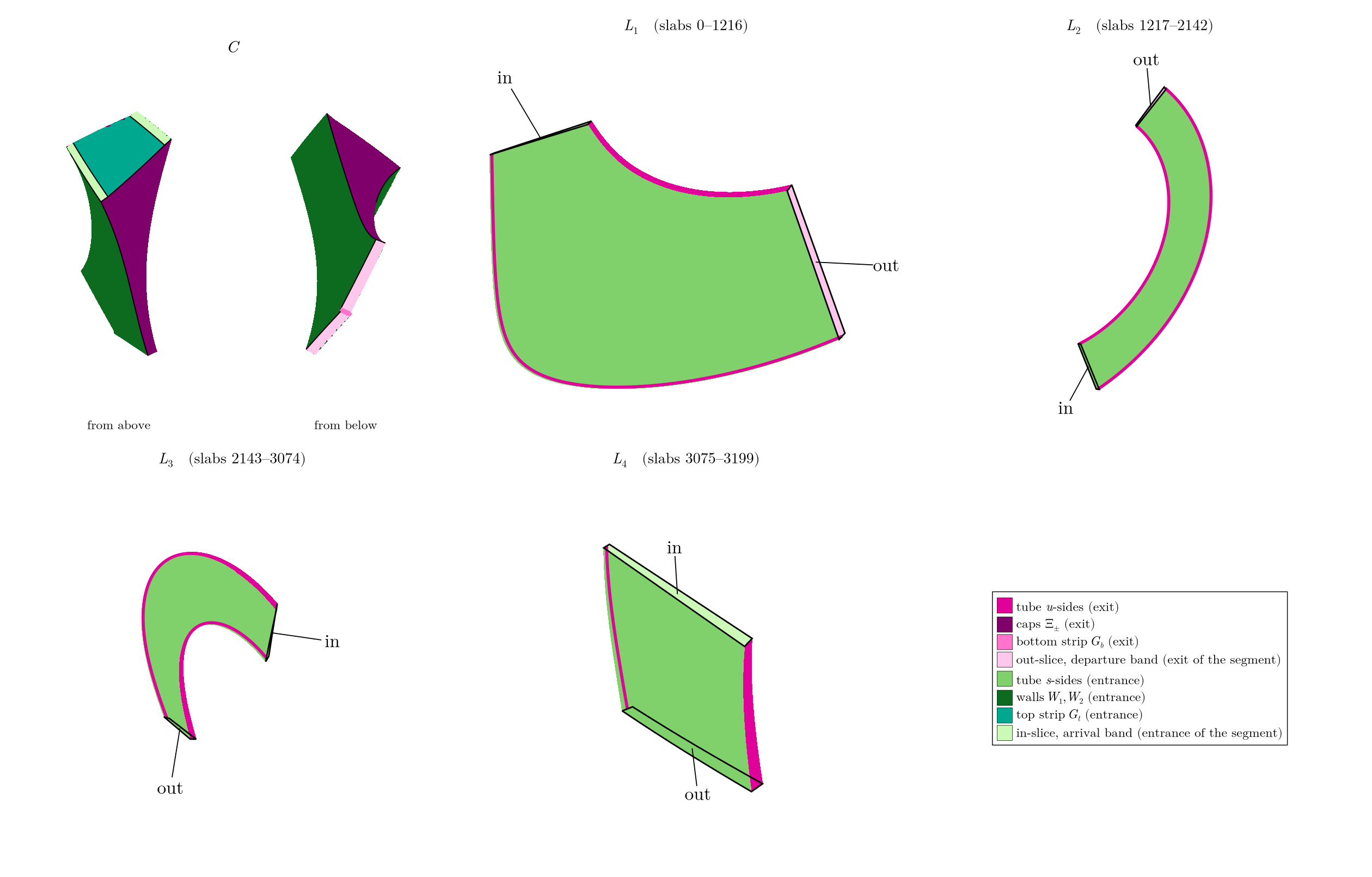}
\end{center}
\caption{The segments~$C$ and $L_1,\dots,L_4$, each alone. For a tube 
    segment the in-slice (pale green) and the $s$-sides are entrance faces, 
    and the out-slice (pale magenta) and the $u$-sides are exit faces. 
    For~$C$ the arrival bands~$A_L$ and~$A_R$ (pale green, visible from above)
    belong to the entrance set and the departure bands~$D_L$ and~$D_R$ (pale
    magenta, visible from below) to the exit set.}
\label{fig:pieces}
\end{figure}

\begin{figure}[tbp]
\begin{center}
\includegraphics[width=0.85\textwidth,trim=200 0 200 150,clip]{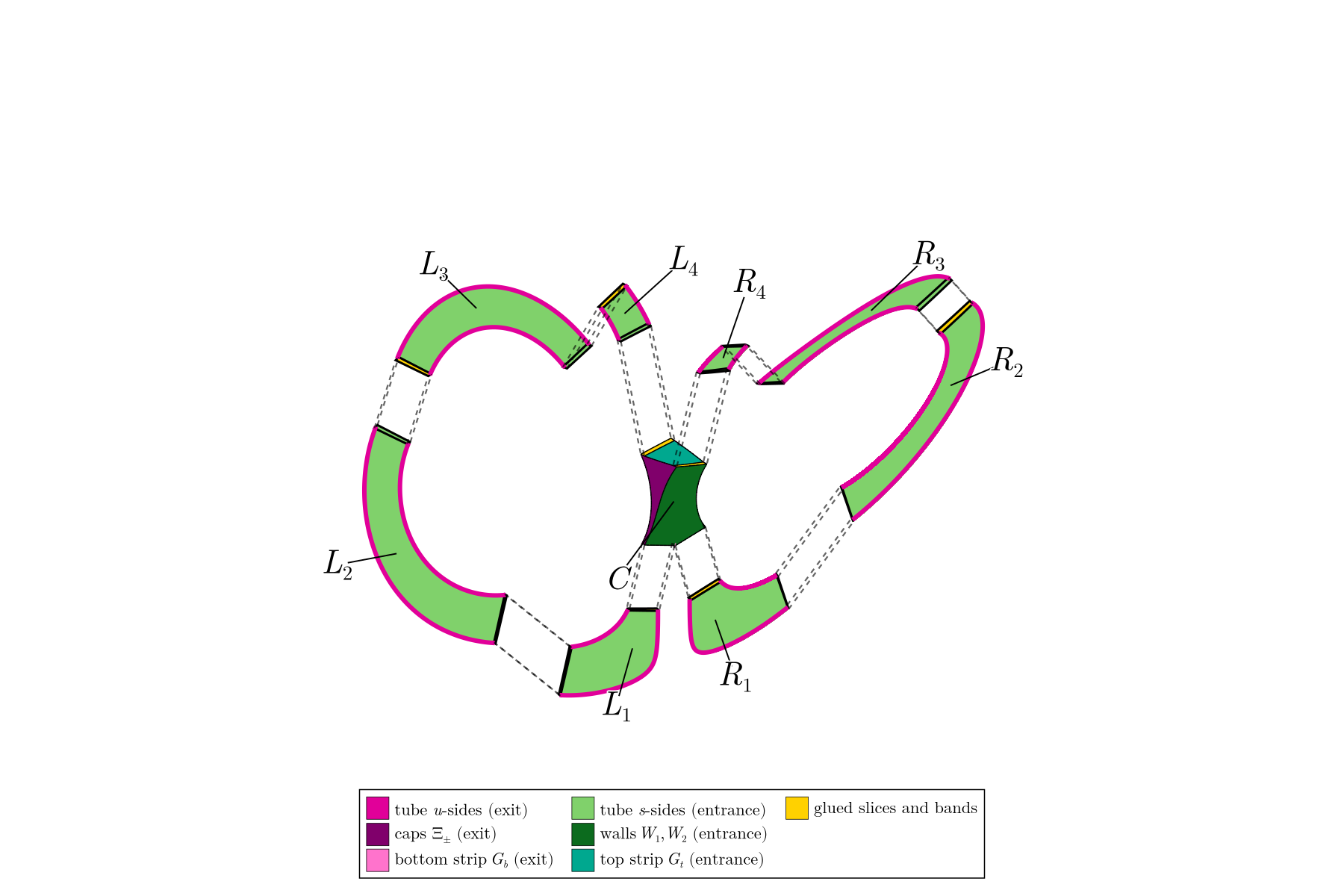}
\end{center}
\caption{Exploded view of~$\mathbf B$, with the segments moved apart (the short 
    segments~$L_4$ and~$R_4$ further than the others). Every 
    glued slice appears on both segments containing it (yellow, outlined in 
    black, several slices are seen almost edge-on), and dashed lines join 
    the corners of the two copies. The two loops are given by
    $C\to L_1\to \dots \to L_4\to C$ and $C\to R_1\to\dots\to R_4\to C$.}
\label{fig:exploded}
\end{figure}

\smallskip\noindent\textbf{Segments.} The tube~$L$ is cut along 
three slices into the following four segments:
\[
L_1,\ L_2,\ L_3,\ L_4\ :\quad \text{slabs } 0\text{-}1216,\ \ 1217\text{-}2142,\ \ 2143\text{-}3074,\ \ 3075\text{-}3199,
\]
and $R_k:=M(L_k)$. The cuts were chosen so that each segment admits a linear
function that increases along the flow, see Proposition~\ref{prop:inv} below.
Thus, one has
\[
\mathbf B=C\cup L_1\cup\dots\cup L_4\cup R_1\cup\dots\cup R_4,
\]
with $C\cap L_1=D_L$, $L_k\cap L_{k+1}=\Pi_{a_k}$ ($a_k=1217,2143,3075$), 
$L_4\cap C=A_L$, and symmetrically for $R$. Combinatorially, this is the arrangement of 
Figure~\ref{fig:por}, with four instead of eight segments on each side. Every segment is a curvilinear
hexahedron, and its exit set and entrance set consist of three faces each:
\begin{itemize}
\item A tube segment has the exit faces ``out-slice, two $u$-sides,'' 
    and the entrance faces ``in-slice, two $s$-sides.''
\item The junction~$C$ has the exit faces ``bottom face, two caps,'' 
    and the entrance faces ``top face, two walls.''
\end{itemize}
Figures~\ref{fig:segments}-\ref{fig:exploded} show the block, its 
segments, and its exit and entrance sets.

\subsection{Four verification lemmas}
\label{ssec:lemmas}
We now state the general facts that reduce the hypotheses (L1)-(L3) presented in
Definition~\ref{def:lorenz} to finitely many exact computations. For this, let 
$B=\Psi(|\mathcal K|)$ denote a cellular set. For a boundary edge~$e$, i.e.,
a common edge of exactly two boundary faces~$F_1$ and~$F_2$, since~$|\mathcal K|$
is a manifold, let~$n_i$ be the outward normal of~$F_i$ along~$e$ (which in general varies
along~$e$). Fix a
point~$p\in e$ and let~$\tau$ be a tangent vector of~$e$ at~$p$. The tangent
plane of~$F_i$ at~$p$ contains~$\tau$, and the line spanned by~$\tau$ divides it
into two open half-planes. Exactly one of them contains the directions in
which~$F_i$ extends away from~$e$. Any vector~$d_i$ in this half-plane is called an
\emph{inward conormal} of~$F_i$ at~$p$. Any two of them differ by a positive
factor and a multiple of~$\tau$. Since~$n_1$ and~$n_2$ are orthogonal to~$\tau$,
the signs of~$n_1\cdot d_2$ and~$n_2\cdot d_1$ do not depend on this choice.
Then the edge is called \emph{convex} if
\[
n_1\cdot d_2<0\quad\text{and}\quad n_2\cdot d_1<0\qquad\text{at every point of } e.
\]
For a point~$x$ of a cell $Y=\psi(\Delta)$ (with~$\psi$ the cell map and~$\Delta$ 
the reference cell) let $T_x(Y):=D\psi(\psi^{-1}x)\,T_{\psi^{-1}x}\Delta$ be its 
tangent cone, where~$T_p\Delta$ is the closed cone generated by~$\Delta-p$. If~$v$ is
a vertex of~$Y$, then exactly three edges of~$Y$ meet at~$v$. The cone $T_{\psi^{-1}v}\Delta$
is generated by the three edge vectors of~$\Delta$ at~$\psi^{-1}v$, and the edges of~$Y$
are straight line segments, which~$\psi$ parametrizes affinely. Hence $T_v(Y)$ is the
closed convex cone generated by the three vectors~$w-v$, where~$w$ runs through the
other endpoints of these edges. For example, at the corner~$v_i$ of a prism, these
vectors are $v_j-v_i$, $v_k-v_i$, and~$v'_i-v_i$, where $\{i,j,k\}=\{1,2,3\}$. Let $T_xB:=\bigcup_{Y\ni x}T_x(Y)$.
Then we have the following first result.
\begin{lem}[First-order block criterion]
\label{lem:firstorder}
Let~$B$ be a cellular set and~$V$ a~$C^1$ vector field on a neighborhood 
of~$B$ with local flow~$\phi$. Assume the following:
\begin{itemize}
\item[(H1)] Every boundary face is an exit face or an entrance face.
\item[(H2)] Every boundary edge at which an exit face meets an entrance face is
    convex.
\item[(H3)] For every boundary vertex~$v$, the following hold.
 \begin{itemize}
 \item[(i)] For every cell~$Y\ni v$, neither~$V(v)$ nor~$-V(v)$ lies on the
     boundary of the cone~$T_v(Y)$.
 \item[(ii)] $V(v)$ and~$-V(v)$ do not both lie in~$T_vB$.
 \item[(iii)] If~$v$ lies on an exit face then $V(v)\notin T_vB$, and 
     if~$v$ lies on an entrance face then $-V(v)\notin T_vB$.
 \end{itemize}
\end{itemize}
Then~$B$ is a block. Moreover, $B^-$ is the union of the exit faces and 
of the finitely many vertices~$v$ with $V(v)\notin T_vB$. The entry 
set~$B^+$ is the union of the entrance faces and of the vertices~$v$ 
with $-V(v)\notin T_vB$.
\end{lem}

\begin{proof}
Since $\Psi$ is an embedding and $|\mathcal K|$ is a manifold with boundary, $\partial B=\Psi(\partial|\mathcal K|)$ is the union of the
boundary faces (invariance of domain). Let $x\in\partial B$ and let $Y_1,\dots,Y_k$ be the cells containing $x$. The
other cells have positive distance from $x$, so near $x$ the set $B$ coincides with $Y_1\cup\dots\cup Y_k$.

Each $Y_i=\psi_i(\Delta_i)$, where $\Delta_i$ is a convex polyhedron (the reference tetrahedron or prism) and $\psi_i$
is a polynomial map, defined on all of $\mathbb R^3$, whose Jacobian does not vanish on $\Delta_i$. Let
$\hat x_i:=\psi_i^{-1}(x)\in\Delta_i$ and let $T_{\hat x_i}\Delta_i$ be the tangent cone of $\Delta_i$ at $\hat x_i$, i.e., the closed
cone generated by $\Delta_i-\hat x_i$. Since $\Delta_i$ is a convex polyhedron, $\Delta_i\cap\mathcal U=(\hat x_i+T_{\hat x_i}\Delta_i)\cap\mathcal U$ for
a small neighborhood $\mathcal U$ of $\hat x_i$. By the inverse function theorem, $\psi_i$ has a $C^1$ inverse $\chi_i$ on a
neighborhood $\mathcal W$ of $x$ with $\chi_i(\mathcal W)\subset\mathcal U$. Moreover, $\psi_i$ is injective on $\Delta_i$ because $\Psi$ is an
embedding. Hence $T_x(Y_i)=D\psi_i(\hat x_i)\,T_{\hat x_i}\Delta_i$, and for a $C^1$ curve $\xi(t)$ with $\xi(0)=x$, $\xi'(0)=\omega$ we have
$\chi_i(\xi(t))=\hat x_i+t\,\bar u+o(t)$ with $\bar u:=D\psi_i(\hat x_i)^{-1}\omega$. This gives the following first-order facts.
\begin{itemize}
\item[(a)] If $\omega$ lies in the interior of $T_x(Y_i)$, then $\bar u$ lies in the interior of the cone $T_{\hat x_i}\Delta_i$, so
$\hat x_i+t\bar u+o(t)\in \hat x_i+T_{\hat x_i}\Delta_i$ for small $t>0$, i.e., $\chi_i(\xi(t))\in\Delta_i$ and $\xi(t)\in Y_i$.
\item[(b)] If $\omega\notin T_xB$, then $\bar u\notin T_{\hat x_i}\Delta_i$ for every $i$. Since this cone is closed,
$\operatorname{dist}(\hat x_i+t\bar u,\,\hat x_i+T_{\hat x_i}\Delta_i)\ge\delta t$ for some $\delta>0$, so $\chi_i(\xi(t))\notin\Delta_i$. If $\xi(t_n)\in Y_i$ for
$t_n\to0^+$, say $\xi(t_n)=\psi_i(q_n)$ with $q_n\in\Delta_i$, then $q_n\to\hat x_i$ (since $\psi_i$ is injective and
continuous on the compact set $\Delta_i$), and therefore $q_n\in\mathcal U$ and $q_n=\chi_i(\xi(t_n))$ for large $n$ ($\psi_i$ is
injective on $\mathcal U$), a contradiction. Hence $\xi(t)\notin Y_i$ for small $t>0$. Thus $\xi(t)\notin B$ for
small $t>0$.
\end{itemize}
We apply (a) and (b) to $\xi(t)=\phi(x,t)$, $\omega=V(x)$, and to $\xi(t)=\phi(x,-t)$, $\omega=-V(x)$.
Since $B$ is closed, (b) for $\omega=V(x)$ means that $x\in B^-$, and (a) means $x\notin B^-$.
Similarly, $-V(x)\notin T_xB$ gives $x\in B^+$, and $-V(x)\in\inter T_x(Y_i)$ gives $x\notin B^+$.

We apply this to the points of $\partial B$.

\emph{Interior points of a boundary face $F$.} Here $T_xB$ is the half-space $\{n\cdot\omega\le0\}$. If $V\cdot n>0$, then
$V(x)\notin T_xB$ and $-V(x)$ lies in the interior of the half-space (that is, in the interior of $T_x(Y)$ for the
cell $Y\supset F$), thus $x\in B^-\setminus B^+$. Similarly, $V\cdot n<0$ gives $x\in B^+\setminus B^-$.

\emph{Interior points of a boundary edge $e=F_1\cap F_2$.} Since $|\mathcal K|$ is a manifold, the cells containing
$x$ form a chain from the cell of $F_1$ to the cell of $F_2$ in which consecutive cells share an interior face, and
since $\Psi$ is an embedding, these cells fill the wedge between the tangent half-planes of $F_1$ and $F_2$, and therefore
$T_xB$ is this wedge, and near $x$ the boundary of $B$ is $F_1\cup F_2$. Write $\mathcal H_i=\{n_i\cdot \omega\le0\}$.
If the edge is convex, then $T_xB=\mathcal H_1\cap \mathcal H_2$. Otherwise $T_xB=\mathcal H_1\cup \mathcal H_2$. In both
cases $\mathcal H_1\cap\mathcal H_2\subset T_xB\subset \mathcal H_1\cup \mathcal H_2$.

Let $F_1$, $F_2$ be exit faces. Then $V(x)\notin \mathcal H_1\cup \mathcal H_2$, and therefore $x\in B^-$ by (b). We show $x\notin B^+$.
If $-V(x)$ lies in the interior of some $T_x(Y_i)$, this follows from (a). In general we argue as follows. Put
$\xi(t):=\phi(x,-t)$. Since $n_i\cdot V(x)>0$, we have $n_i\cdot(\xi(t)-x)\le-ct$ for some $c>0$ and small $t>0$, while
$n_i\cdot(q-x)=o(|q-x|)$ for $q\in F_i$. Hence $\xi(t)\notin F_1\cup F_2$ for $0<t<\varepsilon$, and $\xi((0,\varepsilon))$
lies either in $\inter B$ or in $\mathbb R^3\setminus B$. Suppose the latter. Choose $y$ in the interior of $F_1$ so
close to $x$ that $\phi(y,-\varepsilon/2)\notin B$ and that $\phi(y,[-\varepsilon/2,0])$ stays in the neighborhood of $x$
where $\partial B=F_1\cup F_2$. By the face case above, $\phi(y,-t)\in\inter B$ for small $t>0$, so there is a smallest
$t_1\in(0,\varepsilon/2)$ with $z:=\phi(y,-t_1)\in\partial B$, and $\phi(z,s)\in\inter B$ for $0<s<t_1$. But
$z\in F_1\cup F_2$, and at every such point $V(z)\notin T_zB$ (for interior points of $F_i$ because $V\cdot n_i>0$, for
points of $e$ because $V(z)\notin\mathcal H_1\cup\mathcal H_2$), and therefore $\phi(z,s)\notin B$ for small $s>0$ by (b), a
contradiction. Hence $\xi((0,\varepsilon))\subset\inter B$ and $x\in B^-\setminus B^+$. For two entrance faces, the same
argument in reversed time gives $x\in B^+\setminus B^-$.

If $F_1$ is an exit face and $F_2$ an entrance face, then the edge is convex by (H2), so
$T_xB=\mathcal H_1\cap \mathcal H_2$. Now $V(x)\notin \mathcal H_1$ and $-V(x)\notin \mathcal H_2$, hence
$x\in B^-\cap B^+$ (an external tangency). Here we used that $n_1\cdot d_2<0$ and $n_2\cdot d_1<0$ characterize
$T_xB=\mathcal H_1\cap \mathcal H_2$, i.e., convexity of the wedge.

\emph{Vertices.} By (H3)(i), each of $\pm V(v)$ either lies in the interior of some $T_v(Y)$ or outside $T_vB$. By
(a) and (b), $v\in B^-$ iff $V(v)\notin T_vB$ and $v\in B^+$ iff $-V(v)\notin T_vB$, and (H3)(ii) gives
$v\in B^-\cup B^+$.

Hence $\partial B=B^-\cup B^+$. Moreover, $B^-$ contains the interiors of the exit faces, the edges between two exit
faces and the convex mixed edges, and, by (H3)(iii), all vertices of exit faces. Apart from these it contains only
finitely many vertices. Thus $B^-$ is the union of the closed exit faces and finitely many points, hence compact. The same argument
applies to $B^+$, and therefore $B$ is a block.
\end{proof}

The definition of a cellular set requires that~$\Psi$ is an embedding, and this is not 
automatic. The complex~$\mathcal K$ is given combinatorially by the vertex lists, and 
whether~$|\mathcal K|$ is a 3-manifold is a purely combinatorial question. Even if it is, 
the realization~$\Psi$ of~$\mathcal K$ in~$\mathbb R^3$ could still fold over.
A cell could be pushed through a neighboring one, or two 
cells that are far apart in~$\mathcal K$ could overlap in~$\mathbb R^3$. Checking injectivity 
directly for all pairs of the about~$150{,}000$ cells would be expensive. The following lemma 
reduces it to conditions on every single cell and at every interior face, which exclude local 
folding, together with injectivity on the boundary, which only involves the boundary faces. 
These conditions are verified in Section~\ref{ssec:computations}.

\begin{lem}[Embedding]
\label{lem:embed}
Let~$\mathcal K$ be a finite complex which consists of tetrahedra and 
prisms such that~$|\mathcal K|$ is a compact connected 3-manifold with
connected boundary. Let $\Psi\colon|\mathcal K|\to\mathbb R^3$ be given
on every cell by its cell map, and assume the following:
\begin{itemize}
\item[(a)] All cell maps have positive Jacobian on their closed
    reference cells.
\item[(b)] The cells are consistently oriented, i.e., at every interior 
    face, the two adjacent cells lie on opposite sides
    (their outward normals at the center of the face are opposite).
\item[(c)] The map~$\Psi$ is injective on~$\partial|\mathcal K|$.
\end{itemize}
Then~$\Psi$ is injective, hence an embedding, and~$\Psi(|\mathcal K|)$ 
is a cellular set.
\end{lem}

\begin{proof}
By (a) and (b), $\Psi$ is orientation preserving on every cell with respect to an orientation of $|\mathcal K|$. By (c) and the
Jordan-Brouwer separation theorem, $\mathcal S:=\Psi(\partial|\mathcal K|)$ is an embedded closed connected surface, and
$\mathbb R^3\setminus\mathcal S$ has exactly two components, $\mathcal O_{\rm in}$ (bounded) and $\mathcal O_{\rm out}$.

For $y\notin\mathcal S$, the set $\Psi^{-1}(y)$ is a compact subset of the oriented manifold $\inter|\mathcal K|$, and
therefore the Brouwer degree $\mathfrak d(y):=\deg(\Psi,\inter|\mathcal K|,y)$ is defined. It is constant on components of
$\mathbb R^3\setminus\mathcal S$. (The construction in~\cite{deimling} for open subsets of~$\mathbb R^3$ carries over to
oriented manifolds via orientation preserving charts, and so do the properties used below.) It equals the degree of $\Psi|_{\partial|\mathcal K|}\colon\partial|\mathcal K|\to
\mathbb R^3\setminus\{y\}\simeq S^2$, which is $\pm1$ on~$\mathcal O_{\rm in}$ (the embedded surface $\mathcal S$ generates
$H_2(\mathbb R^3\setminus\{y\})$) and $0$ on~$\mathcal O_{\rm out}$.

Every cell map extends to a polynomial map on a neighborhood of its reference cell with invertible derivative on the
cell, hence it is injective near every point of the cell (inverse function theorem). Therefore the preimages of any
$y$ are isolated, hence finite. Let $\mathcal Y\subset\mathbb R^3$ be the image of the 2-skeleton of $\mathcal K$. It is a finite
union of images of triangles and squares under $C^1$ maps, hence closed and of measure zero. For $y\notin \mathcal Y\cup\mathcal S$
every preimage lies in the interior of a cell, where $\Psi$ is an orientation preserving diffeomorphism, so
$\mathfrak d(y)=\#\Psi^{-1}(y)\ge0$~\cite{deimling}. Consequently, we have the
identity $\mathfrak d\equiv1$ on~$\mathcal O_{\rm in}$, since $\mathfrak d$ is $\pm1$ there and $\ge0$.

Now let $y\notin\mathcal S$ be arbitrary and $x_1,\dots,x_k$ its preimages, all in $\inter|\mathcal K|$. Choose disjoint small
neighborhoods $\mathcal N_j$ of $x_j$ with $y\notin\Psi(\partial \mathcal N_j)$. By additivity, $\mathfrak d(y)=\sum_j\deg(\Psi,\mathcal N_j,y)$, and
$\deg(\Psi,\mathcal N_j,y)=\deg(\Psi,\mathcal N_j,y')$ for all $y'$ in the component of $\mathbb R^3\setminus\Psi(\partial \mathcal N_j)$ containing
$y$. If $Z$ is a cell containing $x_j$, then $\Psi(\inter Z\cap \mathcal N_j)$ is open and has $y$ in its closure, so it contains
points $y'\notin \mathcal Y\cup\mathcal S$ arbitrarily close to $y$. For such $y'$, $\deg(\Psi,\mathcal N_j,y')=\#(\Psi^{-1}(y')\cap \mathcal N_j)\ge1$. Hence each
local degree is at least~$1$, and therefore $k\le \mathfrak d(y)\le1$, i.e., every $y\notin\mathcal S$ has at most one preimage.

Finally, suppose that some $y\in\mathcal S$ has a preimage~$x$ in the interior of~$|\mathcal K|$. Since the preimages
of~$y$ are isolated, we can choose a neighborhood~$\mathcal N$ of~$x$ with compact closure in~$\inter|\mathcal K|$
which contains no other preimage of~$y$ in its closure, so that $y\notin\Psi(\partial\mathcal N)$. The argument of the
previous paragraph shows $\deg(\Psi,\mathcal N,y)\ge1$. This degree is constant on the component~$\mathcal W$
of $\mathbb R^3\setminus\Psi(\partial\mathcal N)$ which contains~$y$, and therefore every point of~$\mathcal W$
has a preimage in~$\mathcal N$~\cite{deimling}. Since~$\mathcal W$ is an open neighborhood of~$y$, and since~$y$ lies
on the boundary of~$\mathcal O_{\rm out}$ by the Jordan-Brouwer separation theorem, there is a
point $y'\in\mathcal W\cap\mathcal O_{\rm out}$. This point has a preimage in~$\mathcal N\subset\inter|\mathcal K|$,
and the previous paragraph gives $\mathfrak d(y')\ge1$. This contradicts $\mathfrak d=0$ on~$\mathcal O_{\rm out}$.
So all preimages of points of~$\mathcal S$ lie on~$\partial|\mathcal K|$, where~$\Psi$ is injective by (c).
Hence~$\Psi$ is injective.
\end{proof}

For a tube slice~$\Pi$ (a closed disk, triangulated by~$16$ triangles) the 
pair~$(\Pi,\partial_u\Pi)$ consists of a disk and two disjoint arcs on its 
boundary. Hence
\[
\widetilde H(\Pi/\partial_u\Pi)\cong H(\Pi,\partial_u\Pi)\cong\mathbb Q \text{ in degree } 1,
\]
generated by the class~$[\gamma_\Pi]$ of any arc~$\gamma_\Pi$ in~$\Pi$ from the $u$-edge 
$j=0$ to the $u$-edge $j=J$. The same holds for $A_L$, $A_R$, $D_L$, $D_R$, which are 
slices. We always use these generators.

\begin{lem}[Transfers through tube segments]
\label{lem:tubetransfer}
Let $(Z',Z,Z'')$ be a contiguous triple, where the middle segment~$Z$ is a 
tube segment (slabs $a_0,\dots,a_1-1$) with in-slice $\Pi_{\rm in}=Z'\cap Z=\Pi_{a_0}$ 
and out-slice $\Pi_{\rm out}=Z\cap Z''=\Pi_{a_1}$. Assume that $\mathbf B=\Psi(|\mathcal K|)$ 
is a cellular set, i.e., that the map~$\Psi$ is injective (as ensured by Lemma~\ref{lem:embed}),
so that, in particular, no two prisms of~$Z$ overlap. Assume further
that $Z^-=U_Z\cup\Pi_{\rm out}$ where~$U_Z$ is the union of the two $u$-sides
of~$Z$, that $\Pi_{\rm in}\cap Z^-=\partial_u\Pi_{\rm in}$, and that 
$\Pi_{\rm out}\cap Z''^-=\partial_u\Pi_{\rm out}$. Then we have
\[
h_Z[\gamma_{\Pi_{\rm in}}]=[\gamma_{\Pi_{\rm out}}].
\]
\end{lem}

\begin{proof}
The prisms of the slab $a$ are the images $\psi_a(\beta,w)$ of $\Delta\times[0,1]$ over the $16$ triangles $\Delta$ of
$\Pi_a$. Since all slices are triangulated in the same pattern, the formula
\[
\Phi_Z\Bigl(\sum_i\beta_iq_{a_0,i},\ \frac{(a-a_0)+w}{a_1-a_0}\Bigr):=\psi_a(\beta,w)\qquad(a_0\le a<a_1,\ w\in[0,1])
\]
(where $q_{a,i}$ denotes the vertices of a triangle of $\Pi_a$) defines a continuous map
$\Phi_Z\colon\Pi_{\rm in}\times[0,1]\to Z$. It is surjective, and injective because~$\Psi$ is injective, and therefore it is a
homeomorphism. $\Phi_Z$ maps $(\partial_u\Pi_{\rm in})\times[0,1]$ onto $U_Z=\clos(Z^-\setminus Z'')$ and
$\Pi_{\rm in}\times\{1\}$ onto $\Pi_{\rm out}=Z\cap Z''$. It maps $\partial_u\Pi_{\rm in}\times\{1\}$ onto
$\partial_u\Pi_{\rm out}=Z\cap Z''^-$ and $q_{a_0,j,\nu}$ to $q_{a_1,j,\nu}$. Hence $F:=\Phi_Z$ satisfies the assumptions of
Corollary~\ref{cor:homeo} (the pairs involved are compact polyhedral pairs, hence ANRs), and $h_Z=H(F_1)$ under the
identifications of Corollary~\ref{cor:homeo}. Since $F_1$ maps $q_{a_0,j,\nu}$ to $q_{a_1,j,\nu}$, it maps
$\partial^0\Pi_{\rm in}$ onto $\partial^0\Pi_{\rm out}$ and $\partial^J\Pi_{\rm in}$ onto $\partial^J\Pi_{\rm out}$, so it maps
an arc $\gamma_{\Pi_{\rm in}}$ from $\partial^0\Pi_{\rm in}$ to $\partial^J\Pi_{\rm in}$ onto an arc from $\partial^0\Pi_{\rm out}$
to $\partial^J\Pi_{\rm out}$, which represents $[\gamma_{\Pi_{\rm out}}]$.
\end{proof}

\begin{lem}[Transfers through the junction]
\label{lem:chambertransfer}
Let~$C$ be a segment, and let the four triples $(L_4,C,L_1)$, $(L_4,C,R_1)$, 
$(R_4,C,L_1)$, and~$(R_4,C,R_1)$ be contiguous, with $L_4\cap C=A_L$, 
$R_4\cap C=A_R$, $C\cap L_1=D_L$, and $C\cap R_1=D_R$. For $\Omega\in\{D_L,D_R\}$ 
write $E'_\Omega:=\clos(C^-\setminus\Omega)$, and denote by~$\partial^0\Omega$
and~$\partial^J\Omega$ the $u$-edges of~$\Omega$. Assume the following:
\begin{itemize}
\item[(o)] $A_L$, $A_R$, $D_L$, $D_R$ are slices, i.e., triangulated closed
    disks, each with two disjoint boundary arcs~$\partial^0$ and~$\partial^J$ 
    (its $u$-edges), and~$C^-$ is a compact polyhedron with a triangulation 
    in which~$D_L$, $D_R$, $E'_{D_L}$, and~$E'_{D_R}$ are subcomplexes.
\item[(i)] $\Omega\cap E'_\Omega=\partial_u\Omega$ for $\Omega=D_L,D_R$, and 
    $D_L\cap L_1^-=\partial_uD_L$, $D_R\cap R_1^-=\partial_uD_R$.
\item[(ii)] $A_L\cap C^-=\partial_uA_L$ and $A_R\cap C^-=\partial_uA_R$.
\item[(iii)] For $\Omega=D_L,D_R$ the set~$E'_\Omega$ is the disjoint union 
    of two closed connected sets $U^0_\Omega\supset\partial^0\Omega$ and 
    $U^J_\Omega\supset\partial^J\Omega$, and each $u$-edge of~$A_L$ and of~$A_R$ 
    lies in one of~$U^0_\Omega$ or~$U^J_\Omega$, the two $u$-edges of each 
    arrival band in different ones.
\end{itemize}
For $\mathcal A\in\{A_L,A_R\}$ and $\Omega\in\{D_L,D_R\}$, we finally let 
$\eta(\mathcal A,\Omega):=+1$ if $\partial^0\mathcal A\subset U^0_\Omega$, 
and we define $\eta(\mathcal A,\Omega):=-1$ if $\partial^0\mathcal A\subset U^J_\Omega$. 
Then the transfer of~$C$ in the triple with arrival band~$\mathcal A$ and departure
band~$\Omega$ satisfies
\[
h_C[\gamma_{\mathcal A}]=\eta(\mathcal A,\Omega)\,[\gamma_\Omega].
\]
\end{lem}

\begin{proof}
Consider the triple with arrival band $\mathcal A$ and departure band~$\Omega$. To fix notation, let it be
$(L_4,C,L_1)$, and put $E:=L_1$. We apply Proposition~\ref{prop:howto}(a) to the pair $(P,P_0)$ and the homotopy $F$ given by
\[
(P,P_0):=(\mathcal A,\mathcal A\cap C^-)=(\mathcal A,\partial_u\mathcal A),\qquad F(x,t):=\phi\bigl(x,t\,\tau_C(x)\bigr).
\]
$F$ is continuous because $\tau_C$ is (Proposition~\ref{prop:block}). We have $F_0=\mathrm{id}$ and
$F_1(\mathcal A)\subset C^-$. On $P_0$ we have $\tau_C=0$, and therefore $F(P_0\times[0,1])=P_0$. By (ii) and (iii), $P_0$ is contained in
$E'_\Omega=\clos(C^-\setminus E)$. Hence $h_C=\widetilde H(g)$, where $g$ is the map induced by $F_1$ composed with
$j_C$.

The path $\tilde\gamma:=F_1\circ\gamma_{\mathcal A}$ runs in $C^-$ from $\partial^0\mathcal A$ to $\partial^J\mathcal A$. We have
$C^-=\Omega\cup E'_\Omega$ and $\Omega\cap E'_\Omega=\partial_u\Omega$ by (i). Since $\Omega$ and $E'_\Omega$ are subcomplexes of $C^-$ by (o),
excision gives an isomorphism
\[
\iota\colon H_1(\Omega,\partial_u\Omega)\to H_1(C^-,E'_\Omega),
\]
which is induced by the inclusion of pairs $(\Omega,\partial_u\Omega)\to(C^-,E'_\Omega)$. The restriction
of this inclusion to~$\partial_u\Omega$ is the inclusion $\kappa\colon\partial_u\Omega\to E'_\Omega$. Let
\[
\partial_\Omega\colon H_1(\Omega,\partial_u\Omega)\to\widetilde H_0(\partial_u\Omega),\qquad
\partial_E\colon H_1(C^-,E'_\Omega)\to\widetilde H_0(E'_\Omega)
\]
be the connecting homomorphisms of the two pairs. By naturality of the connecting homomorphism
with respect to maps of pairs, one then has $\partial_E\circ\iota=\kappa_*\circ\partial_\Omega$.
Notice that $\partial_\Omega$ is injective, since $H_1(\Omega)=0$ ($\Omega$ is a
disk by (o)). In addition, $\kappa_*$ is injective, since by (iii) the two $u$-edges of $\Omega$ lie in
different components of $E'_\Omega$.
Hence $\partial_E\circ\iota$ is injective, and so is $\partial_E$, since $\iota$
is an isomorphism. Now
$\partial_E[\tilde\gamma]=[\tilde\gamma(1)]-[\tilde\gamma(0)]$. If we have $\partial^0\mathcal A\subset U^0_\Omega$, then by
(iii) $\tilde\gamma(0)\in U^0_\Omega$ and $\tilde\gamma(1)\in U^J_\Omega$. Since $U^0_\Omega$ and $U^J_\Omega$ are connected, this gives
\[
\partial_E[\tilde\gamma]=[\text{pt}\in U^J_\Omega]-[\text{pt}\in U^0_\Omega]=\kappa_*\partial_\Omega[\gamma_\Omega]=\partial_E\,\iota[\gamma_\Omega],
\]
hence $[\tilde\gamma]=\iota[\gamma_\Omega]$. If $\partial^0\mathcal A\subset U^J_\Omega$, the same computation gives
$[\tilde\gamma]=-\iota[\gamma_\Omega]$.

Finally, $j_C$ is induced by the inclusion $(\Omega,\partial_u\Omega)\to(\Omega,\Omega\cap E^-)$, which is the identity by
(i). Using the isomorphisms $\widetilde H(X/Y)\cong H(X,Y)$ for compact polyhedral pairs (Appendix), we obtain
$h_C[\gamma_{\mathcal A}]=\eta(\mathcal A,\Omega)[\gamma_\Omega]$.
\end{proof}

Lemma~\ref{lem:chambertransfer} replaces the homeomorphism of Corollary~\ref{cor:homeo} by the
combinatorics of the exit set of the junction. Such a homeomorphism need not be available for the
junction, and in any case our construction does not provide one, since the junction is not built as
a stack of prisms over an arrival band. No integration of the flow is needed. Finally, in addition to
the above four lemmas we need an elementary fact on invariant parts.

\begin{prop}[Empty invariant parts]
\label{prop:inv}
Let~$Z$ be a compact set and let $c\in\mathbb R^3$ be such that 
$c\cdot V>0$ on~$Z$. Then the invariant part of~$Z$ is empty.
\end{prop}

\begin{proof}
Let~$S'$ be the invariant part. It is compact (it is closed in~$Z$). 
If $S'\neq\emptyset$, the function $c\cdot x$ attains its minimum on~$S'$ 
at some~$x_0$. The negative semi-trajectory of~$x_0$ lies in~$S'$, but 
$c\cdot\phi(x_0,t)$ is strictly increasing, and thus 
$c\cdot\phi(x_0,-t)<c\cdot x_0$ for $t>0$. This is a contradiction.
\end{proof}

\subsection{The computations}
\label{ssec:computations}
As mentioned in the introduction, the rigorous computer verification of isolating 
blocks was also considered in~\cite{sw,fgmmp}. Here, all verifications 
are carried out for the explicit block in \emph{exact rational arithmetic}. 
The vertices are binary floating-point numbers, hence rationals, and~$\sigma$, 
$b$, and~$r$ are all rational. No rounding occurs, and therefore every statement below 
is a theorem about the block, not an approximation. Floating-point arithmetic 
is used only to \emph{propose} candidates, for example separating planes, 
which are then checked exactly.

The main tool for our approach is the Bernstein form of polynomials~\cite{farouki}. 
On every face, the flux~$V(x)\cdot n(x)$ is a polynomial in the face parameters,
since the vector field~$V$ is quadratic and the normal is constant on a
triangle, and bilinear on a bilinear patch (a lateral face of a prism, see 
Section~\ref{ssec:construction}). Hence the flux is of degree~$2$ 
on a triangle and of degree~$(3,3)$ on a bilinear patch. If all Bernstein 
coefficients on the face are positive (respectively negative), then so is the 
polynomial. The coefficients are computed exactly from the values at the 
vertices and edge midpoints of a triangle, and at the points
$(i/3,j/3)$, $0\le i,j\le3$, of a bilinear patch. If they are inconclusive, 
the face is subdivided, and the test is repeated on the pieces up to four times.
The same method certifies the sign of the following:
\begin{itemize}
\item The Jacobian of a prism map, which is linear in~$\beta$, and quadratic
    in~$w$.
\item $n_1\cdot d_2$ and $n_2\cdot d_1$ along an edge (with unnormalized normals
    and conormals obtained by differentiating the face map transversally to the
    edge), which are quadratic in the edge parameter.
\item $c\cdot V$ on a prism, which is degree~$2$ in~$\beta$, and degree~$2$
    in~$w$, and with Bernstein coefficients on~$\Delta^2\times[0,1]$.
\end{itemize}
The vertex conditions~(H3) are decided by solving, for every cell~$Y\ni v$, 
the $3\times3$ system that expresses~$\pm V(v)$ in the edge vectors of~$Y$ 
at~$v$, again exactly. More precisely, the following statements were verified,
see also the description in Section~\ref{ssec:code}.

\smallskip\noindent\textbf{(P1) Cell complex and embedding.}
\begin{itemize}
    \item All $151{,}041$ cell Jacobians are positive.
\item Every face lies in one or two cells. The two cells at each interior 
    face lie on opposite sides.
\item All $130{,}440$ vertices lie on the boundary, and every vertex link 
    is a disk, which shows that~$|\mathcal K|$ is a compact 3-manifold 
    with boundary.
\item The boundary surface consisting of~$145{,}684$ faces is connected. 
    Since every vertex lies on the boundary, every component of~$|\mathcal K|$ 
    meets this connected surface, and therefore~$|\mathcal K|$ is connected 
    as well.
\item Every bilinear boundary face is injective. Its normals at the corners 
    have positive scalar product with the normal at the center, and therefore its projection 
    is a bilinear map with positive Jacobian onto a convex quadrilateral.
\item Any two boundary faces with overlapping bounding boxes, i.e., $5{,}625{,}945$ 
    such pairs, meet at most in a common vertex or edge. Each face lies in the convex 
    hull of its vertices, and for each pair an exactly verified plane separates the 
    two vertex sets. This happens strictly if the faces share no vertex, and through 
    the shared vertex or edge otherwise. No two boundary faces share two vertices 
    that do not form a common edge, or more than two vertices. For~$4{,}026$ pairs
    of triangles sharing one vertex, which occurs mostly nearly coplanar neighbors 
    on the walls and caps, the following sufficient condition is verified instead
    of a separating plane: The two other vertices of one triangle lie strictly on 
    one side of the plane of the other.
\end{itemize}
By Lemma~\ref{lem:embed}, the map~$\Psi$ is therefore an embedding and~$\mathbf B$
is a cellular set. Moreover, the tubes have the product structure described in
Section~\ref{ssec:construction}, which is used in the proof of
Lemma~\ref{lem:tubetransfer}. In each tube, the grid vertices~$q_{a,j,\nu}$ are
distinct, and every slab~$a$ consists of~$16$ prisms whose vertices~$v_i$
and~$v'_i$ are grid vertices~$q_{a,j,\nu}$ and~$q_{a+1,j,\nu}$ with the
same~$(j,\nu)$. These prisms lie over the same~$16$ triangles of the slice in every
slab, and each of these triangles has a vertex that does not lie on a $u$-edge.

\smallskip\noindent\textbf{(P2) Block conditions.} Hypotheses (H1)-(H3) of 
Lemma~\ref{lem:firstorder} hold for each of the nine segments, each of the ten 
consecutive unions $C\cup L_1$, $L_k\cup L_{k+1}$, $L_4\cup C$ and their
$R$-counterparts, and the whole block~$\mathbf B$.
Each of these configurations is a 3-manifold with connected boundary, vertex 
links are disks or spheres, every face lies in one or two of its cells, and 
its exit or entrance set contains no vertex outside the exit or entrance faces.
Thus, the exit set is exactly the union of the closed exit faces, and similarly 
for the entrance set. For example, in~$\mathbf B$ one has:
\begin{itemize}
\item All $145{,}684$ boundary faces are certified exit faces ($19{,}798$) or 
    entrance faces ($125{,}886$).
\item All $25{,}960$ edges where exit meets entrance are convex.
\item The vertices split into $3{,}318$ exit points, $101{,}162$ entrance points,
    as well as $25{,}960$ external tangencies.
\end{itemize}
The exit faces are the $u$-sides of the tubes, the caps, and~$G_b$. The 
entrance faces are the $s$-sides, the walls and~$G_t$. In every tube segment, 
each lateral face over a $u$-edge of the slices and each triangle of the out-slice 
is an exit face, and each lateral face over an $s$-edge and each triangle of the 
in-slice is an entrance face. This is checked face by face. In~$C$, the arrival 
bands are entrance faces and the departure bands exit faces. As an additional
consistency check, which is not needed for the proof, hypotheses (H1)-(H3) are also 
verified for the blocks $C\cup L$ and $C\cup R$, and 
for the union of the loop of Theorem~\ref{thm:lor} for the word~$LR$ in 
the two-sheet cover of Lemma~\ref{lem:cover}, which contains the junction
configurations~$(L_4,C,R_1)$ and~$(R_4,C,L_1)$.

\smallskip\noindent\textbf{(P3) Invariant parts.}
The junction~$C$ lies in the convex hull of its vertices, hence in 
the box given explicitly by $|x|\le2.7456$, $|y|\le2.4017$, $z\ge8.1181$. 
There
\[
\dot z=xy-bz\le 2.7456\cdot2.4017-\tfrac83\cdot8.1181<-15.05,
\]
computed with the exact coordinates.
For the tube segments, one has $c_k\cdot V>0$ on~$L_k$ with
$c_1=(447,710,-544)$, $c_2=(408,97,908)$, $c_3=(-593,-798,-109)$, and 
$c_4=(-498,-30,-867)$ (times $10^{-3}$). The precisely computed 
minimal Bernstein coefficients over all prisms are $6.389$, $25.48$, 
$30.37$, and~$45.47$, respectively. Similarly we 
have~$M(c_k)\cdot V>0$ on~$R_k$.
By Proposition~\ref{prop:inv}, all segments therefore have empty 
invariant parts.

\smallskip\noindent\textbf{(P4) Glued slices.} Let~$(Z,Z')$ be any
of the consecutive pairs $(C,L_1)$, $(L_k,L_{k+1})$, $(L_4,C)$, 
and their $R$-counterparts, and~$\Pi$ the slice along 
which they are glued. Then we have:
\begin{itemize}
\item The vertex sets of~$Z$ and~$Z'$ intersect exactly in the
    vertices of~$\Pi$.
\item All~$18$ vertices of~$\Pi$ are external tangencies of~$Z$.
\item In~$Z'$, the~$4$ vertices on~$\partial_u\Pi$ are external
    tangencies, and the other~$14$ are entrance points.
\end{itemize}
Every triangle of~$\Pi$ has an entrance vertex in~$Z'$, and therefore~(P2) 
implies that it is an entrance face of~$Z'$. Since the outward normals of~$Z$ 
and~$Z'$ on~$\Pi$ are opposite, it is an exit face of~$Z$. Together with~(P2), 
this gives $\Pi\subset Z^-\cap Z'^+$. Moreover, the set~$Z'^-$ is the union 
of the closed exit faces of~$Z'$ in view of~(P2). It meets the entrance triangles
of~$\Pi$ only in common edges and vertices, all of whose vertices lie in~$Z'^-$, 
i.e., on~$\partial_u\Pi$. Since the only edges of~$\Pi$ with both vertices 
on~$\partial_u\Pi$ are the two $u$-edges, $\Pi\cap Z'^-\subset\partial_u\Pi$.
Conversely, each $u$-edge of~$\Pi$ is an edge of an exit face of~$Z'$, i.e., of a 
$u$-side if~$Z'$ is a tube segment (checked face by face in~(P2)), and of a 
face of~$E'_\Omega$ if $Z'=C$ (checked in~(P5)). Hence $\Pi\cap Z'^-=\partial_u\Pi$.
Non-consecutive segments share no vertex.

The first item of~(P4) also gives $Z\cap Z'=\Pi$. Indeed, $\Psi$ is injective by
Lemma~\ref{lem:embed}, and therefore~$Z\cap Z'$ is the image of the union of the
cells of~$\mathcal K$ (of any dimension) that belong to both~$Z$ and~$Z'$. All vertices of
such a common cell are vertices of~$\Pi$. At least one of the two segments is a
tube segment, and every prism of a tube joins two consecutive slices. Hence the only cells
of a tube segment whose vertices all lie in one slice are the triangles, edges, and
vertices of that slice, which shows $Z\cap Z'\subset\Pi$. Conversely, $\Pi$ is a slice
of every tube segment in the pair. If one of the segments is~$C$, then~$\Pi$ is one
of the bands~$D_L$, $D_R$, $A_L$, $A_R$, whose triangles are faces of~$C$ by~(P5).
Hence $\Pi\subset Z\cap Z'$.

\smallskip\noindent\textbf{(P5) The exit set of the junction.} The exit faces
of the junction~$C$ are exactly the caps, which are $6{,}982$ triangles forming
two connected components~$\Xi_-$ and~$\Xi_+$, the strip~$G_b$, and the departure
bands~$D_L$ and~$D_R$.
Its entrance faces are exactly the walls, $G_t$, $A_L$, and~$A_R$.
The exit faces of~$C$ with all vertices on~$D_L$ or~$D_R$, and the entrance
faces of~$C$ with all vertices on~$A_L$ or~$A_R$, are exactly the~$16$ triangles
of the respective slice. This is checked directly from the vertex lists.

By~(P2), the exit set~$C^-$ is the union of the closed exit faces. For $\Omega=D_L$, 
the set~$E'_\Omega$ (the union of the closed exit faces other than those 
of~$\Omega$) has exactly two components, namely the union $U^0=\Xi_-\cup D_R\cup G_b$,
which contains~$\partial^0D_L$, and $U^J=\Xi_+$, which contains~$\partial^JD_L$.
Moreover $\Omega\cap E'_\Omega=\partial_u\Omega$. For $\Omega=D_R$ the 
components are $U^0=G_b\cup D_L\cup \Xi_+\supset\partial^0D_R$ and 
$U^J=\Xi_-\supset\partial^JD_R$. The identification of the components 
with the named parts~$\Xi_\pm$, $G_b$, $D_L$, and~$D_R$ uses the face tags 
of the data file and is only descriptive. The proof uses only that~$E'_\Omega$ 
has two components, and which $u$-edges they contain. Finally,
\[
\partial^0A_L\subset \Xi_-,\quad \partial^JA_L\subset \Xi_+,\quad 
\partial^0A_R\subset \Xi_+,\quad \partial^JA_R\subset \Xi_-.
\]
Here each of the $u$-edges $\partial^0\Omega$, $\partial^J\Omega$, 
$\partial^{0}A_{L,R}$, and $\partial^JA_{L,R}$ is checked to be an 
edge of a face of~$E'_\Omega$ (respectively of~$\Xi_\pm$), not only
to have its vertices there. All these statements are about finitely 
many vertices and faces with exactly known types. They give
\[
\eta(A_L,D_L)=\eta(A_R,D_R)=+1,\qquad \eta(A_L,D_R)=\eta(A_R,D_L)=-1.
\]
These signs agree with the monotonicity of the two branches of the 
one-dimensional map~$\ell$ in Figure~\ref{fig:lorenzmap}(c).

\subsection{A computer-assisted proof of chaos}
\label{ssec:chaos18}
We now show that the block~$\mathbf B$ of Section~\ref{ssec:construction} 
is a Lorenz block in the sense of Definition~\ref{def:lorenz}, with $m=4$, 
so that Theorem~\ref{thm:lor} applies. We use the notation $A_L$, $A_R$, $D_L$,
and~$D_R$ of Section~\ref{ssec:construction}, which agrees with that of 
Section~\ref{ssec:symb}.

\begin{thm}
\label{thm:chaos18}
Let $\sigma=10$, $b=8/3$, $r=18$ in~\eqref{eq:lor}, and let~$\mathbf B$ 
be the block of Section~\ref{ssec:construction}, with the segments~$C$, 
$L_1,\dots,L_4$, and~$R_1,\dots,R_4$. Then~$\mathbf B$ is a Lorenz
block for the flow of~\eqref{eq:lor}. Consequently, if~$S$ is 
the invariant part of~$\mathbf B$, if we let
\[
A:=(L_4\cup R_4)\cap C\cap S=(A_L\cup A_R)\cap S,
\]
if $\alpha\colon A\to A$ denotes the first return map, if
$\pi\colon A\to\Sigma=\{L,R\}^{\mathbb Z}$ is the itinerary map
as in Proposition~\ref{prop:return}, and if~$\theta$ denotes the 
shift map on~$\Sigma$, then the following statements hold:
\begin{itemize}
\item[(a)] For every periodic sequence $s\in\Sigma$ with basic 
    period~$p$, there exists a periodic point $x_s\in A$ of~$\alpha$ 
    with basic period~$p$ and~$\pi(x_s)=s$. This point lies on a
    periodic orbit of~\eqref{eq:lor}.
\item[(b)] The map~$\pi$ is surjective and $\pi\circ\alpha=\theta\circ\pi$, 
    i.e., the return map~$\alpha$ is semiconjugate to the full shift on
    two symbols.
\end{itemize}
\end{thm}

\begin{proof}
\emph{Step 1: Segments and (L1).}
\begin{itemize}
\item By~(P1) and Lemma~\ref{lem:embed}, the set~$\mathbf B$ is a cellular
    set, and so are its segments and their unions. They are subcomplexes of 
    an embedded complex, and~(P2) verifies that they are manifolds.
\item According to~(P2) and Lemma~\ref{lem:firstorder}, each of $C$, $L_k$, and~$R_k$, 
    each consecutive union, and~$\mathbf B$ itself is a block. Its exit set
    is the union of its closed exit faces, and its entrance set the union of 
    its closed entrance faces. In view of~(P2) there are no further exit or 
    entrance points.
\item Due to~(P3) and Proposition~\ref{prop:inv}, the nine blocks~$C$, $L_k$, 
    and~$R_k$ are segments.
\item By~(P4), every consecutive pair~$(Z,Z')$ satisfies $Z\cap Z'=\Pi\subset Z^-\cap Z'^+$,
    and therefore it is proper. Its union is a block, which shows that it is contiguous.
\item Any two segments that are not consecutive share no vertex in view of~(P4), and are 
    therefore disjoint, since~$\Psi$ is injective. Any three segments contain two 
    non-consecutive ones, and thus no point lies in three segments.
\end{itemize}
The consecutive pairs are exactly the pairs listed in~(L1) with $m=4$, and
therefore~(L1) is satisfied. Combinatorially, the arrangement is that of Figures~\ref{fig:lor} 
and~\ref{fig:por}, with four instead of eight segments on each side.

\emph{Step 2: Condition~(L2).} For each pair~$(Z,Z')$ of~(L1), the set
$\Pi=Z\cap Z'$ is a slice (one of~$D_L$, $D_R$, $A_L$, and~$A_R$, or an
inner slice of a tube), and $\Pi\cap Z'^-=\partial_u\Pi$ in view of~(P2), (P4), 
and~(P5), see also the paragraph after~(P4). These are compact polyhedra, hence ANRs, 
and $H(\Pi,\partial_u\Pi)\cong\mathbb Q$ in degree~$1$, generated by~$[\gamma_\Pi]$.

\emph{Step 3: Condition~(L3).}
\begin{itemize}
\item For the tube triples, Lemma~\ref{lem:tubetransfer} applies. Its hypotheses 
    follow from~(P1) and~(P2), including the face-by-face identification of the exit 
    faces of the tube segments, as well as~(P4). This implies $h_Z[\gamma_{\Pi_{\rm
    in}}]=[\gamma_{\Pi_{\rm out}}]$.
\item For the four junction triples, Lemma~\ref{lem:chambertransfer} applies.
    The junction~$C$ is a segment, the triples are contiguous by Step~1,
    assumption~(o) holds since~$C$ is a union of tetrahedra and~$C^-$ is the 
    union of its closed exit triangles by~(P2), hypotheses~(i) and~(ii) follow 
    from~(P2), (P4), and~(P5), and~(iii) is~(P5). Together this yields
    $h_C[\gamma_{\mathcal A}]=\eta(\mathcal A,\Omega)[\gamma_\Omega]$ with 
    the signs $\eta=\pm1$ given in~(P5).
\end{itemize}
All these transfers are isomorphisms. Hence the set~$\mathbf B$ is a Lorenz 
block, and~(a) and~(b) follow from Theorem~\ref{thm:lor} and
Proposition~\ref{prop:return}.
\end{proof}

The proof gives even more. For a periodic word $s=(s_0,\dots,s_{p-1})$, 
the composed transfer of the loop in the proof of Theorem~\ref{thm:lor} acts 
on $\widetilde H(A_{s_{p-1}}/\partial_uA_{s_{p-1}})\cong\mathbb Q$ by
multiplication with
\[
\prod_{n=0}^{p-1}\eta(A_{s_{n-1}},D_{s_n})=
(+1)^{\#\{n:\,s_{n-1}=s_n\}}
(-1)^{\#\{n:\,s_{n-1}\neq s_n\}}=+1,
\]
since the number of changes of letter in a cyclic word is even. Hence 
$h_{\mathbf B_s}=\mathrm{id}$, and the fixed point index of~$m_{\mathbf B_s}$ 
on its fixed points other than~$\ast$ is~$\Lef(h_{\mathbf B_s})=-1$,
for every word.

\begin{rem}
\label{rem:margins}
The proof uses only the sign conditions verified in exact arithmetic, 
but it is reassuring that they hold with some room. The relative 
flux~$V\cdot n/(|V|\,|n|)$, sampled on all boundary faces during 
the (non-rigorous) construction of the block, is at least~$0.0025$ on all boundary
faces. This minimum is attained on the tube $u$-sides, and the minima 
on the walls and caps are~$0.0032$ and~$0.0039$. The analogous sampled
margin of the vertex conditions is at least~$0.0029$.

The construction
is tuned for $r=18$. We have tested it at only two other parameter
values. At $r=16$ and $r=20$, the same construction with re-chosen
windows still satisfies the one-dimensional covering conditions, but
some faces of the junction are no longer transversal (at $r=16$ this
is confirmed by the exact tests, at $r=20$ by sampling). Thus, a
retuning of the junction would be needed for other values of~$r$.
\end{rem}

\begin{rem}
\label{rem:index}
Since~$\mathbf B$ is an isolating block, $H(\mathbf B,\mathbf B^-)$ is the 
homology Conley index of its invariant part~$S$~\cite{conley}. This index plays 
no role in the proof, but we have computed it, together with some related 
homologies, with integer coefficients, from a triangulation of the cell 
complex of~$\mathbf B$, with the exit and entrance faces determined exactly 
as in~(P2). All these homology groups turn out to be free, and one obtains 
the following. The block~$\mathbf B$ 
has the homology of a handlebody of genus two, i.e., $H(\mathbf B)$ has rank~$1$ in degree~$0$, 
rank~$2$ in degree~$1$, and vanishes in all other degrees. The exit 
set~$\mathbf B^-$ and the entrance set~$\mathbf B^+$ are both connected, and 
their homology has the same ranks as that of~$\mathbf B$. Moreover, the 
inclusion $\mathbf B^-\hookrightarrow\mathbf B$ induces an isomorphism in 
homology, and therefore
\[
H(\mathbf B,\mathbf B^-)=0 ,
\]
i.e., the homology Conley index of~$S$ is trivial. In particular, the Conley 
index of the whole block detects neither the symbolic dynamics in~$S$ nor 
even the fact that~$S\neq\emptyset$. This is why we work with loops of 
segments and their transfers instead. By contrast, for the loop 
blocks~$\mathbf B_s$ of the proof of Theorem~\ref{thm:lor}, the same 
computation for the words $s=L$, $LR$, and~$LLR$ shows that $H(\mathbf B_s)$ 
has rank~$1$ in degrees~$0$ and~$1$ (the homology of a solid torus), that 
the exit set has two components, and that 
$H(\mathbf B_s,\mathbf B_s^-)\cong\mathbb Z$ in degrees~$1$ and~$2$ and 
vanishes otherwise. This is the index of a hyperbolic 
periodic orbit with a two-dimensional orientable unstable manifold. 
Both results are consistent with the transfers computed above. If one 
combines the transfers through the two tubes into one map~$\chi$ on the 
two-dimensional space $H(A_L\cup A_R,\partial_uA_L\cup\partial_uA_R)$, 
then, with respect to the basis $[\gamma_{A_L}]$, $[\gamma_{A_R}]$, 
the signs~$\eta$ give the matrix of~$\chi$ with entries~$+1$ on and~$-1$ 
off the diagonal. Thus $\mathrm{id}-\chi$ is invertible, while 
$\mathrm{id}-h_{\mathbf B_s}=0$ for every loop. Heuristically, the homology 
Conley index of the suspension of a return map is given by the kernel and 
cokernel of~$\mathrm{id}-\chi$, shifted in degree.
\end{rem}

\subsection{Data and programs}
\label{ssec:code}
The Lorenz block, i.e., its vertices, cells, the tube grids, and the faces 
of the junction, is given in the file \texttt{lorenz\_block\_r18.txt} in the 
software accompanying this paper, which is available in the repository
\url{https://github.com/almost6heads/lorenz-transient-chaos}. Coordinates
are written as the shortest decimal strings that round-trip to the binary
floating-point values. These values define the block. The SHA-256 checksum 
of the file is
\[
\texttt{601938da4525354115c84b2471aba291\,b905db8fed826e4cd733cbeb280fb291}.
\]
The software also encompasses the following Julia~\cite{julia} programs:
\begin{itemize}
\item \texttt{validate.jl} performs all computations (P1)-(P5) in exact 
    rational arithmetic in about ten minutes on four threads, using
    Julia~1.13.1, and it reports every verified statement.
\item \texttt{visualize.jl} and \texttt{visualize\_dynamics.jl} produce 
    all figures of Sections~\ref{ssec:dyn18}-\ref{ssec:construction}.
\item \texttt{blockindex.jl} computes the homology groups of 
    Remark~\ref{rem:index}, which are not needed for the proof.
\item \texttt{construct/build\_block.jl} rebuilds the block from scratch,
    following Sections~\ref{ssec:dyn18} and~\ref{ssec:construction}. The 
    tetrahedra of the junction are produced by TetGen, which is not
    deterministic, and therefore a rebuilt block differs slightly from
    the published one. However, it passes the same validation.
\end{itemize}
The general routines, i.e., Bernstein bounds on faces and edges, vertex 
cones, links, and separation of faces, form the self-contained module 
\texttt{ExactTransversality.jl}, with unit tests that include configurations 
which must be rejected (such as tangential faces, reflex exit/entrance edges, 
pass-through and degenerate vertex cones, pinched vertices, folded cells, 
folded bilinear patches, intersecting faces) and a face whose sign is 
certified only after subdivision. As a further check, the validation 
rejects a junction built in the same way for $r=16$. Its~$1102$ uncertified
faces are the faces found non-transversal by sampling, and there are also
non-convex mixed edges and pass-through vertices.
Finally, the repository also contains models of the block for multicolor
3D printing, colored either by the exit and entrance faces or by the
segments of the block. They serve only as an illustration and are not
part of the proof.
\section{Final remarks}
\label{sec:final}
\begin{figure}[tbp]
\begin{center}
\includegraphics{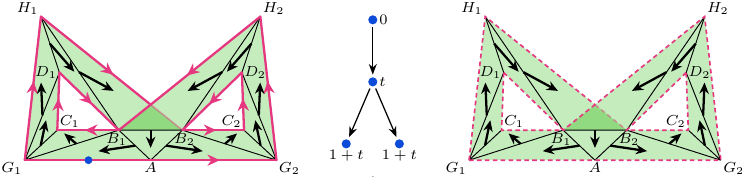}
\end{center}
\caption{Left: A combinatorial model of chaotic dynamics in the Lorenz
system~\cite[Figure~4]{mstw}, inspired by~\cite{williams}. Faces are shown in
green, and the edges that do not belong to the repeller are shown in magenta.
The triangles~$H_1B_1B_2$ and~$H_2B_1B_2$ intersect only in the edge~$B_1B_2$,
and the darker green triangle is the region where they overlap in the drawing. The blue dot marks the critical edge~$G_1A$, i.e., the stationary
saddle. Middle: The Conley-Morse graph of the minimal Morse
decomposition~\cite[Sections~2.4 and~9.1]{m17} of the combinatorial model on the left.
Its vertices are labeled with the Poincar\'e polynomials of the Conley indices of
the Morse sets. Right: A repelling isolated invariant set of the combinatorial
model on the left.}
\label{fig:combinatorial-lorenz}
\end{figure}

\begin{figure}[tbp]
\begin{center}
\includegraphics{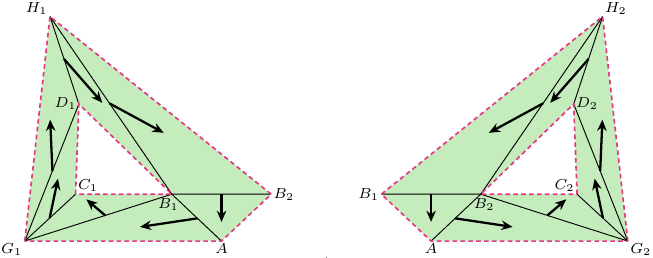}
\end{center}
\caption{The two repelling periodic orbits contained in the repeller shown in the
right panel of Figure~\ref{fig:combinatorial-lorenz}. The dashed magenta edges do
not belong to the orbits.}
\label{fig:combinatorial-lorenz-2}
\end{figure}

Although the present paper focuses on the Lorenz system, a substantial part of
our method can potentially be used to automatically detect, and to prove the
existence of, gradient and recurrent dynamics in a broad class of differential
equations. To explain this, consider the combinatorial model of Lorenz dynamics
discussed in~\cite[Figure~4]{mstw}, which is shown in the left panel of
Figure~\ref{fig:combinatorial-lorenz}. For the main concepts of combinatorial
topological dynamics, we refer the reader to~\cite[Section~5.3]{mstw}
and~\cite{lkmw, m17}. This combinatorial model is defined on a branched
combinatorial 2-manifold with boundary. It has a Morse decomposition which
consists of two attracting periodic orbits (the inner parts of the boundary), a
stationary saddle (the bottom left 1-cell~$G_1A$), and a repeller which consists
of all 2-cells and all 1-cells not in the boundary. The Conley-Morse graph
associated with this Morse decomposition is shown in the middle panel of
Figure~\ref{fig:combinatorial-lorenz}, and the repeller is shown in the right
panel. The repeller contains only regular combinatorial vectors, i.e., doubletons
which consist of an edge and an adjacent 2-cell, indicated by an arrow from the
edge into the 2-cell. The repeller has zero Conley index, and it is the union of
two proper isolated invariant subsets, namely the two repelling periodic orbits
shown separately in Figure~\ref{fig:combinatorial-lorenz-2}. The two orbits
merge along the edge~$B_1B_2$, share this edge and the triangle~$AB_1B_2$, and
then split by leaving the triangle in opposite directions. Note that such a
behavior is possible, since the combinatorial dynamics is multivalued.
Interestingly, each of the two periodic orbits, considered as a singleton,
constitutes a Morse predecomposition in the sense of~\cite{lmm}, in which all
cells not in the periodic orbit lie on the homoclinic connection to the orbit.

The Lorenz block in Figure~\ref{fig:lor} exhibits exactly the same combinatorial
behavior. If we decompose its segments, which are shown in
Figure~\ref{fig:por}, into the cells of a CW complex, then we obtain a
combinatorial multivector field with a repeller which consists of all cells not
contained in the exit set of the block, i.e., in the magenta faces of
Figure~\ref{fig:lor}. Each segment without its own exit set is a regular
multivector in the sense of~\cite{lkmw}, and it is contained
in the repeller. The repeller has Conley index zero, and it is the union of two
periodic orbits which merge and then split at the central segment~$C$. The
Conley index of each of the two periodic orbits is that of a planar repelling
periodic orbit.

\begin{figure}[tbp]
\begin{center}
\includegraphics{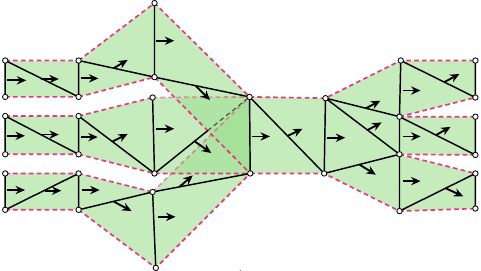}
\end{center}
\caption{An example of a combinatorial dynamical system in which the vertical
edges on the left are assumed to be glued to the vertical edges on the right. It
features three repelling periodic orbits which merge, i.e., they all enter the
square in the middle through its left edge and share its two triangles, and
which then split again, when they leave the fan to the right of this square
through three different vertical edges. The edges of the orbits are
black, and the remaining edges are dashed in magenta. Where faces overlap, they
appear in a darker shade of green. Combining the arguments
of~\cite[Theorem~2.1]{mstw} with those of Section~\ref{sec:lorenz}, one can
show that every strongly admissible semiflow associated with this combinatorial
dynamical system exhibits a chaotic invariant set which is semiconjugate to a shift on three symbols. The example
can easily be generalized to the case of a shift on~$n$ symbols.}
\label{fig:combinatorial-lorenz-3}
\end{figure}
In order to make the methods of this paper work in a general setting, one
requires a combinatorial multivector field with two or more repelling periodic
orbits which merge and split (see Figure~\ref{fig:combinatorial-lorenz-3} for an
example with three such orbits), together with an associated flow which is
strongly admissible in the sense of~\cite[Definition~5.17]{mstw}.

Morse decompositions and predecompositions of a combinatorial multivector
field~$\mathcal V$ can be found efficiently by decomposing the associated
$\mathcal V$-digraph into strongly connected components, and by detecting
strongly connected subsets of these components with the help of standard graph
algorithms. As discussed in~\cite{mw21} and~\cite[Section~5]{mstw}, if the
combinatorial multivector field is associated with a strongly admissible
semiflow, then the gradient and recurrent combinatorial dynamics can be
rigorously lifted to the semiflow. Thus, in order to automatically detect and
rigorously verify the gradient and recurrent structure of a differential
equation, one crucial challenge remains: The construction of a combinatorial
multivector field from the differential equation which, on the one hand,
detects interesting dynamics and, on the other hand, makes the flow of the
differential equation strongly admissible. This challenge is ambitious, but not
hopeless, as the results of~\cite{fmpw} and of the present paper indicate. It
constitutes an interesting direction of future research.
\section*{Acknowledgments}
M.M.\ and R.S.\ were partially supported by the Polish National Science Center under Opus 
Grant No.\ 2025/57/B/ST1/00550. T.W.\ was partially supported by the Simons Foundation under
Award~581334 and Grant SFI-MPS-TSM-00013686.

In addition, the authors acknowledge use of Anthropic’s Claude Opus 5.5 for assistance
throughout the numerical and writing parts of this project. Claude served as a dialogue 
partner during the construction of the Lorenz block, flagged gaps and errors in arguments, 
helped structure and edit the exposition, and was instrumental in writing and validating
numerical scripts and the paper’s verification software. The authors retain full responsibility
for the correctness of all mathematical content. Every proof and computation has been independently
checked, and the code accompanying this paper independently reproduces every numerical claim.

\appendix

\section{Some notions in topology}
We use the singular homology functor $H$ with coefficients in the field of rational numbers $\mathbb Q$.
The \emph{reduced homology} of a non-empty space $X$ is defined as 
\[
\widetilde{H}(X):=\ker H(X\to \{\rm point\}).
\]  
Let $x_0$ be a base point of $X$. Since $H(X,x_0)$ is naturally isomorphic to $\widetilde H(X)$,
it is convenient to use the functor $\widetilde H$ in statements concerning pointed spaces.
Let $(X,A)$ be a topological pair. By $Z(X,A)$ we denote its group of singular cycles.
The \emph{quotient space} $X/A$ is
defined as the set $X\setminus A\cup \{\ast\}$, where $\ast$ is a point outside
of $X\setminus A$, with the strongest topology for which the \emph{quotient map}
$X\to X/A$, which is the identity on $X\setminus A$ and maps $A$ to $\ast$, is continuous. 
In particular, $X/\emptyset=X\cup \{\ast\}$ with the topology of the disjoint
union. We treat $X/A$ as a pointed space with $\ast$ as the base point.
If $(X,A)$ is a pair of compact sets and $U\subset A$
is open in $X$, the sets $X\setminus U/A\setminus U$ and $X/A$
coincide, both
in the set-theoretic and in the topological sense.
We refer to such a removal of $U$ as to
an \emph{excision}.                                      

If $f\colon (X,A)\to (Y,B)$ then there is a unique induced pointed map 
$f'\colon X/A\to Y/B$
which associates $f(x)$ to $x$ if 
$x\in X\setminus A$ and $f(x)\in Y\setminus B$,
and $\ast$ elsewhere. The quotient maps induce the commutativity of the diagram
\begin{equation}
\label{eq:d1}
\begin{tikzcd}
H(X,A) \ar[r,"H(f)"] \ar[d] & H(Y,B) \ar[d] 
\\
\widetilde H(X/A) \ar[r,"\widetilde H(f')"] & \widetilde H(Y/B)
\end{tikzcd}
\end{equation}
Let $(X,x_0)$ and $(Y,y_0)$ be pointed spaces. Their \emph{wedge} $X\vee Y$ is defined
as the subspace $X\times\{y_0\}\cup\{x_0\}\times Y$ of $X\times Y$, i.e., the disjoint union of $X$ and $Y$ with
$x_0$ and $y_0$ identified. Its base point is $(x_0,y_0)$. 

A metrizable space $X$ is called an \emph{absolute neighborhood retract} (abbreviated as
ANR) if, whenever embedded as a closed subset of a metric 
space, it is a retract of an ambient neighborhood.  If the pair $(X,A)$ consists of compact ANRs,
then $X/A$ is a compact ANR as well. Indeed, $X/A$ is the adjunction space obtained by
attaching~$X$ to a point along~$A$, which is metrizable since~$A$ is
compact~\cite[Ch.~VI, Lemma~1.1]{hu}, and hence an ANR~\cite[Ch.~VI, Theorem~1.2]{hu}. 
Moreover, the map $H(X,A)\to \widetilde{H}(X/A)$ in the diagram~\eqref{eq:d1}, which is induced 
by the quotient map, is an isomorphism. To see this, note that~$A$ has the absolute homotopy extension property 
in~$X$~\cite[Ch.~IV, Theorem~3.2]{hu}, and hence the cone~$CA$ has it in $X\cup CA$ (a homotopy 
on~$CA$ is extended by first extending its restriction to~$A$ over~$X$). Since~$CA$ is contractible, 
the quotient map $X\cup CA\to(X\cup CA)/CA=X/A$ is a homotopy equivalence~\cite[Proposition~0.17]{hatcher}, 
and $H(X,A)\cong\widetilde H(X\cup CA)$ holds for arbitrary pairs~\cite[p.~125]{hatcher}. 
In the same way, the wedge of compact ANRs, which is obtained by attaching one of them to
the other along the base point, is a compact ANR.

Let $\mathcal V:=\{\mathcal V_n\}_{n\in\mathbb Z}$ be a graded vector space over $\mathbb Q$. 
It is of \emph{finite type} if $\mathcal V_n=0$ for almost all $n$ and is finite dimensional for all $n$.
If $f:=\{f_n\}$ is a graded linear map $\mathcal V\to \mathcal V$ and $\mathcal V$ is of finite type, the \emph{Lefschetz number}
is defined as
\[
\Lef(f):=\sum_{n\in\mathbb Z} (-1)^n\operatorname{tr} f_n.
\]
Let $(X,A)$ be a pair of compact ANRs. Then $H(X,A)$ is finitely generated and
if $f\colon (X,A)\to (X,A)$ is a continuous map (possibly $A=\emptyset$), 
we
set 
\[
\Lambda(f):=\Lef(H(f)),
\]
which is also called the Lefschetz number (but the symbols $\Lef$ and $\Lambda$ distinguish the
algebraic and topological contexts).
If $f$ is a pointed map of $X$, we set
$\widetilde\Lambda(f):=\Lef(\widetilde{H}(f))$. Actually, $\widetilde\Lambda(f)=\Lambda(f)- 1$, where
$f$ on the right-hand side is treated as a map between unpointed spaces.

For a continuous map $f\colon X\to X$ denote by $\operatorname{Fix}f$
the set of its fixed points. If $K\subset \operatorname{Fix}f$ is compact and there is an open neighborhood $U$
of $K$ with $U\cap\operatorname{Fix}f=K$ (equivalently, $K$ is compact and open in the set $\operatorname{Fix}f$),
$K$ is called an \emph{isolated set} of fixed points.
If $X$ is a compact ANR, to an isolated set $K$
one can attach an integer $\ind (f,K)$,
called the \emph{fixed point index}, satisfying certain natural properties
(actually, this can be done in a more general setting). 
In particular, if $\ind(f,K)\neq 0$
then $K$ is non-empty.
In many publications the fixed point index is attached to the open set~$U$, and it is denoted
accordingly, for example by $I(f,U)$ in~\cite[\S12]{gd}. In our context, however, such a set~$U$ usually
cannot be described directly without referring to~$K$, which is why we use the notation $\ind(f,K)$.
The Lefschetz fixed point theorem asserts, that under the above conditions, 
\[
\ind(f,\operatorname{Fix}f)=\Lambda(f).
\]


\begin{thebibliography}{FGMMP}
\raggedright

\bibitem[BEKS]{julia} J. Bezanson, A. Edelman, S. Karpinski, V.B. Shah. \emph{Julia: a fresh approach to numerical
computing.} SIAM Review {\bf 59} (2017), 65--98. \doi{10.1137/141000671}

\bibitem[Bo]{borsuk} K. Borsuk. \emph{Theory of Retracts.} Monografie Matematyczne {\bf 44}, PWN, Warsaw, 1967.

\bibitem[Co]{conley} C. Conley. \emph{Isolated Invariant Sets and the Morse Index.} CBMS Regional Conference Series in
Mathematics {\bf 38}, American Mathematical Society, Providence, RI, 1978. \doi{10.1090/cbms/038}

\bibitem[CE]{ce} C. Conley, R. Easton. \emph{Isolated invariant sets and isolating blocks.} Trans. Amer. Math. Soc.
{\bf 158} (1971), 35--61. \doi{10.1090/S0002-9947-1971-0279830-1}

\bibitem[De]{deimling} K. Deimling. \emph{Nonlinear Functional Analysis.} Springer-Verlag, Berlin, 1985.
\doi{10.1007/978-3-662-00547-7}

\bibitem[Ea]{easton} R. Easton. \emph{Isolating blocks and symbolic dynamics.} J. Differential Equations {\bf 17}
(1975), 96--118. \doienc{10.1016/0022-0396\%2875\%2990037-6}{10.1016/0022-0396(75)90037-6}

\bibitem[Fa]{farouki} R.T. Farouki. \emph{The Bernstein polynomial basis: a centennial retrospective.} Comput. Aided
Geom. Design {\bf 29} (2012), 379--419. \doi{10.1016/j.cagd.2012.03.001}

\bibitem[FGMMP]{fgmmp} L. Fribourg, E. Goubault, S. Mohamed, M. Mrozek, S. Putot. \emph{A topological method for
finding invariant sets of continuous systems.} Inform. and Comput. {\bf 277} (2021), 104581.
\doi{10.1016/j.ic.2020.104581}

\bibitem[FMPW]{fmpw} B. Furmanek, M. Mrozek, M. Przybylski, T. Wanner. \emph{Multivector field approximations of
classical dynamics.} In preparation.

\bibitem[GZ]{gz} Z. Galias, P. Zgliczy\'nski. \emph{Computer assisted proof of chaos in the Lorenz equations.}
Physica D {\bf 115} (1998), 165--188. \doienc{10.1016/S0167-2789\%2897\%2900233-9}{10.1016/S0167-2789(97)00233-9}

\bibitem[Gh]{ghys} \'E. Ghys. \emph{The Lorenz attractor, a paradigm for chaos.} In: B. Duplantier,
S. Nonnenmacher, V. Rivasseau (eds.), \emph{Chaos. Poincar\'e Seminar 2010}, Progress in Mathematical Physics
{\bf 66}, Birkh\"auser/Springer, Basel, 2013, 1--54. \doi{10.1007/978-3-0348-0697-8_1}

\bibitem[GD]{gd} A. Granas, J. Dugundji. \emph{Fixed Point Theory.} Springer Monographs in Mathematics,
Springer-Verlag, New York, 2003. \doi{10.1007/978-0-387-21593-8}

\bibitem[GW]{gw} J. Guckenheimer, R.F. Williams. \emph{Structural stability of Lorenz attractors.} Publ. Math. IH\'ES
{\bf 50} (1979), 59--72. \doi{10.1007/BF02684769}

\bibitem[HHTZ]{hhtz} B. Hassard, S.P. Hastings, W.C. Troy, J. Zhang. \emph{A computer proof that the Lorenz equations
have ``chaotic'' solutions.} Appl. Math. Lett. {\bf 7} (1994), 79--83. \doienc{10.1016/0893-9659\%2894\%2990058-2}{10.1016/0893-9659(94)90058-2}

\bibitem[HZ]{hz} B. Hassard, J. Zhang. \emph{Existence of a homoclinic orbit of the Lorenz system by precise
shooting.} SIAM J. Math. Anal. {\bf 25} (1994), 179--196. \doi{10.1137/S0036141092234827}

\bibitem[HT1]{ht92} S.P. Hastings, W.C. Troy. \emph{A shooting approach to the Lorenz equations.} Bull. Amer. Math.
Soc. (N.S.) {\bf 27} (1992), 298--303. \doi{10.1090/S0273-0979-1992-00327-0}

\bibitem[HT2]{ht94} S.P. Hastings, W.C. Troy. \emph{A proof that the Lorenz equations have a homoclinic orbit.}
J. Differential Equations {\bf 113} (1994), 166--188. \doi{10.1006/jdeq.1994.1119}

\bibitem[HT3]{ht96} S.P. Hastings, W.C. Troy. \emph{A shooting approach to chaos in the Lorenz equations.}
J. Differential Equations {\bf 127} (1996), 41--53. \doi{10.1006/jdeq.1996.0060}

\bibitem[Ha]{hatcher} A. Hatcher. \emph{Algebraic Topology.} Cambridge University Press, Cambridge, 2002.

\bibitem[Hu]{hu} S.-T. Hu. \emph{Theory of Retracts.} Wayne State University Press, Detroit, 1965.

\bibitem[KY]{ky} J.L. Kaplan, J.A. Yorke. \emph{Preturbulence: a regime observed in a fluid flow model of Lorenz.}
Comm. Math. Phys. {\bf 67} (1979), 93--108. \doi{10.1007/BF01221359}

\bibitem[LKMW]{lkmw} M. Lipi\'nski, J. Kubica, M. Mrozek, T. Wanner. \emph{Conley-Morse-Forman theory for
generalized combinatorial multivector fields on finite topological spaces.} J. Appl. Comput. Topol. {\bf 7} (2023),
139--184. \doi{10.1007/s41468-022-00102-9}

\bibitem[LMM]{lmm} M. Lipi\'nski, K. Mischaikow, M. Mrozek. \emph{Morse predecomposition of an invariant set.}
Qual. Theory Dyn. Syst. {\bf 24} (2025), Art.~5, 33 pp. \doi{10.1007/s12346-024-01144-3}

\bibitem[Lo]{lorenz} E.N. Lorenz. \emph{Deterministic nonperiodic flow.} J. Atmospheric Sci. {\bf 20} (1963),
130--141. \doienc{10.1175/1520-0469\%281963\%29020\%3C0130\%3ADNF\%3E2.0.CO\%3B2}{10.1175/1520-0469(1963)020<0130:DNF>2.0.CO;2}

\bibitem[MM1]{mm} K. Mischaikow, M. Mrozek. \emph{Chaos in the Lorenz equations: a computer-assisted
proof.} Bull. Amer. Math. Soc. (N.S.) {\bf 32} (1995), 66--72. \doi{10.1090/S0273-0979-1995-00558-6}

\bibitem[MM2]{mm2} K. Mischaikow, M. Mrozek. \emph{Chaos in the Lorenz equations: a computer assisted proof. Part II:
details.} Math. Comp. {\bf 67} (1998), 1023--1046. \doi{10.1090/S0025-5718-98-00945-4}

\bibitem[MMS]{mms} K. Mischaikow, M. Mrozek, A. Szymczak. \emph{Chaos in the Lorenz equations: a computer assisted
proof. Part III: classical parameter values.} J. Differential Equations {\bf 169} (2001), 17--56.
\doi{10.1006/jdeq.2000.3894}

\bibitem[Mr]{m17} M. Mrozek. \emph{Conley-Morse-Forman theory for combinatorial multivector fields on Lefschetz
complexes.} Found. Comput. Math. {\bf 17} (2017), 1585--1633. \doi{10.1007/s10208-016-9330-z}

\bibitem[MSTW]{mstw} M. Mrozek, R. Srzednicki, J. Thorpe, T. Wanner. \emph{Combinatorial vs. classical dynamics:
recurrence.} Commun. Nonlinear Sci. Numer. Simul. {\bf 108} (2022), 106226. \doi{10.1016/j.cnsns.2021.106226}

\bibitem[MW]{mw21} M. Mrozek, T. Wanner. \emph{Creating semiflows on simplicial complexes from combinatorial vector
fields.} J. Differential Equations {\bf 304} (2021), 375--434. \doi{10.1016/j.jde.2021.10.001}

\bibitem[Si]{tetgen} H. Si. \emph{TetGen, a Delaunay-based quality tetrahedral mesh generator.} ACM Trans. Math.
Software {\bf 41} (2015), Art.~11, 36 pp. \doi{10.1145/2629697}

\bibitem[Spa]{spanier} E.H. Spanier. \emph{Algebraic Topology.} McGraw-Hill, New York, 1966.

\bibitem[Spr]{sparrow} C. Sparrow. \emph{The Lorenz Equations: Bifurcations, Chaos, and Strange Attractors.} Applied
Mathematical Sciences {\bf 41}, Springer-Verlag, New York, 1982. \doi{10.1007/978-1-4612-5767-7}

\bibitem[Sr]{s} R. Srzednicki. \emph{On periodic solutions inside isolating chains.}
J. Differential Equations {\bf 165} (2000), 42--60. \doi{10.1006/jdeq.2000.3764}

\bibitem[SW]{sw} T. Stephens, T. Wanner. \emph{Rigorous validation of isolating blocks for flows and their Conley
indices.} SIAM J. Appl. Dyn. Syst. {\bf 13} (2014), 1847--1878. \doi{10.1137/140971075}

\bibitem[St]{strogatz} S.H. Strogatz. \emph{Nonlinear Dynamics and Chaos. With Applications to Physics, Biology,
Chemistry, and Engineering.} 3rd ed., CRC Press, Boca Raton, 2024. \doi{10.1201/9780429398490}

\bibitem[T1]{tucker} W. Tucker. \emph{The Lorenz attractor exists.} C. R. Acad. Sci. Paris S\'er. I Math.
{\bf 328} (1999), 1197--1202. \doienc{10.1016/S0764-4442\%2899\%2980439-X}{10.1016/S0764-4442(99)80439-X}

\bibitem[T2]{tucker2} W. Tucker. \emph{A rigorous ODE solver and Smale's 14th problem.} Found. Comput. Math. {\bf 2}
(2002), 53--117. \doi{10.1007/s002080010018}

\bibitem[Wi]{williams} R.F. Williams. \emph{The structure of Lorenz attractors.} Publ. Math. IH\'ES {\bf 50} (1979),
73--99. \doi{10.1007/BF02684770}

\bibitem[WY]{wy} F.W. Wilson, J.A. Yorke. \emph{Lyapunov functions and isolating blocks.} J. Differential Equations
{\bf 13} (1973), 106--123. \doienc{10.1016/0022-0396\%2873\%2990034-X}{10.1016/0022-0396(73)90034-X}

\end{thebibliography}
\end{document}